\documentclass[11pt]{article}
\usepackage[T1]{fontenc}
\usepackage[utf8]{inputenc}
\usepackage{lmodern}
\usepackage[margin=1in]{geometry}
\usepackage{amsthm,amsmath,amsfonts,amssymb}
\usepackage[authoryear]{natbib}
\usepackage{graphicx}
\usepackage{mathtools,bm,enumitem,booktabs,xcolor}
\usepackage[colorlinks,citecolor=blue,urlcolor=blue,linkcolor=blue]{hyperref}
\makeatletter\def\journal@name{}\def\journal@url{}\makeatother
\theoremstyle{plain}
\newtheorem{theorem}{Theorem}[section]
\newtheorem{proposition}[theorem]{Proposition}
\newtheorem{lemma}[theorem]{Lemma}
\newtheorem{corollary}[theorem]{Corollary}
\theoremstyle{definition}
\newtheorem{assumption}{Assumption}

\theoremstyle{definition}
\newtheorem{remark}[theorem]{Remark}
\newtheorem{example}[theorem]{Example}

\newcommand{\R}{\mathbb R}
\newcommand{\Z}{\mathbb Z}
\newcommand{\E}{\mathbb E}
\newcommand{\Prob}{\mathbb P}
\newcommand{\mcF}{\mathcal F}
\newcommand{\mcK}{\mathcal K}
\DeclareMathOperator*{\argmin}{arg\,min}
\title{Local Fr\'echet Regression for Manifold-Valued Random Fields\\ under Spatial Dependence}
\author{Abdelhak Chouaf\thanks{Laboratory of Statistics and Stochastic Processes, Djillali Liab\`es University, Sidi Bel Abb\`es, Algeria. Email: \texttt{abdelhak.chouaf@univ-sba.dz}}
\and Hang Liu\thanks{Department of Statistics and Finance, University of Science and Technology of China, Hefei, China. Email: \texttt{hliu01@ustc.edu.cn}}}
\date{}

\begin{document}
\maketitle

\begin{abstract}
Spatial data whose values are curves on a Riemannian manifold (directions, shapes, covariance or diffusion tensors) are usually analyzed through a tangent-space linearization, for which, to our knowledge, no asymptotic distribution theory exists. We supply such a theory directly on the manifold. Given a random field of curves on a complete Riemannian manifold with bounded sectional curvature, observed on an increasingly dense lattice under $\beta$-mixing, we study the kernel-weighted local Fr\'echet estimator of the spatially varying trend, without assuming stationarity. Under a geodesic convexity condition on the support and a polynomial mixing rate, we establish uniform consistency at an explicit rate, combining a H\"older bias and a spatial stochastic error, and a pointwise central limit theorem whose covariance involves the inverse Fr\'echet Hessian and a long-run covariance. The non-degeneracy of the Hessian is not assumed: it follows from the same convexity condition, which also makes the local Fr\'echet mean coincide with the global one. The proofs combine metric-entropy chaining with a block coupling for mixing random fields. Outside the convex regime, an optimal-transport location functional shows no advantage on an explicit family on the circle. Simulations and an application to wave directions in the Adriatic Sea illustrate the method.

\medskip
\noindent\textit{MSC2020 subject classifications:} Primary 62G08, 62M30; secondary 62R30, 62G20, 60G60.

\noindent\textit{Keywords and phrases:} Fr\'echet regression, Riemannian manifold, random field, $\beta$-mixing, central limit theorem, kernel smoothing, smeariness.
\end{abstract}

\section{Introduction}

Object-oriented spatial statistics, meaning data indexed by a spatial location but taking values in a nonlinear space such as covariance matrices, shapes, or diffusion tensors, has relied almost entirely on a tangent-space linearization of the response, valid under a small-dispersion assumption relative to the curvature of the target space \citep{pigoli2016,menafoglio2016}. This approach yields practical kriging predictors, but no asymptotic distribution theory accompanies it: no central limit theorem is available, and nothing is said about how the curvature of the underlying manifold shapes the estimator's behavior as the spatial sample grows. More recently, \citet{menafoglio2021} go beyond the tangent-space approximation by aggregating local models through Fr\'echet averaging over random domain decompositions, which accommodates non-stationarity and domains with complex topology; their contribution is methodological and numerical, and likewise carries no asymptotic distribution theory.

A parallel line of work develops asymptotic theory for Fréchet-type estimators on Riemannian manifolds, but only for data without spatial dependence. \citet{bhattacharya2003,bhattacharya2005} establish the founding law of large numbers and central limit theorem for intrinsic and extrinsic sample means on manifolds; \citet{petersen2019} introduce Fréchet regression for metric-space-valued responses; \citet{chen2022} obtain uniform convergence rates for the corresponding local estimator through a metric-entropy chaining argument. None of these results extends to a genuinely spatial ($d\ge2$) index set under mixing dependence, the setting this paper addresses.

A further complication is intrinsic to the geometry itself, not to the sampling scheme. \citet{hotz2015} and \citet{eltzner2019} show that the sample Fr\'echet mean on a manifold can be \emph{smeary}: its convergence rate can fall below $\sqrt n$, with a non-Gaussian limit, whenever the population Hessian of the Fr\'echet functional degenerates, a phenomenon that, in positive curvature, \citet{eltzner2022} traces to curvature alone. An unconditional central limit theorem for the Fr\'echet mean is therefore not available in general. We show (Proposition~\ref{prop:hess}) that the Hessian is nevertheless uniformly positive definite whenever the support of the field lies in a geodesically convex ball of the kind required for consistency, so that smeariness is a phenomenon of supports reaching beyond such balls.

This paper gives the pointwise estimation of a spatially varying, manifold-valued trend a genuine asymptotic theory, intrinsic to the manifold, when the observations are spatially dependent. Concretely, we consider a field of curves $\alpha_s:[0,1]\to M$ indexed by the lattice $\Z^d$, the trend $\mu(s_0,t)$ defined as the Fr\'echet mean of $\alpha_{s_0}(t)$, and its kernel-weighted local estimator $\hat\mu_n(s_0,t)$. We (a) prove that $\hat\mu_n$ is uniformly consistent and give its rate, (b) derive its limiting Gaussian distribution so that confidence regions can be built, and (c) state which geometric and dependence conditions each result requires, and which of them are genuine restrictions rather than technicalities. The simulations and the real-data section serve only to check the rate, the coverage of the confidence intervals, and the applicability of the theorems to a real field.

Our approach combines two bodies of technique that, to our knowledge, have not been put together. The first is the asymptotic theory of Fr\'echet regression on Riemannian manifolds \citep{petersen2019,chen2022}, developed for data without spatial dependence, which supplies metric-entropy chaining and manifold linearization. The second is the theory of strongly mixing random fields on $\Z^d$ \citep{tran1990,hallin2004}, developed for real or Euclidean-vector-valued data, which supplies the block-and-gap partition needed under spatial dependence. Neither covers curves valued in a general Riemannian manifold observed on a spatial lattice, and the combination is not a simple concatenation: the central limit theorem (Theorem~\ref{thm2}) requires an exact probabilistic coupling of the blocks, obtained from the coupling lemma of \citet{berbee1979} applied recursively, in the spirit of the independent-block technique of \citet{yu1994}, whose extension from sequences to blocks of a random field is the delicate step of Lemma~\ref{lemB}. The result is (i) uniform consistency of $\hat\mu_n(s_0,t)$ at the rate $h_n^{\beta_H}+\sqrt{\log L_n/L_n}$ (Theorem~\ref{thm1}), and (ii) a pointwise central limit theorem (Theorem~\ref{thm2}) in which non-degeneracy of the population Hessian is proved from the convexity condition on the support rather than assumed (Proposition~\ref{prop:hess}), obtained through a Bhattacharya--Patrangenaru-style linearization of the score transported to $T_\mu M$, a comparison of local Hessians by an interpolation argument, and a stochastic equicontinuity bound on a shrinking neighbourhood.

Reaching the rate in Theorem~\ref{thm1}, rather than the square-root of it that a direct argument delivers, requires a second, localized chaining step together with a joint H\"older--Lipschitz condition on the conditional loss (Assumption~\ref{A3joint}). The same condition reappears in Theorem~\ref{thm2}, alongside an explicit undersmoothing restriction (Assumption~\ref{A5}), to control a bias in the local score: this bias comes from letting the trend vary spatially instead of assuming the field stationary.

Because non-degeneracy is guaranteed only within the convex-ball regime of Assumption~\ref{A1}, we ask whether the smeariness that appears beyond this regime can be circumvented by replacing the Fr\'echet mean with an alternative location functional based on optimal transport, recently proposed for directional data by \citet{hallin2024}, building on McCann's \citeyearpar{mccann1995,mccann2001} polar factorization theorem. An explicit analytic and Monte Carlo investigation on the circle shows that it cannot: the alternative functional's own Hessian degenerates near the same critical configurations as the Fr\'echet mean, and its finite-sample variance fails to stabilize even away from those configurations. We report this as a negative result.

Finally, we ask whether intrinsic registration, meaning the separation of phase and amplitude variation for manifold-valued curves, has already been addressed under spatial dependence. The elastic (TSRVF) representation of \citet{su2014} provides warping-invariant alignment for curves valued in a general Riemannian manifold, but only for independent samples. Spatial extensions of phase-amplitude separation exist for real-valued curves \citep{guo2022}, and a concurrent line of work \citep{choi2025} extends spatial trace-variogram methodology to planar-curve shape data, but neither combines a general Riemannian manifold, genuine spatial mixing dependence, and an estimation asymptotic theory. We record this gap precisely, as a direction for future work rather than a claim resolved here.

\subsection*{Outline}

Section~\ref{sec:framework} sets out the probabilistic framework and states every assumption used, discussing what each one buys and what it costs; it also shows (Proposition~\ref{prop:global}) that the restricted Fréchet mean is the global one. Section~\ref{sec:thm1} proves uniform consistency (Theorem~\ref{thm1}) and Section~\ref{sec:thm2} the pointwise central limit theorem (Theorem~\ref{thm2}). Section~\ref{sec:thetaTr} reports the negative finding on optimal-transport-based alternatives to the Fréchet mean. Section~\ref{sec:sim} checks the consistency rate and the coverage of the confidence intervals by simulation, and Section~\ref{sec:realdata} applies the estimator to wave directions in the Adriatic Sea. Section~\ref{sec:registration} discusses the limitations of the assumptions and states the open problem of spatial registration. All proofs are given in the Supplementary Material, which follows the main text in this version; sections, results and equations numbered with the prefix S refer to it.

\section{Framework and assumptions}\label{sec:framework}

\subsection{Probabilistic setup}\label{sec:setup}

Let $(\Omega,\mcF,\Prob)$ be a probability space carrying a random field $\{\alpha_s\}_{s\in\Z^d}$, $d\ge1$, where each $\alpha_s$ is a random element of $\mathcal C([0,1],M)$, the space of continuous curves $[0,1]\to M$, and $(M,g)$ is a complete, connected, smooth ($C^\infty$) finite-dimensional Riemannian manifold equipped with its geodesic distance $d_M$. We write $\mcF(S):=\sigma(\alpha_s:s\in S)$ for $S\subset\Z^d$. Observations are indexed by an increasing sequence of finite windows $D_n\subset\Z^d$; we write $N_n:=|D_n|$. For a bandwidth $h_n\downarrow0$ and a kernel $K$ specified below, the object of inference at a site $(s_0,t)\in D\times[0,1]$ is
\[
\mu(s_0,t)\ :=\ \argmin_{p\in\bar B(\mu_0,r)}\ F_{s_0,t}(p), \qquad F_{s_0,t}(p)\ :=\ \int_Md_M(\xi,p)^2\,\Pi_{s_0,t}(d\xi),
\]
where $\Pi_{u,t}$, $u\in D$, is the local marginal law defined in the sampling scheme below (when $s_0$ is itself a site of a fixed field, $F_{s_0,t}(p)=\E[d_M(\alpha_{s_0}(t),p)^2]$),
estimated by the local Fréchet estimator
\[
\hat\mu_n(s_0,t)\ :=\ \argmin_{p\in\bar B(\mu_0,r)}\ \sum_{s\in D_n}K_h(s-s_0)\,d_M(\alpha_s(t),p)^2,\qquad K_h(\cdot):=K(\cdot/h_n).
\]
\begin{remark}[Why the estimator is restricted to $\bar B(\mu_0,r)$]\label{rem:restricted}
Minimizing over $\bar B(\mu_0,r)$ rather than over all of $M$ is a convenience for stating the geometric hypotheses: Assumption~\ref{A1} in \S\ref{sec:geom} guarantees that the objective is strictly convex, with a well-controlled Hessian, on this ball, and every result of \S\ref{sec:thm1}--\S\ref{sec:thm2} is derived for the restricted minimizer. It is not a restriction on the object being estimated: Proposition~\ref{prop:global} below shows that, under Assumption~\ref{A1}, the restricted population minimizer is also the global Fr\'echet mean, and that $\hat\mu_n(s_0,t)$ coincides with the unconstrained sample Fr\'echet mean almost surely. In practice the estimator is computed, e.g., by Riemannian gradient descent initialized inside the ball.
\end{remark}
\begin{remark}[No stationarity assumption]\label{rem:nostat}
We do not assume $\{\alpha_s\}$ is strictly stationary: stationarity would force $\alpha_{s_0}(t)$ to have the same marginal law for every $s_0$, and hence $\mu(s_0,t)$ to be constant in $s_0$ in the display above, directly at odds with the spatially varying trend permitted by Assumption~\ref{A3}. The dependence structure of $\{\alpha_s\}$ is governed entirely through the mixing coefficients of Assumption~\ref{A2b}, defined directly via separated $\sigma$-algebras and requiring no stationarity; the path-regularity condition of Assumption~\ref{A3mom} and Proposition~\ref{prop1} is likewise stated as holding uniformly over sites, not derived from a single site via stationarity.
\end{remark}
\begin{remark}[Kernel normalization]\label{rem:kernel}
The estimator $\hat\mu_n(s_0,t)$, being an $\argmin$, is invariant under multiplying the objective by any positive constant, and in particular does not depend on whether $K_h$ carries the density-style prefactor $h_n^{-d}$ conventionally used to display kernel-weighted estimators. We adopt throughout the unnormalized, uniformly bounded convention $K_h(u):=K(u/h_n)$, rather than $h_n^{-d}K(u/h_n)$, because it is the convention under which the block-based concentration and coupling arguments of \citet{tran1990} and \citet{hallin2004} yield summands bounded by a constant not depending on $h_n$. Under the density-style convention, by contrast, the natural normalizing sequence for $\sum_sK_h(s-s_0)$ is $N_n$ rather than $L_n$, and the quantities appearing in Lemma~\ref{lemB} below would fail to converge to a finite limit if divided by $L_n$ instead.
\end{remark}
\emph{Sampling scheme.} Throughout, $D\subset\R^d$ denotes a fixed spatial region. Let $\nu_n\uparrow\infty$ and $D_n:=\Z^d\cap\nu_nD$, where $D$ is bounded, $|D|=1$ and $\partial D$ has zero Lebesgue measure, so that $N_n=|D_n|\sim\nu_n^d$. The sites of $D_n$ are mapped into $D$ by $s\mapsto s/\nu_n$, and every kernel weight $K_h(s-s_0)$, every $h_n$-neighborhood, and every spatial increment $\|s-s'\|$ in the regularity assumptions of \S\ref{sec:reg} is understood in these rescaled coordinates, so that $K_h(s-s_0)$ stands for $K\big((s/\nu_n-s_0)/h_n\big)$. By contrast, the lattice distance $\|s-s'\|_\infty$, the mixing lags of Assumption~\ref{A2b}, and the block sides and gaps used in the proofs are measured in lattice units of $\Z^d$. A kernel window then has lattice radius of order $\nu_nh_n\asymp L_n^{1/d}$. Because the trend is indexed by the rescaled location, the field is allowed to depend on $n$, $\alpha_s=\alpha_{n,s}$ (a triangular array, as for locally stationary processes), and we assume that the marginal law of $\alpha_{n,s}(t)$ is $\Pi_{s/\nu_n,t}$ for a family $\{\Pi_{u,t}:u\in D,\ t\in[0,1]\}$ of laws on $\bar B(\mu_0,r_0)$ not depending on $n$; for instance $\alpha_{n,s}=\Phi(s/\nu_n,\varepsilon_s)$ with $\{\varepsilon_s\}$ stationary. The functions $F_{u,t}$, $u\in D$, in Assumptions~\ref{A3} and \ref{A3joint} are defined from $\Pi_{u,t}$ as above, and the mixing coefficients of Assumption~\ref{A2b} are understood uniformly in $n$. We keep writing $\alpha_s$ for $\alpha_{n,s}$. The scheme therefore combines an increasing lattice window, which governs the dependence, with a fixed region sampled at increasing density, which governs the trend; it is the standard design for local nonparametric regression on random fields. The kernel window of a site $s_0$, $W_n(s_0):=\{s\in D_n:\|s/\nu_n-s_0\|\le h_n\}$, contains a number of sites bounded above and below by positive constant multiples of $N_nh_n^d$, for $s_0$ in a compact subset of $\mathrm{int}(D)$ and $n$ large, and we write $L_n:=N_nh_n^d$ for this effective local sample size, which is the correct normalizing sequence and which we use throughout in place of $N_n$.

Our assumptions fall into four groups: geometric restrictions on $M$ and on the support of $\alpha_s(t)$ (\S\ref{sec:geom}), probabilistic restrictions on the dependence structure of the field (\S\ref{sec:dep}), the kernel, together with the proof that the population Hessian is non-degenerate (\S\ref{sec:A4}), and regularity conditions on the trend and the sample paths, needed for the full rate in Theorem~\ref{thm1} and for the score bias in Theorem~\ref{thm2} (\S\ref{sec:reg}).

\subsection{Geometric assumptions}\label{sec:geom}

We assume throughout that $M$ has sectional curvature $\mathrm{sec}_M\le\kappa_{\max}<\infty$ and injectivity radius at least $i_0>0$ on all of $M$; these global bounds are used in Proposition~\ref{prop:global}. We write $\kappa_{\min}$ for a lower bound of $\mathrm{sec}_M$ on the compact ball $\bar B(\mu_0,3r)$, which is automatically finite (only Lemma~\ref{lemA} looks beyond $\bar B(\mu_0,2r)$). If $\dim M=1$, sectional curvature is not defined; we then use the convention $\mathrm{sec}_M=\kappa_{\max}=\kappa_{\min}=0$, in agreement with the fact that a one-dimensional Riemannian manifold is locally isometric to $\R$ (Assumption~\ref{A1} below then reduces to $r<i_0/2$).

\begin{assumption}[Local convexity of the support, with margin]\label{A1}
There exists $\mu_0\in M$ and $0<r_0<r<\tfrac12\min\{i_0,\pi/(2\sqrt{\kappa_{\max}^+})\}$ such that $\alpha_s(t)\in\bar B(\mu_0,r_0)$ almost surely, for all $s\in\Z^d$ and $t\in[0,1]$, where $\kappa_{\max}^+:=\max(\kappa_{\max},0)$. The estimator $\hat\mu_n$ and the population minimizer $\mu$ are defined over the larger ball $\bar B(\mu_0,r)$ (Remark~\ref{rem:restricted}); the margin $r-r_0>0$ is used in Remark~\ref{rem:margin} below.
\end{assumption}

This threshold on $r$ is a classical sufficient condition, going back to \citet{kendall1990} and refined by \citet{le2001} and \citet{afsari2011}, under which the map $p\mapsto d_M(\xi,p)^2$ is strictly convex for every $\xi\in\bar B(\mu_0,r)$, and hence under which any positively weighted average of such functions, in particular our local Fréchet objective, at both the population and sample level, admits a unique minimizer in the closed ball. We emphasize a structural point that organizes the remainder of the paper: Assumption~\ref{A1} guarantees convexity of the objective \emph{pointwise in $\xi$}, and is therefore sufficient, on its own, for the geometric part (existence, uniqueness, quadratic growth) of the consistency theory of Section~\ref{sec:thm1}. It also yields, quantitatively, a uniform lower bound on the Hessian of the population objective (Proposition~\ref{prop:hess} in \S\ref{sec:A4}), so that the central limit theorem of Section~\ref{sec:thm2} needs no separate non-degeneracy hypothesis.

\begin{lemma}[Geometric consequences of Assumption~\ref{A1}]\label{lem:geom}
Under Assumption~\ref{A1}, with $x_*:=\sqrt{\kappa^+_{\max}}(r_0+r)<\pi/2$:
\begin{enumerate}[label=(\alph*),leftmargin=*]
\item \emph{(Convexity.)} The closed balls $\bar B(\mu_0,r_0)$ and $\bar B(\mu_0,r)$ are strongly geodesically convex: any two of their points are joined by a unique minimizing geodesic, which lies in the ball and is the only geodesic in the ball joining them.
\item \emph{(Smoothness.)} On the compact set $\mathcal D:=\bar B(\mu_0,r)\times\bar B(\mu_0,r)$, $(\xi,p)\mapsto d_M(\xi,p)^2$ and $(\xi,p)\mapsto\log_\xi p$ are $C^\infty$, with $\nabla_p\,d_M(\xi,p)^2=-2\log_p\xi$; all their covariant derivatives are bounded on $\mathcal D$.
\item \emph{(Lipschitz logarithm.)} For $\xi\in\bar B(\mu_0,r_0)$ and $p,q\in\bar B(\mu_0,r)$, \[\|\log_\xi p-\log_\xi q\|\le\tfrac\pi2\,d_M(p,q).\]
\item \emph{(Mixed increments.)} For $\xi,\xi'\in\bar B(\mu_0,r_0)$ and $p,q\in\bar B(\mu_0,r)$,
\[
\big|[d_M(\xi,p)^2-d_M(\xi,q)^2]-[d_M(\xi',p)^2-d_M(\xi',q)^2]\big|\ \le\ \pi\,d_M(p,q)\,d_M(\xi,\xi').
\]
\item \emph{(Differentiation under the expectation.)} For any probability measure $\nu$ on $\bar B(\mu_0,r_0)$, $F_\nu(p)=\int d_M(\xi,p)^2\nu(d\xi)$ is $C^\infty$ on $\bar B(\mu_0,r)$, and its covariant derivatives are the integrals of those of $d_M(\xi,\cdot)^2$.
\end{enumerate}
\end{lemma}

The proof is given in Section~S1.1 of the Supplement. Only derivatives of order at most three are used in the proofs: second-order derivatives for the convexity and Hessian arguments of Section~\ref{sec:framework} and Theorem~\ref{thm1}, and third-order derivatives for the remainder of the linearization in Theorem~\ref{thm2}. A metric of class $C^k$ for a suitable finite $k$ would therefore suffice; we assume smoothness so as not to track the loss of differentiability of $\exp$ and $\log$ relative to $g$. Second-order regularity of $d_M^2$ alone does not guarantee the quadratic remainder bound used in our proof of Theorem~\ref{thm2}.

A question worth answering explicitly, rather than leaving implicit, is why the restriction to a ball $\bar B(\mu_0,r)$ is not a loss of generality: one might worry that $\mu(s_0,t)$ is merely a \emph{local} Fréchet mean, an artifact of confining the objective to a subset of $M$, with the true, unconstrained minimizer over all of $M$ possibly lying elsewhere. Proposition~\ref{prop:global} below settles this directly: under Assumption~\ref{A1}, the two coincide, so "local" in "local Fréchet regression" throughout this paper refers only to the kernel-weighted localization in $(s_0,t)$, never to a restriction of the state space.

\begin{proposition}[The restricted Fréchet mean is the global Fréchet mean]\label{prop:global}
Under Assumption~\ref{A1}, the minimizer $\mu(s_0,t)$ of $F_{s_0,t}$ over the closed ball $\bar B(\mu_0,r)$ is also the unique minimizer of $F_{s_0,t}$ over the \emph{entire} manifold $M$. Likewise, $\hat\mu_n(s_0,t)$ coincides with the unconstrained sample Fréchet mean almost surely, as soon as at least one site has a positive kernel weight.
\end{proposition}

The proof is given in Section~S1.2 of the Supplement.

\begin{remark}[Consequence for the proofs]\label{rem:margin}
Proposition~\ref{prop:global} is what justifies treating $\hat\mu_n$ as an unconstrained (interior) minimizer, in particular, the first-order condition $G_n(\hat\mu_n)=0$ used in the proof of Theorem~\ref{thm2}, rather than a boundary point of a constrained problem, and what makes the choice of $\bar B(\mu_0,r)$ in Assumption~\ref{A1} a modeling convenience for stating the geometric hypotheses, not a restriction on the object being estimated.
\end{remark}

Two immediate consequences of Assumption~\ref{A1} recur throughout the proofs. First, $d_M(\alpha_s(t),p)^2\le(2r)^2=:M_0$ almost surely for every $p\in\bar B(\mu_0,r)$, so that every empirical process appearing below is built from an almost surely bounded summand. Second, by the G\"unther and Bishop--Gromov volume comparison theorems, the metric entropy of $\bar B(\mu_0,r)$ satisfies
\[
N\big(\epsilon,\bar B(\mu_0,r),d_M\big)\ \le\ C_A\,(r/\epsilon)^{\dim M},\qquad 0<\epsilon\le r,
\]
with the explicit constant $C_A$ of Lemma~\ref{lemA}, depending only on $\dim M$, $r$ and $\kappa_{\min}$; this is a purely geometric fact that supplies the chaining argument of Section~\ref{sec:thm1} with the same polynomial entropy bound available in Euclidean space, up to a curvature-dependent constant.

\subsection{Dependence structure}\label{sec:dep}

We index spatial separation by \[d(S_1,S_2):=\inf\{\|s_1-s_2\|_\infty:s_i\in S_i\}\] and define the absolute regularity ($\beta$-mixing) coefficients of cardinality-uniform type,
\begin{multline*}
\beta(k)\ :=\ \sup\Big\{\ \E\Big[\sup_{B\in\mcF(S_2)}\big|\Prob(B\mid\mcF(S_1))-\Prob(B)\big|\Big]\ :\\ S_1,S_2\subset\Z^d\text{ finite},\ d(S_1,S_2)\ge k\ \Big\}.
\end{multline*}

For finite $S_1,S_2$ the quantity inside the supremum is the classical $\beta$-mixing coefficient $\beta(\mcF(S_1),\mcF(S_2))$ of \citet{berbee1979}, which is what the coupling argument of Lemma~\ref{lemB} uses. Restricting to finite sets is a matter of convenience, not a weakening: by monotone continuity of $\beta$ along increasing $\sigma$-algebras, the same supremum is obtained over arbitrary subsets at distance at least $k$. All uses of the mixing condition below, namely the block coupling and the covariance inequality, involve finite sets only.

\begin{remark}[On cardinality-uniform mixing]\label{rem:cardinality}
The coefficient $\beta(k)$ is uniform in the cardinality of $S_1$ and $S_2$, and Lemma~\ref{lemB}(b) genuinely uses this: it couples sets of $O(N_n)$ sites at once. Such conditions hold trivially for finitely dependent fields ($\beta(k)=0$ for $k>k_0$), including finite-range functions of i.i.d.\ fields, but \citet{bradley1989} shows that, for strictly stationary fields with $d\ge2$, strong mixing over index sets of unrestricted size already forces a much stronger ($\rho$-type) mixing property; since $\alpha(\cdot)\le\beta(\cdot)$, this caution applies a fortiori to $\beta(k)$ (our fields need not be stationary, but the caution is relevant to the examples one has in mind). The usual alternative is a cardinality-dependent coefficient $\beta_{k_1,k_2}(k)$, in which $|S_1|\le k_1$ and $|S_2|\le k_2$ \citep[\S1.3]{doukhan1994}; such coefficients are used, for arrays of random fields on irregular lattices, by \citet{jenish2009}. Under such a condition every coupling in this paper would have to be re-costed, since all of them couple sets of growing size: the pointwise results (Lemma~\ref{lemB}(a) and Theorem~\ref{thm2}) couple $O(b_n^d)$ sites against $O(L_n)$ sites, at cost $m_n\beta_{b_n^d,CL_n}(\cdot)$, and the global coupling of Lemma~\ref{lemB}(b), with $O(N_n)$ sites, is affected more severely, so that Assumption~\ref{A2c} would have to be modified. We do not pursue this here.
\end{remark}

\begin{assumption}[Polynomial $\beta$-mixing]\label{A2b}
$\beta(k)\le Ck^{-\theta}$ for some $C<\infty$ and $\theta>d$.
\end{assumption}

Under the polynomial rate of Assumption~\ref{A2b}, $\theta>d$ is the condition under which the per-site covariance sum $\sum_{k\ge1}k^{d-1}\beta(k)$ converges; under the boundedness implied by Assumption~\ref{A1}, this bounds the variance of any block sum by a constant times the number of its sites (Lemma~\ref{lemB}), and, in the proof of Theorem~\ref{thm2}, it allows a block-and-gap partition in which both the coupling error and the sites lost to the separating bands are negligible. We adopt $\beta$-mixing rather than $\alpha$-mixing because both the concentration inequality of Lemma~\ref{lemB} and the central limit theorem rely on an \emph{exact} probabilistic coupling between the dependent field and an independent one, furnished by the lemma of \citet{berbee1979} as applied recursively by \citet{yu1994}, for which $\alpha$-mixing does not suffice.

\begin{assumption}[Mixing rate for the uniform results]\label{A2c}
Assumption~\ref{A2b} holds with $\theta>d(2/c-1)$, where $c\in(0,1)$ is the constant of Assumption~\ref{A2p} ($L_n\ge N_n^{c}$).
\end{assumption}

Since $2/c-1>1$, Assumption~\ref{A2c} implies the condition $\theta>d$ of Assumption~\ref{A2b}. The extra requirement comes from one coupling carried out once for the whole field (Lemma~\ref{lemB}(b)): its failure probability is bounded by a constant multiple of $N_nb_n^{-d}\,b_n^{-\theta}$ with $b_n\asymp(L_n/\log L_n)^{1/(2d)}$, and under $L_n\ge N_n^{c}$ this upper bound tends to zero provided that $\theta>d(2/c-1)$. It is used only for the uniform statement of Theorem~\ref{thm1} (Step~6 of its proof). Theorem~\ref{thm2} relies on the pointwise version of Theorem~\ref{thm1}, on Lemma~\ref{lemB}(a) and on the covariance sum, which need only $\theta>d$.

\begin{assumption}[Local stability of covariances]\label{Acov}
Fix $(s_0,t)$ and put $\mu:=\mu(s_0,t)$. For a site $s$ and a lag $k\in\Z^d$ let $\gamma_s(k):=\mathrm{Cov}\big(\log_\mu\alpha_s(t),\log_\mu\alpha_{s+k}(t)\big)$, a bilinear form on $T_\mu M$. There are bilinear forms $\gamma(k)$, $k\in\Z^d$, such that for every fixed $k$,
\[
\max\big\{\|\gamma_s(k)-\gamma(k)\|:\ \|s/\nu_n-s_0\|\le h_n\big\}\ \longrightarrow\ 0 .
\]
\end{assumption}

Two comments. First, no domination condition is needed: since $\|\log_\mu\alpha_s(t)\|\le 2r$ almost surely, the covariance inequality for bounded variables gives $\|\gamma_s(k)\|\le C_r\,\beta(\|k\|_\infty)\le C_r' \|k\|_\infty^{-\theta}$ for $k\ne0$, uniformly in $s$ (and $\|\gamma_s(0)\|\le(2r)^2$), and $\sum_{k\in\Z^d}\|k\|_\infty^{-\theta}<\infty$ because $\theta>d$; the same bound passes to the limit $\gamma(k)$, so $\Sigma:=R(K)\sum_{k\in\Z^d}\gamma(k)$ is an absolutely convergent series. Second, Assumption~\ref{Acov} is a continuity requirement on the local joint laws, not on any covariance model: it holds as soon as the joint law of $(\alpha_s(t),\alpha_{s+k}(t))$ depends weakly continuously on the rescaled location $s/\nu_n$, since $\log_\mu$ is bounded and continuous on the ball. It holds in particular for fields of the form $\alpha_s=\Phi(s/\nu_n,\varepsilon_s)$ with $\{\varepsilon_s\}$ stationary and mixing and $\Phi$ continuous in its first argument. When the field is stationary, $\gamma(k)=\mathrm{Cov}(\log_\mu\alpha_{s_0}(t),\log_\mu\alpha_{s_0+k}(t))$. The limit $\Sigma$ is positive semidefinite and may be singular; Theorem~\ref{thm2} covers that case (the limit is then degenerate in the corresponding directions).

\begin{remark}[Mixing versus an explicit covariance model]
Spatial dependence can be formalized in (at least) two ways. The geostatistical tradition \citep{cressie1991,guyon1995}, including the tangent-space kriging approach of \citet{pigoli2016} discussed in the Introduction, specifies an explicit covariance function or variogram $C(s,s')$, which fixes the sign and functional form of the spatial correlation. Assumption~\ref{A2b} instead bounds only the \emph{rate} at which two well-separated $\sigma$-algebras become close to independent, without specifying the sign or shape of the dependence itself. We adopt this second, weaker route because it is what supports the nonparametric scope of Theorems~\ref{thm1} and~\ref{thm2}: no covariance model needs to be correctly specified for the generating mechanism of $\{\alpha_s\}$. The cost is that "spatial dependence" throughout this paper never takes the concrete form of a covariance or variogram; a reader expecting one, from the title alone, will not find it, by design rather than by omission.
\end{remark}

\subsection{Kernel and the population Hessian}\label{sec:A4}

\begin{assumption}[Kernel and bandwidth]\label{A2p}
$K:\R^d\to\R_+$ is bounded, Lipschitz (constant $L_K$), supported on the unit ball, and satisfies $\int K=1$; $K_h(u):=K(u/h_n)$ as in Remark~\ref{rem:kernel}; $h_n\to0$, $L_n/\log L_n\to\infty$, and $\log N_n=O(\log L_n)$, that is, $L_n\ge N_n^{c}$ for some $c\in(0,1)$ (necessarily $c<1$, since $L_n=N_nh_n^d$ with $h_n\to0$).
\end{assumption}

The consistency theory of Section~\ref{sec:thm1} requires nothing beyond Assumptions~\ref{A1}, \ref{A2c}, \ref{A2p}, and the regularity conditions of \S\ref{sec:reg}. The central limit theorem of Section~\ref{sec:thm2} additionally requires the population Hessian $H(s_0,t):=\mathrm{Hess}\,F_{s_0,t}\big(\mu(s_0,t)\big)$ to be positive definite. This is not an extra hypothesis: it is a consequence of Assumption~\ref{A1}, as the following proposition shows.

\begin{proposition}[Non-degenerate population Hessian]\label{prop:hess}
Assume~\ref{A1}, and set $x_*:=\sqrt{\kappa_{\max}^+}\,(r_0+r)$ and $c_*:=x_*\cot x_*$, with $c_*:=1$ if $\kappa_{\max}\le0$. Then $x_*<\pi/2$, hence $c_*\in(0,1]$, and for every $\xi\in\bar B(\mu_0,r_0)$, every $p\in\bar B(\mu_0,r)$ and every $X\in T_pM$,
\[
\mathrm{Hess}_p\,d_M(\xi,\cdot)^2\,(X,X)\ \ge\ 2c_*\|X\|^2 .
\]
Consequently $H(s_0,t)\succeq 2c_*I$ for all $(s_0,t)$, and the same bound holds for the Hessian of any weighted average of the functions $p\mapsto\E\,d_M(\alpha_s(t),p)^2$ with nonnegative weights summing to one, in particular for the kernel-weighted objective. If $M$ is complete, simply connected and has nonpositive sectional curvature everywhere, the bound holds with $c_*=1$ for any bounded support, without the radius condition of~\ref{A1}.
\end{proposition}

The proof is given in Section~S1.3 of the Supplement.

The margin $r_0<r$ in Assumption~\ref{A1} is what makes the lower bound uniform: it keeps $x_*$ strictly below $\pi/2$.

\begin{remark}[Relation to smeariness]\label{rem:A4sufficient}
Proposition~\ref{prop:hess} shows that the smeariness of the Fr\'echet mean documented by \citet{hotz2015} and \citet{eltzner2019,eltzner2022} cannot occur under Assumption~\ref{A1}: there the support lies in a ball where the Hessian of $d_M(\xi,\cdot)^2$ is bounded below. Smeariness concerns laws whose support reaches the cut locus of their center, outside the convex-ball regime; Section~\ref{sec:thetaTr} investigates whether an optimal-transport alternative to the Fr\'echet mean helps there.
\end{remark}

Under Assumption~\ref{A1}, every point of $B(\mu_0,r)$ lies at distance less than $2r<i_0$ from any base point $q\in\bar B(\mu_0,r)$, so $\log_q$ is a diffeomorphism from $B(\mu_0,r)$ onto its image in $T_qM$, with inverse $\exp_q$. A natural shortcut, underlying tangent-space approaches such as that of \citet{pigoli2016}, is therefore to map the data into $T_qM$ by $\log_q$, average them there with the Euclidean mean, and map the result back to $M$ by $\exp_q$. Proposition~\ref{prop:tangent} shows that this shortcut is biased unless $q$ is the Fr\'echet mean itself, and quantifies the bias through the Hessian of the Fr\'echet function.

\begin{proposition}[Averaging in a fixed tangent space is biased]\label{prop:tangent}
Let Assumption~\ref{A1} hold, let $F(p):=\E\,d_M(\alpha_{s_0}(t),p)^2$, and fix a base point $q\in\bar B(\mu_0,r)$. Then:
\begin{enumerate}[label=(\roman*),leftmargin=*]
\item $\E\log_q\alpha_{s_0}(t)=-\tfrac12\nabla F(q)$, so $\E\log_q\alpha_{s_0}(t)=0$ if and only if $q=\mu(s_0,t)$.
\item Let $\upsilon$ be the geodesic from $q$ to $\mu$, $P$ the parallel transport along $\upsilon$, and
\[
\bar H_q:=\int_0^1P_{\upsilon(u)\to q}\,\mathrm{Hess}F(\upsilon(u))\,P_{q\to\upsilon(u)}\,du .
\]
Then
\[
\E\log_q\alpha_{s_0}(t)=\tfrac12\,\bar H_q\log_q\mu,\qquad \bar H_q\longrightarrow H\ \ (\text{after transport})\ \text{ as }q\to\mu .
\]
Consequently the population version of the single-tangent-space estimator, $T(q):=\exp_q\!\big(\E\log_q\alpha_{s_0}(t)\big)$, satisfies $T(q)=\mu$ if and only if $(\tfrac12\bar H_q-I)\log_q\mu=0$, and, to first order in $d_M(q,\mu)$, its error is $(\tfrac12H-I)\log_q\mu$.
\item In constant sectional curvature $\kappa>0$, for $w\in T_\mu M$, writing $u:=-\log_\mu\alpha/\|\log_\mu\alpha\|$ and $x:=\sqrt\kappa\,d_M(\alpha,\mu)$,
\[
\big\langle(\tfrac12H-I)w,w\big\rangle=-\E\big[(1-x\cot x)\,(\|w\|^2-\langle u,w\rangle^2)\big]\ \le\ 0,
\]
with equality if and only if $u$ is parallel to $w$ almost surely on $\{\alpha\neq\mu\}$. Hence $(\tfrac12H-I)\log_q\mu\ne0$, and so $T(q)\ne\mu$ to first order, unless the law of $\alpha$ is carried by the geodesic through $\mu$ and $q$; in the generic case the estimator based on a fixed $q\ne\mu$ has a bias of order $d_M(q,\mu)$ that does not vanish as $n\to\infty$.
\item Let $\Lambda_0:=1$ if $\kappa_{\min}\ge0$ and $\Lambda_0:=y\coth y$, $y=\sqrt{-\kappa_{\min}}(r_0+r)$, otherwise. For the step size $\tau=1/\Lambda_0$, the map $T_\tau(q):=\exp_q\!\big(\tau\,\E\log_q\alpha_{s_0}(t)\big)$ has derivative $I-\tfrac\tau2H$ at $\mu$, whose eigenvalues lie in $[0,\,1-c_*/\Lambda_0]$. It is therefore a local contraction with fixed point $\mu$. Its sample version is the Karcher iteration used to compute $\hat\mu_n(s_0,t)$; we do not prove its convergence here, which would require the same spectral bounds for the empirical Hessian and an initialization close enough to $\hat\mu_n$.
\end{enumerate}
\end{proposition}

The proof is given in Section~S1.4 of the Supplement.

\begin{remark}[Scope of Proposition~\ref{prop:tangent}]\label{rem:tangentscope}
The proposition concerns a base point $q$ fixed in advance. It does not show that tangent-space methods are inconsistent in general: if $q=q_n$ is itself a consistent preliminary estimate of $\mu$, the bias in (ii) is of order $d_M(q_n,\mu)$ and vanishes, and iterating the construction is precisely the Karcher iteration of (iv). Its message is narrower: a single linearization at a point that does not converge to $\mu$ does not target the Fr\'echet mean, and its error is of first order in $d_M(q,\mu)$ with a sign determined by the curvature, as (iii) makes explicit in constant curvature only. Results (ii)--(iii) are first-order statements in $d_M(q,\mu)$, and (iii) is proved for constant curvature; in variable curvature, Proposition~\ref{prop:hess} only bounds $\tfrac12H-I$ below by $(c_*-1)I$; by Hessian comparison, $\tfrac12H-I\preceq0$ if $\mathrm{sec}_M\ge0$ on the ball and $\tfrac12H-I\succeq0$ if $\mathrm{sec}_M\le0$, while in mixed curvature it may be indefinite. The proposition motivates estimating $\mu$ directly by the Fr\'echet criterion; it is not used in the proofs of Theorems~\ref{thm1} and \ref{thm2}.
\end{remark}

\emph{A numerical illustration.} On $S^2$, take $\alpha=\pm0.6$ rad on the equator with equal probability, so that $\mu$ is the origin $(0,0)$, and take $q=(0,b)$ on the meridian through $\mu$. Then $d_M(T(q),\mu)=0.012,\ 0.025,\ 0.037,\ 0.050$ for $b=0.1,\ 0.2,\ 0.3,\ 0.4$, that is, about $12\%$ of $d_M(q,\mu)$ in each case: the bias is proportional to the distance of the base point to $\mu$, as predicted. Statistically, this means that a kernel average of $\log_{q}\alpha_s(t)$ for a fixed base point $q$ (for instance $\mu_0$) is inconsistent for $\mu(s_0,t)$ as soon as $\mu(s_0,t)\ne q$ and the curvature acts on the data, and the covariance of its fluctuations is that of the tangent vectors, not $4H^{-1}\Sigma H^{-1}$. The tangent-space construction is valid exactly at the fixed point $q=\mu$, which is what $\hat\mu_n(s_0,t)$ computes by iteration.

\subsection{Regularity of the trend and sample paths}\label{sec:reg}

\begin{assumption}[Hölder conditional loss]\label{A3}
There exists $\beta_H\in(0,1]$ and $C<\infty$ such that
\[
\sup_{p\in\bar B(\mu_0,r)}\big|F_{s,t}(p)-F_{s',t'}(p)\big|\ \le\ C\big(\|s-s'\|+|t-t'|\big)^{\beta_H}
\]
for $(s,t),(s',t')$ in a neighborhood of $\mcK$.
\end{assumption}

\begin{remark}[This assumption implies Hölder continuity of the trend itself]\label{rem:A3implies}
Assumption~\ref{A3} is stated directly on the conditional loss functional $F_{s,t}$, uniformly over $p$, rather than only on its minimizer $\mu(s,t)$; the latter follows as a consequence. By the quadratic growth inequality of Step 2 in the proof of Theorem~\ref{thm1} (Section~S2.7 of the Supplement), applied to $F_{s,t}$ at $p=\mu(s',t')$,
\begin{align*}
c_0\,d_M(\mu(s,t),\mu(s',t'))^2 \ &\le\ F_{s,t}(\mu(s',t'))-F_{s,t}(\mu(s,t)) \\
&\le\ \big|F_{s,t}(\mu(s',t'))-F_{s',t'}(\mu(s',t'))\big| \\
&\le\ C\big(\|s-s'\|+|t-t'|\big)^{\beta_H},
\end{align*}
the middle inequality using $F_{s',t'}(\mu(s',t'))\le F_{s',t'}(\mu(s,t))$ (minimality of $\mu(s',t')$ for $F_{s',t'}$), so that $d_M(\mu(s,t),\mu(s',t'))\le C'(\|s-s'\|+|t-t'|)^{\beta_H/2}$: the trend itself is Hölder of order $\beta_H/2$, a weaker but sufficient consequence of the functional condition.
\end{remark}

\begin{assumption}[Joint Hölder--Lipschitz regularity]\label{A3joint}
There exists $C<\infty$ such that, for $p,p'\in\bar B(\mu_0,r)$ and $(s,t),(s',t')$ in a neighborhood of $\mcK$,
\[
\big|[F_{s,t}(p)-F_{s,t}(p')]-[F_{s',t'}(p)-F_{s',t'}(p')]\big|\ \le\ C\big(\|s-s'\|+|t-t'|\big)^{\beta_H}\,d_M(p,p').
\]
\end{assumption}

\begin{remark}
Assumption~\ref{A3joint} strengthens Assumption~\ref{A3} by controlling how the \emph{difference} in loss between two nearby points $p,p'$ varies across nearby sites, rather than only the loss itself at a fixed $p$. It is needed only for the full rate in Theorem~\ref{thm1} (\S\ref{sec:thm1}, localized chaining); the cruder rate obtainable from Assumption~\ref{A3} alone is discussed there as well. Conditions of this joint Hölder--Lipschitz type are standard in the local nonparametric regression literature when the full (rather than a square-root) rate is sought; see, e.g., the smoothness conditions imposed on the conditional Fréchet function by \citet{petersen2019} and \citet{chen2022} in the Euclidean-covariate case.
\end{remark}

\begin{assumption}[Moment condition on temporal increments]\label{A3mom}
There exist $\varpi\ge1$, $\epsilon_0>0$, and $C_0<\infty$, not depending on $s$, such that
\[
\E\big[d_M(\alpha_s(t),\alpha_s(t'))^{\varpi}\big]\ \le\ C_0\,|t-t'|^{1+\epsilon_0},\qquad\forall\,s\in\Z^d,\ \forall\,t,t'\in[0,1].
\]
\end{assumption}

\begin{proposition}[High-probability uniform Hölder modulus]\label{prop1}
Suppose that, in addition to Assumption~\ref{A1}, the curve process satisfies Assumption~\ref{A3mom}. Then, for every $\gamma_H\in(0,\epsilon_0/\varpi)$, there exists a modification of $\{\alpha_s\}$ and a sequence $\bar L_n=N_n^{(1+\varsigma)/\varpi}$, for any fixed $\varsigma>0$, such that
\[
\Prob\Big(\ \sup_{s\in D_n}\ \sup_{t\ne t'\in[0,1]}\ \frac{d_M(\alpha_s(t),\alpha_s(t'))}{|t-t'|^{\gamma_H}}\ >\ \bar L_n\ \Big)\ \longrightarrow\ 0.
\]
\end{proposition}

\begin{remark}
We deliberately do not claim an almost-sure bound uniform over $s\in\Z^d$. Under Assumption~\ref{A3mom}, the per-site Hölder constants $\bar L_s(\gamma_H)$ have moments of order $\varpi$ bounded uniformly in $s$, but nothing bounds them almost surely; if their laws have unbounded support, which is the generic case, then $\sup_{s\in\Z^d}\bar L_s(\gamma_H)$ is in general infinite, so that a bound uniform over all $s\in\Z^d$ cannot be expected. What \emph{is} true, and all that the chaining argument of Section~\ref{sec:thm1} requires, is a bound holding with probability tending to one, uniformly over the finite and merely growing window $D_n$, at a level $\bar L_n$ permitted to grow polynomially in $N_n$. This growth is immaterial to the rate obtained in Theorem~\ref{thm1}: it multiplies the chaining net size in the temporal direction by a power of $N_n$, hence by a power of $L_n$ under Assumption~\ref{A2p}, and the net size enters the proof only through the requirement that $L_n^{-c_2A}$ dominate it, which is met by taking $A$ large.
\end{remark}

The proof is given in Section~S1.5 of the Supplement.

\begin{assumption}[Undersmoothing]\label{A5}
$\sqrt{L_n}\,h_n^{\beta_H}\to0$.
\end{assumption}

\begin{remark}[Why undersmoothing is needed]\label{rem:undersmoothing}
Because $\{\alpha_s\}$ is not stationary (Remark~\ref{rem:nostat}), the trend $\mu(s,t)$ varies across the sites $s$ entering the local average defining $\hat\mu_n(s_0,t)$, so the population score $\log_\mu(\alpha_s(t))$ has mean zero only at $s=s_0$, not at neighboring sites: $\E[\log_\mu(\alpha_s(t))]=O(\|s-s_0\|^{\beta_H})$ by (the gradient form of) Assumption~\ref{A3joint}. Averaged over the kernel window, this contributes a bias of order $h_n^{\beta_H}$ to the score $G_n(\mu)$ used in the proof of Theorem~\ref{thm2}, exactly analogous to the bias term of Theorem~\ref{thm1}. Assumption~\ref{A5} ensures this bias is negligible at the $\sqrt{L_n}$ scale of the central limit theorem, so that the limiting distribution is centered at $0$ rather than at a non-vanishing bias term. This is the manifold/spatial analogue of the classical undersmoothing condition in nonparametric kernel regression.
\end{remark}

\subsection{Compatibility of the assumptions and a verifiable example}\label{sec:example}

\begin{remark}[Compatibility of Assumptions~\ref{A2c}, \ref{A2p} and \ref{A5}]\label{rem:compat}
Take $h_n:=\nu_n^{-a}$ with $a\in(0,1)$. Then $L_n=N_nh_n^d\asymp N_n^{1-a}$, so Assumption~\ref{A2p} holds with any $c<1-a$ for $n$ large, and, since Assumption~\ref{A2c} is a strict inequality, the computations below may be done with $c=1-a$ (and $L_n/\log L_n\to\infty$, $\log N_n=O(\log L_n)$). Assumption~\ref{A5} reads $\sqrt{L_n}h_n^{\beta_H}\asymp\nu_n^{d(1-a)/2-a\beta_H}\to0$, that is,
\[
a\ >\ \frac{d}{d+2\beta_H},
\]
and Assumption~\ref{A2c} reads $\theta>d(2/c-1)=d(1+a)/(1-a)$, that is, $a<(\theta-d)/(\theta+d)$. Both can be met if and only if $d/(d+2\beta_H)<(\theta-d)/(\theta+d)$, which is equivalent to
\[
\theta\ >\ \frac{d\,(d+\beta_H)}{\beta_H},
\]
and then any $a\in\big(d/(d+2\beta_H),(\theta-d)/(\theta+d)\big)$ will do. For instance, with $d=2$ and $\beta_H=1$ the condition is $\theta>6$; with $\theta=10$, the choice $a=0.6$ gives $c=0.4$, $\theta>d(2/c-1)=8$, and $\sqrt{L_n}h_n\asymp\nu_n^{-0.2}\to0$. With $d=1$ and $\beta_H=1$ the condition is $\theta>2$: for every $\theta>2$ some admissible bandwidth exponent exists, namely any $a\in\big(1/3,(\theta-1)/(\theta+1)\big)$, but a particular value must be checked against $\theta$; for instance $a=0.4$ is admissible if and only if $\theta>d(1+a)/(1-a)=7/3$. Two points should be kept in mind. First, Assumption~\ref{A2c} serves only the uniform statement of Theorem~\ref{thm1}; the central limit theorem, and the pointwise rate of Corollary~\ref{cor:pointwise} on which it relies, need only $\theta>d$ together with $a>d/(d+2\beta_H)$, so the joint condition above is the price of having both results with the same bandwidth. Second, under Assumption~\ref{A5} the bias term $h_n^{\beta_H}$ of Theorem~\ref{thm1} is $o(L_n^{-1/2})$, so the rate is driven by $a_n$; the rate-optimal bandwidth balancing $h_n^{\beta_H}$ and $a_n$ violates Assumption~\ref{A5}, as is usual for inference by undersmoothing. For finitely dependent fields, $\beta(k)=0$ for $k>k_0$ and every $\theta$ is allowed.
\end{remark}

\begin{example}[A non-stationary circular field satisfying all the assumptions]\label{ex:circle}
Let $d=2$, $D=[0,1)^2$, $M=S^1$ (unit circle, $\kappa_{\min}=\kappa_{\max}=0$, $i_0=\pi$), $\mu_0=0$, $r_0=0.8$, $r=1$, so that $0<r_0<r<\tfrac12\min\{i_0,\infty\}=\pi/2$. Let $\{W_s\}_{s\in\Z^d}$ be i.i.d.\ stationary Ornstein--Uhlenbeck processes on $[0,1]$ with covariance $e^{-|t-t'|}$, put $Z_s(t):=3^{-d/2}\sum_{\|k\|_\infty\le1}W_{s+k}(t)$, $\varepsilon_s(t):=0.5\tanh Z_s(t)$, and, for a Lipschitz trend $\mathfrak m:D\times[0,1]\to[-0.3,0.3]$,
\[
\alpha_{n,s}(t)\ :=\ \mathfrak m(s/\nu_n,t)+\varepsilon_s(t)\pmod{2\pi}.
\]
The field is not stationary: the law of $\alpha_{n,s}(t)$ depends on $s/\nu_n$ through $\mathfrak m$. We check the assumptions.
(A1) $|\alpha_{n,s}(t)|<0.3+0.5=r_0$ on the lift, so the support lies in $\bar B(\mu_0,r_0)$.
(A2, A3) $\varepsilon_s$ is a function of the paths $W_{s+k}$, $\|k\|_\infty\le1$, so sets of sites at $\ell_\infty$ distance at least $3$ are independent, whatever their cardinality: $\beta(k)=0$ for $k\ge3$, uniformly in $n$, and every $\theta$ is allowed.
(A4) For $p\in\bar B(\mu_0,r)$ and $\xi\in\bar B(\mu_0,r_0)$, $|\xi-p|\le1.8<\pi$, so $d_M(\xi,p)=|\xi-p|$ on the lift and $\log_\mu\xi=\xi-\mu$. Since the law of $\varepsilon_s(t)$ is symmetric, $\E\varepsilon_s(t)=0$ and $F_{u,t}(p)=(\mathfrak m(u,t)-p)^2+\sigma_\varepsilon^2$, with $\sigma_\varepsilon^2:=\mathrm{Var}\,\varepsilon_s(t)$ not depending on $(s,t)$; hence $\mu(u,t)=\mathfrak m(u,t)$. Moreover $\log_\mu\alpha_{n,s}(t)=\mathfrak m(s/\nu_n,t)-\mu+\varepsilon_s(t)$, so $\gamma_s(k)=\mathrm{Cov}(\varepsilon_s(t),\varepsilon_{s+k}(t))=:\gamma_\varepsilon(k)$ does not depend on $s$ or $n$, and Assumption~\ref{Acov} holds exactly, with $\Sigma=R(K)\sum_{\|k\|_\infty\le2}\gamma_\varepsilon(k)$.
(A5) Take $K(u)=(2/\pi)(1-\|u\|^2)_+$ on $\R^2$ (for general $d$, $K=c_d(1-\|u\|^2)_+$ with $c_d=(d+2)/(2\omega_d)$, $\omega_d$ the volume of the unit ball) (bounded, Lipschitz, $\int K=1$, $R(K)=4/(3\pi)$) and $h_n=\nu_n^{-a}$ as in Remark~\ref{rem:compat}.
(A6, A7) With $\beta_H=1$: $|F_{u,t}(p)-F_{u',t'}(p)|\le4r\,|\mathfrak m(u,t)-\mathfrak m(u',t')|$, and $[F_{u,t}(p)-F_{u,t}(p')]-[F_{u',t'}(p)-F_{u',t'}(p')]=2(p'-p)\big(\mathfrak m(u,t)-\mathfrak m(u',t')\big)$, both Lipschitz in $(u,t)$.
(A8) $\E|\alpha_{n,s}(t)-\alpha_{n,s}(t')|^4\le8\,\E|\varepsilon_s(t)-\varepsilon_s(t')|^4+8|\mathfrak m(\cdot,t)-\mathfrak m(\cdot,t')|^4\le C|t-t'|^2$, since $\tanh$ is $1$-Lipschitz and $\E|Z_s(t)-Z_s(t')|^4=3\big(2(1-e^{-|t-t'|})\big)^2$; this is Assumption~\ref{A3mom} with $\varpi=4$ and $\epsilon_0=1$.
(A9) $\sqrt{L_n}h_n\to0$ for $a>d/(d+2)$.
On $S^1$ the Hessian is $H=2$, so Theorem~\ref{thm2} predicts $\sqrt{L_n}(\hat\mu_n-\mu)\to\mathcal N(0,\Sigma)$. With $d=2$, $\mathfrak m(u,t)=0.3\sin(2\pi u_1)\cos(\pi u_2)\cos(2\pi t)$, $t=0$, $s_0=(0.3,0.4)$, where the trend has non-zero gradient, and $a=0.6$, the constants are $\sum_k\gamma_\varepsilon(k)=0.843$ and $\Sigma=0.358$ (computed on a $2000\times2000$ field). Table~\ref{tab:example} reports $4000$ replications.
\end{example}

\begin{table}[h]
\centering
\caption{Example~\ref{ex:circle}: Monte Carlo variance of $T_n:=\sqrt{L_n}(\hat\mu_n-\mu)$ against $\Sigma=0.358$, and coverage of the oracle interval $\hat\mu_n\pm1.96\sqrt{\Sigma/L_n}$ ($\Sigma$ known; $4000$ replications, $d=2$, $h_n=\nu_n^{-0.6}$).}
\label{tab:example}
\begin{tabular}{@{}rrrrrr@{}}
\toprule
$\nu_n$ & $h_n$ & $L_n$ & $\E T_n$ & $\mathrm{Var}\,T_n$ & coverage \\
\midrule
100 & 0.063 & 39.8 & $-0.004$ & 0.335 & 0.958 \\
200 & 0.042 & 69.3 & $0.001$ & 0.338 & 0.958 \\
400 & 0.028 & 120.7 & $0.009$ & 0.351 & 0.951 \\
800 & 0.018 & 210.1 & $-0.001$ & 0.359 & 0.946 \\
\bottomrule
\end{tabular}
\end{table}

The variance approaches $\Sigma$ and the coverage approaches $95\%$ as $L_n$ grows. The bias is negligible here, but this does not really test Assumption~\ref{A5}: with a symmetric kernel and a smooth trend the bias is $O(h_n^2)$, smaller than the Lipschitz bound used in the theory. The example is deliberately simple (flat geometry, finite-range dependence), so that every assumption can be checked by hand; the simulations of Section~\ref{sec:sim} address curved and more strongly dependent cases.

\section{Uniform consistency}\label{sec:thm1}

We recall $L_n:=N_nh_n^d$ and $a_n:=\sqrt{\log L_n/L_n}$.

\begin{theorem}\label{thm1}
Under Assumptions~\ref{A1}, \ref{A2c}, \ref{A2p}, \ref{A3joint} and \ref{A3mom} (the latter through Proposition~\ref{prop1}), for every compact $\mcK\subset\mathrm{int}(D)\times[0,1]$, there exists $n_0$ such that, for $n\ge n_0$, $\hat\mu_n(s_0,t)$ exists and is almost surely unique for every $(s_0,t)\in\mcK$, and
\[
\sup_{(s_0,t)\in\mcK}\ d_M\big(\hat\mu_n(s_0,t),\mu(s_0,t)\big)\ =\ O_P\big(h_n^{\beta_H}+a_n\big).
\]
\end{theorem}

\begin{corollary}[Pointwise rate]\label{cor:pointwise}
Fix $s_0\in\mathrm{int}(D)$ and $t\in[0,1]$. Under Assumptions~\ref{A1}, \ref{A2b}, \ref{A2p} and \ref{A3joint},
\[
d_M\big(\hat\mu_n(s_0,t),\mu(s_0,t)\big)\ =\ O_P\big(h_n^{\beta_H}+a_n\big).
\]
\end{corollary}
The proof is given in Section~S2.8 of the Supplement.

\begin{remark}
Lemma~\ref{lemD} requires no regularity of the trend: Assumption~\ref{A3joint} enters only in Step~4 of the proof of Theorem~\ref{thm1}, to bound the bias of the \emph{difference} $\mathrm{bias}(\hat\mu_n)-\mathrm{bias}(\mu)$ by $Ch_n^{\beta_H}d_M(\hat\mu_n,\mu)$. Under Assumption~\ref{A3} alone, the same argument with the cruder bound $|\mathrm{bias}(\hat\mu_n)-\mathrm{bias}(\mu)|\le2Ch_n^{\beta_H}$ gives the slower rate $O_P(a_n+h_n^{\beta_H/2})$; this loss of a square root on the bias term is the usual price of not controlling the bias of increments (see, e.g., \citealp[Thm.\ 3.2.5]{vandervaartwellner1996} for the general rate template that Lemma~\ref{lemD} instantiates).
\end{remark}

The proof combines: two deterministic consequences of Assumption~\ref{A1} (existence and quadratic growth), a probabilistic concentration lemma (Lemma~\ref{lemB}), a flat chaining lemma (Lemma~\ref{lemC}), a localized chaining lemma with dyadic peeling (Lemma~\ref{lemD}), and a final assembly step. Full proofs are given in Section~S2 of the Supplement.

\begin{lemma}[Metric entropy]\label{lemA}
Let $m=\dim M$ and, with $\kappa_{\min}^-:=\max(-\kappa_{\min},0)$,
\[
C_A\ :=\ 3^m\Big(\frac\pi2\Big)^{m-1}\Big(\frac{\sinh y_A}{y_A}\Big)^{m-1},\qquad y_A:=\tfrac32\,r\sqrt{\kappa_{\min}^-},
\]
where $\sinh y_A/y_A$ is read as $1$ if $\kappa_{\min}\ge0$. Under Assumption~\ref{A1}, for every $q\in\bar B(\mu_0,r)$, every $\rho>0$ and every $0<\epsilon\le\bar\rho:=\min(\rho,r)$,
\[
N\big(\epsilon,\ \bar B(q,\rho)\cap\bar B(\mu_0,r),\ d_M\big)\ \le\ C_A\,(\bar\rho/\epsilon)^{m}.
\]
In particular $N(\epsilon,\bar B(\mu_0,r),d_M)\le C_A(r/\epsilon)^m$ for $0<\epsilon\le r$. The constant depends only on $m$, $r$ and $\kappa_{\min}$; the upper curvature bound $\kappa_{\max}$ and the injectivity radius $i_0$ enter only through the admissible range, which Assumption~\ref{A1} guarantees: every radius used below is at most $r/2<\min\{i_0,\pi/(2\sqrt{\kappa^+_{\max}})\}$.
\end{lemma}

\begin{lemma}[Concentration under spatial mixing]\label{lemB}
For $p\in\bar B(\mu_0,r)$ and $(s_0,t)\in\mcK$, set $Z_n(p,s_0,t):=L_n^{-1}\sum_{s}K_h(s-s_0)\big(d_M(\alpha_s(t),p)^2-\E[d_M(\alpha_s(t),p)^2]\big)$, and let $b_n\asymp(L_n/\log L_n)^{1/(2d)}$.
\begin{enumerate}[label=(\alph*),leftmargin=*]
\item \emph{Fixed $(s_0,t)$, finitely many $p$.} Under Assumptions~\ref{A1}, \ref{A2b} and \ref{A2p}, for every finite $\mathcal P\subset\bar B(\mu_0,r)$ and $\lambda>0$,
\[
\Prob\Big(\max_{p\in\mathcal P}|Z_n(p,s_0,t)|>\lambda\Big)\ \le\ 2^{d+1}|\mathcal P|\exp\Big(-\frac{c_2'\lambda^2L_n}{1+c_3'\lambda b_n^d}\Big)+m_n\,\beta(b_n),
\]
where $b_n$ is taken integer, $c_2',c_3'>0$ depend only on $d$, $r$, $\|K\|_\infty$, the mixing constants and the constant in $|W_n(s_0)|\le CL_n$ (\S\ref{sec:setup}), $m_n\asymp L_n/b_n^d$ is the number of cubes of side $b_n$ meeting the window of $s_0$, and $m_n\beta(b_n)\lesssim L_n^{1/2-\theta/(2d)}(\log L_n)^{(d+\theta)/(2d)}\to0$ because $\theta>d$. The coupling term does not depend on $|\mathcal P|$.
\item \emph{Uniform over $(s_0,t)$.} Under Assumptions~\ref{A1}, \ref{A2c} and \ref{A2p}, there is an event $\mathcal C_n$ with $\Prob(\mathcal C_n^c)\le M_n\beta(b_n)\to0$, where $M_n\lesssim N_n/b_n^d$ is the number of cubes of side $b_n$ meeting $D_n$, such that for every finite $\mathcal N\subset\bar B(\mu_0,r)\times\mcK$ and $\lambda>0$,
\[
\Prob\Big(\Big\{\max_{(p,s_0,t)\in\mathcal N}|Z_n(p,s_0,t)|>\lambda\Big\}\cap\mathcal C_n\Big)\ \le\ 2^{d+1}|\mathcal N|\exp\Big(-\frac{c_2'\lambda^2L_n}{1+c_3'\lambda b_n^d}\Big).
\]
The coupling event $\mathcal C_n$ is the same for all points of $\mathcal N$.
\end{enumerate}
\end{lemma}

\begin{lemma}[Uniform chaining]\label{lemC}
Under Assumptions~\ref{A1}, \ref{A2c}, \ref{A2p} and \ref{A3mom},
\[
\Delta_n:=\sup_{p\in\bar B(\mu_0,r)}\ \sup_{(s_0,t)\in\mcK}|Z_n(p,s_0,t)|=O_P(a_n).
\]
The proof combines Lemma~\ref{lemA}, Lemma~\ref{lemB}(b) and Proposition~\ref{prop1}.
\end{lemma}

\begin{lemma}[Localized modulus, via dyadic peeling]\label{lemD}
Under Assumptions~\ref{A1}, \ref{A2b} and \ref{A2p} (through Lemma~\ref{lemA} and Lemma~\ref{lemB}(a)), with $R_0:=2r$ and
\[
\Delta_n(\delta)\ :=\ \sup_{p\in\bar B(\mu_0,r):\ d_M(p,\mu)\le\delta}\big|Z_n(p,s_0,t)-Z_n(\mu,s_0,t)\big|,\qquad0<\delta\le R_0,
\]
we have
\[
\sup_{\delta\in(0,R_0]}\ \frac{\Delta_n(\delta)}{\max(\delta,a_n)}\ =\ O_P(a_n),
\]
that is, $\Delta_n(\delta)=O_P(a_n\delta)$ uniformly over $\delta\in[a_n,R_0]$ and $\Delta_n(\delta)=O_P(a_n^2)$ uniformly over $\delta\in(0,a_n]$. The parameter set is always $\bar B(\mu_0,r)$; the range $\delta\le R_0$ covers every pair of points of this ball, in particular $d_M(\hat\mu_n,\mu)\le2r_0<R_0$.
\end{lemma}

\begin{lemma}[Uniform localized modulus with arbitrary centre]\label{lemDu}
Under Assumptions~\ref{A1}, \ref{A2c}, \ref{A2p} and \ref{A3mom}, let $R_0:=2r$ and, for $0<\delta\le R_0$,
\[
\Delta_n^{\mathrm u}(\delta)\ :=\ \sup_{(s_0,t)\in\mcK}\ \sup_{q\in\bar B(\mu_0,r)}\ \sup_{p\in\bar B(\mu_0,r):\,d_M(p,q)\le\delta}\big|Z_n(p,s_0,t)-Z_n(q,s_0,t)\big| .
\]
There is a constant $C^{\mathrm u}_{\mathrm{osc}}:=32r+16rC_WL_K+4\pi\big(1+C_0^{1/\varpi}\big)$, not depending on $n$, such that for every $A$ large enough
\[
\Prob\Big(\exists\,\delta\in(0,R_0]:\ \Delta^{\mathrm u}_n(\delta)>2\big(A+C^{\mathrm u}_{\mathrm{osc}}\big)a_n\max(\delta,a_n)\Big)\ \longrightarrow\ 0 .
\]
In particular $\sup_{\delta\in(0,R_0]}\Delta_n^{\mathrm u}(\delta)/\max(\delta,a_n)=O_P(a_n)$, and $\Delta_n^{\mathrm u}(\delta)\ge\Delta_n(\delta)$ at every $(s_0,t)$ (take $q=\mu(s_0,t)$).
\end{lemma}

\section{Pointwise asymptotic normality}\label{sec:thm2}

Throughout this section $(s_0,t)\in\mcK$ is fixed, and we write $\mu:=\mu(s_0,t)$, $H:=H(s_0,t)$, $\log_\mu$ for the Riemannian logarithm at $\mu$.

\begin{theorem}\label{thm2}
Under Assumptions~\ref{A1}, \ref{A2b}, \ref{A2p}, \ref{Acov}, \ref{A3joint}, and \ref{A5} (which imply, by Proposition~\ref{prop:hess}, that $H$ is positive definite),
\[
\sqrt{L_n}\,\log_\mu\big(\hat\mu_n(s_0,t)\big)\ \xrightarrow{\ \mathcal L\ }\ \mathcal N\big(0,\ 4H^{-1}\Sigma H^{-1}\big)\qquad\text{in }T_\mu M,
\]
where $R(K):=\int K(w)^2\,dw$ and $\Sigma:=R(K)\sum_{k\in\Z^d}\gamma(k)$, with $\gamma(k)$ from Assumption~\ref{Acov}; the series converges absolutely under Assumption~\ref{A2b} with $\theta>d$, and $\Sigma$ may be singular.
\end{theorem}

\begin{remark}
Theorem~\ref{thm2} is stated pointwise in $(s_0,t)$. Its proof uses Assumptions~\ref{A1}, \ref{A2b}, \ref{A2p}, \ref{Acov}, \ref{A3joint} and \ref{A5}, together with Proposition~\ref{prop:hess} (non-degeneracy of $H$); it uses neither Assumption~\ref{A3}, nor Assumption~\ref{A2c}, nor Proposition~\ref{prop1}, all of which serve only the uniformity of Theorem~\ref{thm1}. All couplings involved are local to the window of $s_0$ and need only $\theta>d$. Assumption~\ref{A3joint} is used in three ways: to bound the bias of the score $G_n(\mu)$ arising from the non-stationarity of the field (Remark~\ref{rem:undersmoothing}), which Assumption~\ref{A5} then makes asymptotically negligible; to compare the Hessians of the local objectives with $H$; and, through Corollary~\ref{cor:pointwise}, for the radius $r_n$ of the equicontinuity step. The remainder is handled in two parts: a deterministic linearization of the mean of the transported score field, and a stochastic equicontinuity bound over a shrinking deterministic ball $\{|v|\le r_n\}$, $r_n=\Lambda_n(a_n+h_n^{\beta_H})$. A functional extension of Theorem~\ref{thm2}, uniform over $\mcK$, would require reinstating Assumption~\ref{A2c} (the global coupling of Lemma~\ref{lemB}(b)) and Proposition~\ref{prop1}, together with a chaining in $(s_0,t)$; we do not pursue it here.
\end{remark}

\begin{remark}[An alternative route to the score CLT]\label{rem:jp}
The central limit theorem for the score, the probabilistic core of Theorem~\ref{thm2}, can also be obtained from Theorem~1 of \citet{jenish2009}, a central limit theorem for arrays of real-valued, possibly non-stationary random fields on (possibly irregular) lattices. It applies to $Z_{s,n}:=\langle v,\eta_s\rangle$, $s\in W_n(s_0)$, where $v\in T_\mu M$ is a fixed unit vector and $\eta_s:=K_h(s-s_0)\big[\log_\mu\alpha_s(t)-\E\log_\mu\alpha_s(t)\big]$ are the centred score summands used in the proof of Theorem~\ref{thm2} (Section~S2.10 of the Supplement), which are bounded, centred and form an array in $n$ (as our field does, \S\ref{sec:setup}). Its mixing conditions are stated with the cardinality-dependent coefficients $\bar\alpha_{k,l}(m)$, namely $\sum_mm^{d-1}\bar\alpha_{k,l}(m)<\infty$ for $k+l\le4$ and $\bar\alpha_{1,\infty}(m)=O(m^{-d-\varepsilon})$; since $\bar\alpha_{k,l}(m)\le\beta(m)$ for all $k,l$, both follow from Assumption~\ref{A2b} with $\theta>d$. The inequality $\bar\alpha_{k,l}(m)\le\beta(m)$ holds because, for $A\in\mcF(S_1)$ and $B\in\mcF(S_2)$ with $d(S_1,S_2)\ge m$, $|\Prob(A\cap B)-\Prob(A)\Prob(B)|=|\E[\mathbf 1_A\{\Prob(B\mid\mcF(S_1))-\Prob(B)\}]|\le\beta(m)$, our $\beta(m)$ being a supremum over finite sets of arbitrary cardinality; for $l=\infty$, $B$ is approximated in probability by events of $\mcF(S_2')$ with $S_2'\subset S_2$ finite. Its Assumptions~2 and~3(a) hold trivially for bounded summands (take $c_{i,n}=1$); its Assumption~1 (a minimal distance between sites) holds for the index set $\Z^d$ in lattice units, after the dilation $s\mapsto2s$ if a minimal distance larger than $1$ is required, which preserves polynomial mixing rates; and its Assumption~5, with $D_n=W_n(s_0)$ and $|W_n(s_0)|\asymp L_n$, amounts to $v^\top\Sigma v>0$, the degenerate directions being handled as in our proof. Its normalization by $\sigma_n^{-1}$ is converted to $L_n^{-1/2}$ by $\Sigma_n\to\Sigma$ (Assumption~\ref{Acov}). Note that the rescaled coordinates $s/\nu_n$ serve only for the kernel weights and the trend; the mixing structure, to which this theorem applies, lives on the unit lattice. Their conditions are weaker than ours, since only $\bar\alpha_{1,\infty}$ involves sets of unbounded size; this route would therefore relax the mixing assumption for the score CLT, but not for Corollary~\ref{cor:pointwise} and Lemma~\ref{lem:equic}, which still use the block coupling.
\end{remark}

The link between the central limit theorem for the score and that for the estimator is the following equicontinuity property of the score field transported to $T_\mu M$. For $v\in T_\mu M$ with $|v|\le\rho_0:=r-r_0$, let $P_v:T_{\exp_\mu v}M\to T_\mu M$ be parallel transport along $\tau\mapsto\exp_\mu(\tau v)$ and
\begin{gather*}
\tilde G_n(v)\ :=\ L_n^{-1}\sum_sK_h(s-s_0)\,\varphi\big(\alpha_s(t),v\big),\qquad\hat G_n:=\tilde G_n-\E\tilde G_n,\\
\varphi(\xi,v):=P_v\log_{\exp_\mu v}\xi .
\end{gather*}

\begin{lemma}[Stochastic equicontinuity of the transported score]\label{lem:equic}
Under Assumptions~\ref{A1}, \ref{A2b} and \ref{A2p}, let $(r_n)$ be deterministic with $a_n\le r_n\le\rho_0$. Then, with $m=\dim M$ and $C_\varphi$ the uniform Lipschitz constant of $\varphi(\xi,\cdot)$ on $\{|v|\le\rho_0\}$, for every $A$ large enough,
\[
\Prob\Big(\sup_{|v|\le r_n}\big|\hat G_n(v)-\hat G_n(0)\big|>\sqrt m\,\big(A+4C_\varphi\big)\,r_na_n\Big)\ \longrightarrow\ 0 .
\]
In particular $\sup_{|v|\le r_n}|\hat G_n(v)-\hat G_n(0)|=O_P(r_na_n)$, and the coupling cost is that of the single local event of Lemma~\ref{lemB}(a), $m_n\beta(b_n)\to0$, whatever $r_n$.
\end{lemma}

The proof (Section~S2.10 of the Supplement) proceeds via (i) a Bhattacharya--Patrangenaru-style linearization of the first-order condition, after transporting the score field to $T_\mu M$ by parallel transport; (ii) a central limit theorem for the score, using Bernstein blocks separated by bands, coupled by Berbee's lemma, and the Lindeberg--Feller theorem; and (iii) closing the remainder by a deterministic linearization of the transported mean field in normal coordinates and a stochastic equicontinuity bound on a shrinking ball.

\section{Beyond the convex ball: an exploratory look at an optimal-transport functional on the circle}\label{sec:thetaTr}

Proposition~\ref{prop:hess} shows that, under Assumption~\ref{A1}, the Fr\'echet mean cannot be smeary. Outside this regime, when the law of $\alpha_{s_0}(t)$ reaches the cut locus of its center, smeariness is a real geometric phenomenon, documented by \citet{hotz2015} and, in a form driven by curvature alone, by \citet{eltzner2019,eltzner2022}. Before concluding that Theorem~\ref{thm2} must be confined to the convex-ball regime, we ask, as an exploratory question and without any claim of generality, whether an alternative location functional, less directly tied to the second derivative of a squared-distance functional, might satisfy a central limit theorem under weaker conditions. The evidence below concerns a single one-parameter family on the circle, partly analytic and partly numerical; it motivates the choice made in this paper but proves nothing about other laws or other manifolds.

\subsection{A transport-based alternative}

\citet{hallin2024}, building on the polar factorization theorem of \citet{mccann1995,mccann2001} for optimal transport on Riemannian manifolds, construct, for a random element $Z$ of $S^m$, a distribution-free notion of center distinct from the Fréchet mean. Writing $F: S^{m}\to S^m$ for the a.s.-unique optimal transport map pushing the law of $Z$ forward to the uniform distribution, $Q:=F^{-1}$, and $H_z$ for the closed hemisphere of $S^m$ centered at $F(z)$, they define
\[
\theta_{Tr}\ :=\ \argmin_{z\in S^m}\ g(z),\qquad g(z):=\mathrm{Leb}\big(Q(H_z)\big)/\mathrm{Leb}(S^m).
\]
A structural remark offers a first, partial indication that $\theta_{Tr}$ might avoid the mechanism behind Fréchet smeariness: the boundary of $H_z$ lies at geodesic distance $\pi/2$ from $F(z)$, strictly short of the cut locus at distance $\pi$. We emphasize that this observation concerns only the geometry of $H_z$ itself and is not conclusive; we probe the question on an explicit family.

\subsection{A testable circle family and the curvature of the transport-based functional}

We work on $S^1$, where a member of the Hotz--Huckemann critical family can be given in closed, atom-free form: $f_B(x):=\frac1{2\pi}+B\cos(x)$, $x\in[-\pi,\pi)$, $B\in(0,1/(2\pi))$. By symmetry, $\theta_{Fr}=\theta_{Tr}=0$. At the antipode, $f_B(\pi)=\frac1{2\pi}-B\to\frac1{2\pi}$ as $B\to0^+$, the critical threshold at which the Fréchet mean's asymptotic variance, $\sigma^2/(2\pi B)^2$ by \citet[Thm.\ 4.2(i)]{hotz2015}, diverges.

On $S^1$ the optimal transport map to the uniform law for the cost $d_M^2$ is the monotone rearrangement, anchored by symmetry at $F(0)=0$. For $f_B$ with $b:=2\pi B\in(0,1)$ it is explicit,
\[
F(z)=2\pi\int_0^zf_B=z+b\sin z,\qquad F'(z)=1+b\cos z>0,\qquad Q=F^{-1}.
\]
The hemisphere $H_z$ is the arc of half-width $\pi/2$ around $F(z)$, so with $x_1\in(0,\pi/2)$ the solution of $x_1+b\sin x_1=\pi/2$ (that is, $Q(\pm\pi/2)=\pm x_1$),
\[
g(z)=\frac{Q(F(z)+\pi/2)-Q(F(z)-\pi/2)}{2\pi}.
\]
Differentiating twice and using $F''(0)=0$, $F'(0)=1+b$, $Q'=1/F'\circ Q$ and $Q''=-F''\circ Q/(F'\circ Q)^3$, the first-derivative term vanishes at $z=0$ and
\[
g''(0)\ =\ \frac{(1+b)^2}{2\pi}\Big[Q''(\tfrac\pi2)-Q''(-\tfrac\pi2)\Big]\ =\ \frac{b\,(1+b)^2\sin x_1}{\pi\,(1+b\cos x_1)^3}.
\]
Moreover $g(0)=x_1/\pi<\tfrac12<1-x_1/\pi=g(\pi)$, so $z=0$ is the global minimizer of $g$, in agreement with the symmetry argument. Table~\ref{tab:analytic} lists the antipodal density, this exact value of $g''(0)$, and the Fr\'echet variance factor. As $b\to0$, $x_1=\pi/2-b+O(b^3)$ and
\[
g''(0)\ =\ \frac b\pi\big(1+2b+O(b^2)\big)\ =\ 2B+O(B^2),\qquad\text{while}\qquad H=F_{\mathrm{Fr}}''(\mu)=2b=4\pi B .
\]
Both curvatures therefore vanish at the same linear rate in $B$, with $g''(0)/H\to1/(2\pi)$: on this family, the transport-based functional becomes flat at the same critical configuration at which the Fr\'echet mean's asymptotic variance factor $(2\pi B)^{-2}=4/H^2$ diverges. This is an exact statement for the one-parameter family $f_B$; it says nothing about other laws.

\begin{table}[h]
\centering
\caption{Circle family $f_B$: exact curvature $g''(0)$ of the transport-based functional, and the Fréchet variance factor $(2\pi B)^{-2}$, as $B\to0$.}
\label{tab:analytic}
\begin{tabular}{@{}rrrr@{}}
\toprule
$B$ & $f_B(\pi)$ & $g''(0)$ & Fréchet variance factor $(2\pi B)^{-2}$ \\
\midrule
0.150 & 0.0092 & 0.2027 & 1.13 \\
0.060 & 0.0992 & 0.1477 & 7.04 \\
0.015 & 0.1442 & 0.0348 & 112.6 \\
0.008 & 0.1512 & 0.0175 & 395.8 \\
0.001 & 0.1582 & 0.0020 & 25330 \\
\bottomrule
\end{tabular}
\end{table}

\subsection{Monte Carlo evidence on the rate}

A positive curvature does not by itself give a $\sqrt n$ central limit theorem: it also matters how smooth the empirical criterion is. We therefore examine the plug-in estimator directly. Given a sample $z_1,\ldots,z_n$ from $f_B$, the empirical transport map matches the sorted sample to the $n$ equally spaced points of the circle by the cyclic shift of least squared geodesic cost; $\hat Q$ is the piecewise-linear interpolation of the matched pairs, and $\hat\theta_{Tr,n}:=\hat Q(\hat y)$ with $\hat y$ the minimizer of $y\mapsto\hat Q(y+\pi/2)-\hat Q(y-\pi/2)$ over a fine grid. The Fr\'echet mean is computed by the Karcher iteration. Table~\ref{tab:mc} reports $n\,\mathrm{Var}(\hat\theta_n)$ for sample sizes from $10^2$ to about $10^5$.

\begin{table}[h]
\centering
\caption{Monte Carlo value of $n\,\mathrm{Var}(\hat\theta_n)$ for the plug-in transport-based estimator ($\hat\theta_{Tr,n}$) and the Fr\'echet mean ($\hat\theta_{Fr,n}$) on the circle family. Replications: $2000,2000,1500,1000,500,300$ from the smallest to the largest $n$. The last row is the least-squares slope of $\log\{n\,\mathrm{Var}\}$ on $\log n$.}
\label{tab:mc}
\begin{tabular}{@{}rrrrr@{}}
\toprule
 & \multicolumn{2}{c}{$B=0.15$} & \multicolumn{2}{c}{$B=0.06$} \\
\cmidrule(lr){2-3}\cmidrule(lr){4-5}
$n$ & Tr & Fr & Tr & Fr \\
\midrule
100 & 10.7 & 1.57 & 21.7 & 19.4 \\
400 & 19.2 & 1.53 & 38.6 & 17.0 \\
1\,600 & 28.7 & 1.58 & 58.0 & 16.9 \\
6\,400 & 43.2 & 1.54 & 83.4 & 18.0 \\
25\,600 & 58.0 & 1.49 & 126.0 & 17.8 \\
102\,400 & 111.5 & 1.64 & 173.4 & 18.4 \\
\midrule
slope & 0.32 & $\approx0$ & 0.29 & $\approx0$ \\
\bottomrule
\end{tabular}
\end{table}

For the Fr\'echet mean, $n\,\mathrm{Var}$ is flat in $n$ (and close to the theoretical value $4\sigma^2/H^2$), the signature of a $\sqrt n$ rate. For the transport-based plug-in estimator, $n\,\mathrm{Var}$ keeps increasing over three orders of magnitude of $n$, with a log-log slope of $0.32$ and $0.29$, close to $1/3$. This is the behavior of a cube-root rate, $\hat\theta_{Tr,n}-\theta_{Tr}=O_P(n^{-1/3})$, and not of a $\sqrt n$ rate. A heuristic explanation is that $y\mapsto\hat Q(y+\pi/2)-\hat Q(y-\pi/2)$ is a rough process, the increments of the empirical quantile process behaving like those of a Brownian bridge: its fluctuation over a window of width $\delta$ is of order $\sqrt{\delta/n}$, while the drift is $g''\delta^2/2$, and the two balance at $\delta\asymp n^{-1/3}$, as in Chernoff-type asymptotics for non-smooth criteria. We have not proved this; the simulation is for one implementation of the estimator, and a smoothed version of $\hat Q$ could behave differently. What the experiment does show is that a positive curvature of $g$ is not enough for a $\sqrt n$ central limit theorem for the plug-in estimator, even at $B=0.15$ where the Fr\'echet mean is well behaved.

\paragraph{Dependence on the dimension of the sphere (analytic).} The factor $(2\pi B)^{-2}$ of Table~\ref{tab:analytic} equals $4/H^2$ on the circle, where $H=F''(\mu)=4\pi B$. The same computation can be done on $S^m$, $m\ge1$, for the rotation-invariant family with density $\omega_m^{-1}(1+b\cos\theta)$ with respect to the uniform measure, $\theta=d_M(\xi,\mu)$, $0<b\le1$ ($b=2\pi B$ for $m=1$). By symmetry $\mu$ is the pole and $H=h_m(b)I_m$. Taking the trace of the Hessian formula $\mathrm{Hess}\,d_M(\xi,\cdot)^2(\mu)=2uu^\top+2\theta\cot\theta\,(I-uu^\top)$ gives $h_m=\tfrac2m\E[1+(m-1)\theta\cot\theta]$. Under the uniform law $\E_0[\theta\cot\theta]=-1/(m-1)$ (integration by parts), so $h_m=0$; since $\E_b[g]=\E_0[g(1+b\cos\theta)]$ and $\E_0\cos\theta=0$, the identity is exactly linear in $b$:
\[
h_m(b)=\frac{\pi(m-1)\,W_{m-2}}{m^2\,W_{m-1}}\;b\ \ (m\ge2;\ h_1(b)=2b\text{ directly}),\quad W_k:=\int_0^\pi\sin^k\theta\,d\theta ,
\]
which gives $h_1=2b$, $h_2=\pi^2b/8$, $h_3=8b/9$. The Fr\'echet variance factor $4/h_m(b)^2=C_m\,b^{-2}$ therefore depends on the dimension through
\[
C_1=1,\qquad C_2=256/\pi^4\approx2.63,\qquad C_3=81/16\approx5.06,\qquad C_4\approx8.31,
\]
(checked by numerical integration), so that for the same perturbation size $b$ the Fr\'echet mean is less stable in higher dimension, and the asymptotic covariance is $4h_m^{-2}\,\sigma_m^2\,I_m$ with $\sigma_m^2=\E\theta^2/m$. We did not compute the curvature $g''(0)$ of the transport-based functional for $m\ge2$.


\paragraph{Dependence on the dimension of the sphere (Monte Carlo).} To illustrate the analytic formula $4\sigma_m^2/h_m(b)^2$ for the variance of each tangent coordinate of $\hat\theta_{Fr,n}$ on $S^m$, we simulated samples from the density $\omega_m^{-1}(1+b\cos\theta)$ with $b=0.95$ (the value $b=0.95$ keeps the density small near the antipode, where the sample Fr\'echet function has few local minima), computed the Fr\'echet mean by the Karcher iteration started from the extrinsic mean and from six sample points, retaining the minimizer of the empirical criterion, and report in Table~\ref{tab:mcdim} $n$ times the empirical variance of the tangent coordinates of $\hat\theta_{Fr,n}$ at the pole.

\begin{table}[h]
\centering
\caption{Monte Carlo variance $n\,\mathrm{Var}$ of one tangent coordinate of the Fr\'echet mean on $S^m$, $b=0.95$, against the theoretical value $4\sigma_m^2/h_m(b)^2$ (the replicates are $800$ for $n=300$ and $400$ for $n=1200$).}
\label{tab:mcdim}
\begin{tabular}{@{}rrrr@{}}
\toprule
$m$ & $n$ & Monte Carlo & Theory \\
\midrule
1 & 300 & 1.47 & 1.54 \\
1 & 1200 & 1.60 & 1.54 \\
2 & 300 & 2.79 & 2.57 \\
2 & 1200 & 2.53 & 2.57 \\
3 & 300 & 3.75 & 3.64 \\
3 & 1200 & 3.60 & 3.64 \\
\bottomrule
\end{tabular}
\end{table}

The simulated variance agrees with the formula within the Monte Carlo error and increases with the dimension: for the same perturbation size, the variance of each coordinate grows from $1.5$ on the circle to $2.6$ on $S^2$ and $3.6$ on $S^3$. For smaller values of $b$ the sample Fr\'echet function has several local minima and the estimator has to be computed by global minimization; we have not investigated this regime. The transport-based functional is not available in closed form on $S^m$, $m\ge2$, so this illustration concerns the Fr\'echet mean only.

\subsection{Conclusion}

On the circle family $f_B$ the evidence is of two kinds. Analytically, the curvature of the transport-based functional vanishes at the same linear rate in $B$ as the Fr\'echet Hessian, so $\theta_{Tr}$ gains no non-degeneracy at the critical configuration. In simulation, the plug-in estimator of $\theta_{Tr}$ shows a cube-root rather than a $\sqrt n$ rate even away from it. Together these give no support to $\theta_{Tr}$ as a route to extending the central limit theorem beyond the convex-ball regime of Assumption~\ref{A1}, and we retain Assumption~\ref{A1} as a hypothesis of Theorem~\ref{thm2}. The first statement is exact but confined to one family; the second is a numerical observation about one implementation. Whether another location functional, a smoothed estimator, or another family of laws behaves differently is left open.

A structural remark explains why we do not expect the transport route to be a simple remedy. The Hessian of the Fréchet functional at its minimizer is the explicit expectation $H=\E\,\mathrm{Hess}\,d_M(\alpha_{s_0}(t),\cdot)^2(\mu)$ of a known smooth function of the data, and Proposition~\ref{prop:hess} bounds it from below under Assumption~\ref{A1} by a quantity depending only on the geometry. Like any such expectation it depends on the whole law of $\alpha_{s_0}(t)$, not on a small neighborhood of $\mu$. The functional $g$ defining $\theta_{Tr}$, by contrast, is built from the optimal transport map $F$ onto the uniform distribution, the solution of a Monge--Amp\`ere-type equation which depends on the law, and on the geometry of the whole sphere including its cut locus, through a nonlinear and nonlocal map. We know of no lower bound on its curvature analogous to Proposition~\ref{prop:hess}. This is a difference in explicitness and in available control, not a proof that no such bound exists.

\section{Simulations}\label{sec:sim}

\subsection{Consistency rate}\label{sec:simrate}

\begin{figure}[h]
\centering
\includegraphics[width=0.62\textwidth]{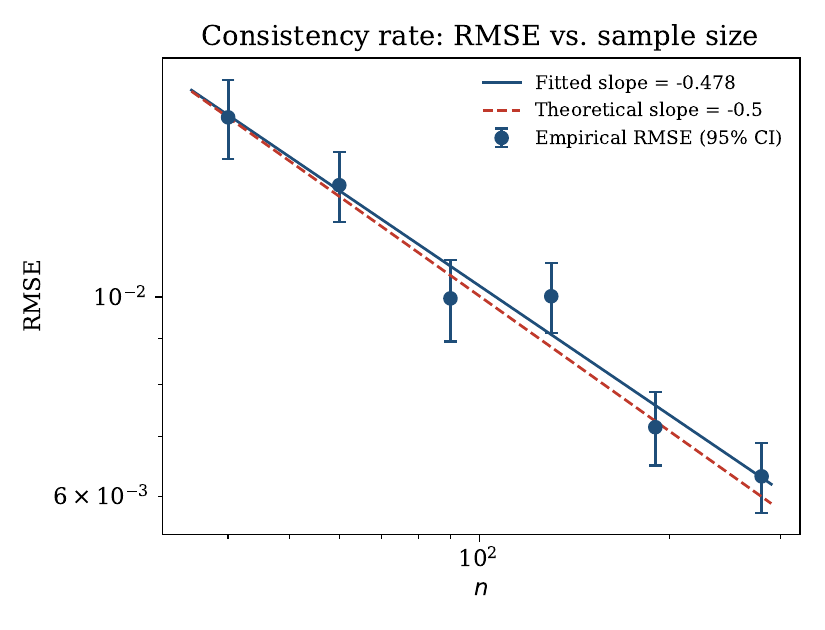}
\caption{RMSE against sample size $n$, log-log scale, with 95\% confidence intervals from the delta method. The fitted slope ($-0.478$) closely tracks the theoretically predicted rate $n^{-1/2}$ (dashed).}
\label{fig:rate}
\end{figure}

We simulate a spatial field on $M=S^2$ on an $n\times n$ grid, with trend $\mu(u,v)=\exp_{p_0}(0.6(u-\tfrac12)e_1+0.6(v-\tfrac12)e_2)$ and finite-range ($m=1$) moving-average tangent noise, exactly finitely dependent and hence satisfying Assumption~\ref{A2b} for every $\theta$. The local estimator is the Karcher mean, Epanechnikov-weighted with bandwidth $h_n=1.3\,n^{-1/2}$, the rate balancing bias and stochastic error under $\beta_H=1$. RMSE is computed at three evaluation points, averaged over 35 Monte Carlo replications per sample size; Table~\ref{tab:rate} reports the resulting values, and Figure~\ref{fig:rate} plots them on a log-log scale against the theoretically predicted rate.

\begin{table}[h]
\centering
\caption{Bandwidth, effective local sample size $L_n$, and RMSE of $\hat\mu_n$ at the evaluation points, for the bandwidth rule $h_n=1.3\,n^{-1/2}$.}
\label{tab:rate}
\begin{tabular}{@{}rrrr@{}}
\toprule
$n$ & $h$ & $L_n=n^2h^2$ & RMSE \\
\midrule
40  & 0.206 & 67.6  & 0.01587 \\
60  & 0.168 & 101.4 & 0.01333 \\
90  & 0.137 & 152.1 & 0.00997 \\
130 & 0.114 & 219.7 & 0.01003 \\
190 & 0.094 & 321.1 & 0.00717 \\
280 & 0.078 & 473.2 & 0.00632 \\
\bottomrule
\end{tabular}
\end{table}

A weighted log-log regression of RMSE against $n$ gives slope $-0.478$ (95\% CI $[-0.563,-0.393]$, $R^2=0.968$), consistent with the predicted rate $n^{-1/2}$ and excluding, at conventional levels, a slope of $0$ or of $-1$.

Figure~\ref{fig:rate} represents the RMSE of $\hat\mu_n$ against $n$ on a log-log scale, together with the fitted regression line and the theoretical rate $n^{-1/2}$: the two lines track each other closely across the entire range of sample sizes considered.

\begin{figure}[h]
\centering
\includegraphics[width=0.5\textwidth]{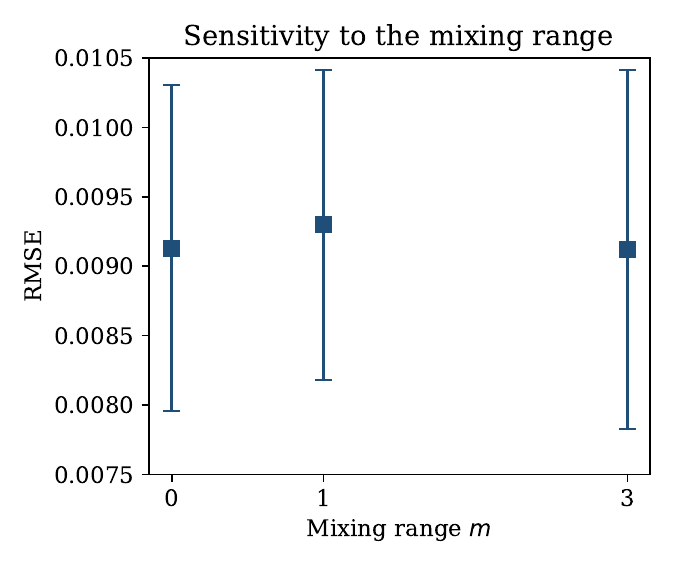}
\caption{RMSE (with 95\% CI) as a function of the moving-average mixing range $m$, at fixed $n=130$. No systematic trend is visible.}
\label{fig:mixing}
\end{figure}

\emph{Sensitivity to the mixing range.} Since Theorem~\ref{thm1} imposes no restriction beyond Assumption~\ref{A2c} on the dependence structure, the rate should not depend on the specific range $m$ of the underlying moving-average dependence, only on the threshold being satisfied, which any finite $m$ does automatically here ($\beta(k)=0$ for $k>m$). Holding $n=130$ and $h$ fixed at the rate above, and varying $m\in\{0,1,3\}$ (50 replications each), Table~\ref{tab:mixing} and Figure~\ref{fig:mixing} report the resulting RMSE:

\begin{table}[h]
\centering
\caption{RMSE of $\hat\mu_n$ at $n=130$, $h=1.3\,n^{-1/2}$, as the moving-average mixing range $m$ varies.}
\label{tab:mixing}
\begin{tabular}{@{}rrr@{}}
\toprule
$m$ & RMSE & s.e. \\
\midrule
0 & 0.00913 & 0.00060 \\
1 & 0.00930 & 0.00057 \\
3 & 0.00912 & 0.00066 \\
\bottomrule
\end{tabular}
\end{table}

The three estimates agree within one standard error of one another, consistent with the theory's prediction that the rate is insensitive to the specific dependence range once the threshold condition holds.

Figure~\ref{fig:mixing} represents the RMSE of $\hat\mu_n$ as a function of the mixing range $m$, at fixed $n$ and $h$: the three points lie within one another's confidence intervals, with no visible upward or downward pattern as $m$ increases.

\subsection{Asymptotic normality and coverage}\label{sec:thm2-sim}

Testing the central limit theorem requires isolating its variance component from the bias term already validated in \S\ref{sec:simrate}. We use a trend that is exactly constant, $\mu(u,v)\equiv p_0$, within a disk of radius $\varrho_0=0.2$ around the evaluation point $(0.5,0.5)$, and fix the bandwidth at $h=0.10<\varrho_0$ (Assumption~\ref{A2p} asks for $h_n\to0$, but with a locally constant trend the score bias is zero for any $h<\varrho_0$, and a fixed $h$ isolates the variance; $L_n$ still grows with $n$): the kernel window then never leaves the flat region, so the score bias of \S\ref{sec:thm2} vanishes identically, by construction, at every sample size. This isolates the term Theorem~\ref{thm2} makes a claim about, and lets us study how the CLT approximation improves with $L_n$ without the bias term entangled in the comparison.

\begin{figure}[h]
\centering
\includegraphics[width=0.62\textwidth]{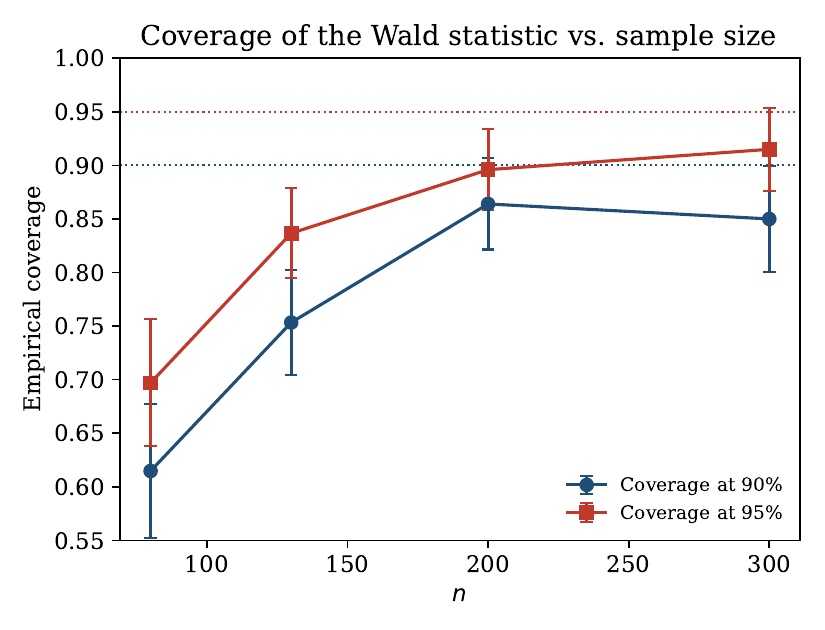}
\caption{Empirical coverage of the 90\% and 95\% asymptotic confidence regions against sample size, with 95\% confidence intervals for the coverage itself. Dotted lines mark the nominal levels.}
\label{fig:coverage}
\end{figure}

\begin{figure}[h]
\centering
\includegraphics[width=0.42\textwidth]{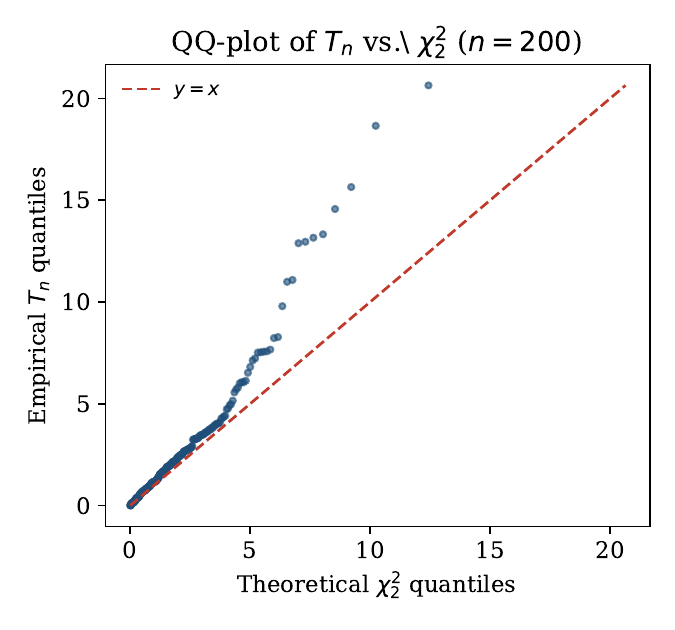}
\caption{QQ-plot of the empirical quantiles of $T_n$ against the theoretical $\chi^2_2$ quantiles, at $n=200$. Points close to the $y=x$ line indicate good agreement with the limiting distribution of Theorem~\ref{thm2}.}
\label{fig:qq}
\end{figure}

At each replication, we compute $\hat\mu_n$, a finite-difference estimate $\hat H$ of the local Hessian (central differences in an orthonormal tangent frame, step $0.02$), and a truncated spatial HAC-type estimator of $\Sigma$,
\[
\hat\Sigma := \hat L^{-1}\sum_s\sum_{s':\|s-s'\|_\infty\le3}K_h(s-s_0)K_h(s'-s_0)\,\mathrm{score}(s)\,\mathrm{score}(s')^\top,
\]
where $\hat L:=\sum_sK_h(s-s_0)$, 
with $\mathrm{score}(s):=\log_{\hat\mu_n}(\alpha_s(t))$. The Wald-type statistic
\[
T_n := \hat L\cdot v^\top\Big(\tfrac12\hat H\,\hat\Sigma^{-1}\,\tfrac12\hat H\Big)v, \qquad v:=\log_{\hat\mu_n}(\mu),
\]
would converge to $\chi^2_{\dim M}=\chi^2_2$, by Theorem~\ref{thm2} and Slutsky's lemma, if $\Sigma$ were nonsingular and $\hat H$ and $\hat\Sigma$ were consistent. The consistency of these plug-in estimators, with a fixed finite-difference step and a fixed truncation lag, is not established in this paper, so the coverage study below is a numerical illustration of how well the limit law of Theorem~\ref{thm2} calibrates a simple plug-in procedure, not a validated inferential method. We report empirical coverage across four sample sizes (250 replications each, except $n=300$: 200) in Table~\ref{tab:coverage}; Figure~\ref{fig:coverage} plots the same coverage values against $n$, and Figure~\ref{fig:qq} checks the distributional claim itself via a QQ-plot at $n=200$.

\begin{table}[h]
\centering
\caption{Empirical coverage of the asymptotic Wald statistic $T_n$ against its nominal $\chi^2_2$ reference (mean $2$, median $1.386$), across four sample sizes; standard errors in parentheses.}
\label{tab:coverage}
\begin{tabular}{@{}rrrrr@{}}
\toprule
$n$ & Mean $T_n$ & Median $T_n$ & Coverage 90\% & Coverage 95\% \\
\midrule
80  & 36.28$^*$ & 3.26 & 0.615 (0.032) & 0.697 (0.030) \\
130 & 3.63  & 2.14 & 0.753 (0.025) & 0.837 (0.021) \\
200 & 2.60  & 1.68 & 0.864 (0.022) & 0.896 (0.019) \\
300 & 2.40  & 1.76 & 0.850 (0.025) & 0.915 (0.020) \\
\bottomrule
\end{tabular}
\end{table}

\noindent$^*$The mean at $n=80$ is driven by a heavy right tail from occasional near-singular $\hat\Sigma$ at this sample size (19 of 250 replications were dropped for a non-invertible or non-finite statistic); the median is far more representative of the typical replication and is already close to the theoretical value.

Coverage rises from visibly below nominal at $n=80$ to close to nominal by $n=200$, with the $n=200$-to-$300$ step within Monte Carlo noise of one another, which is compatible with a slowly vanishing finite-sample effect. Since the consistency of the plug-in estimators of $H$ and $\Sigma$ is not established, and the HAC truncation lag is fixed, these results do not rule out a persistent calibration bias in more general settings. Part of the undercoverage at small $n$ is expected in any case: the plug-in Wald statistic is known to be inflated when $H$ and $\Sigma$ are estimated rather than known exactly, an effect classically documented for Hotelling-type statistics \citep{hotelling1931}. We did not pursue a finite-sample correction (e.g., an $F$-type reference distribution, or a bias-corrected $\hat\Sigma$) here.

Figure~\ref{fig:coverage} represents the empirical coverage of the 90\% and 95\% confidence regions as a function of $n$: both curves rise toward their respective nominal levels (dotted lines) as the sample size grows, with the largest gap at $n=80$ and near-nominal coverage from $n=200$ onward.

Figure~\ref{fig:qq} represents a QQ-plot comparing the empirical quantiles of $T_n$ to the theoretical $\chi^2_2$ quantiles at $n=200$: the points track the diagonal closely across most of the range, with mild departure only in the extreme upper tail, where Monte Carlo quantile estimates are inherently least precise.

\section{Real-data illustration: wave direction in the Adriatic Sea}\label{sec:realdata}

We illustrate the estimator and its inferential machinery on a real spatially dependent circular field, $M=S^1$, rather than a simulated one, to show that Theorems~\ref{thm1} and~\ref{thm2} apply directly, without reformulation, to a genuine directional dataset.

\subsection{Data}

The data record the direction of sea waves, $D_m$ (degrees from North), forecast by the ISPRA Mediterranean Coastal Wave Forecasting system \citep{inghilesi2016} over the Adriatic Sea, a deterministic numerical model driven by surface wind forecasts and solved on a fixed $10\times10$\,km grid; we work with the subset over the Adriatic Sea proper, $N_n=1494$ grid sites, packaged and distributed, together with the companion significant wave height $H_{m0}$, by \citet{jonalasinio2020} in the \texttt{CircSpaceTime} R package. We use the four available time snapshots spanning 5--7 May 2010, which record the decay of a storm: mean $H_{m0}$ falls from $1.96$\,m (5 May, 12:00, mostly in the ``storm'' regime) to $0.41$\,m (7 May, 12:00, entirely ``calm''), a genuine, naturally occurring transition rather than one constructed for the illustration. Because only four, widely and irregularly spaced time points are available, we do not attempt a joint spatio-temporal kernel average over $t$; instead we treat each snapshot as a separate realization of the purely spatial trend $\mu(s_0):=\argmin_{p\in S^1}\E[d_M(D_m(s_0),p)^2]$, estimated by the local Fréchet mean $\hat\mu_n(s_0)$ of Section~\ref{sec:framework} with $d=2$ (longitude, latitude) and no time-localization.

\subsection{Bandwidth}

We selected the bandwidth $h$ by leave-one-out cross-validation of the squared geodesic residual $d_M(D_m(s),\hat\mu_{n,-s}(s))^2$, over the 5 May (storm) snapshot. The criterion is minimized by $h\approx0.12^\circ$, but at that bandwidth $228$ of the $1494$ sites ($15\%$), concentrated near the irregular coastline of the domain, have fewer than four active neighbors and are left without an estimate; this is a known artifact of leave-one-out bandwidth selection under strong fine-scale spatial dependence, which rewards near-interpolation without regard to whether the resulting estimator is defined over the whole domain. We instead use $h=0.25^\circ$ (about $3\%$ of the domain's $7.5^\circ$ longitudinal extent), the smallest round value giving every site at least four active neighbors ($21$ on average, away from the boundary) and hence a uniquely defined estimate over the entire basin, while remaining short of the next cross-validation value tried ($0.30^\circ$); this is a pragmatic, domain-coverage-driven choice rather than a fully automated one, stated here as such.

\subsection{Estimated trend}

\begin{figure}[h]
\centering
\includegraphics[width=0.95\textwidth]{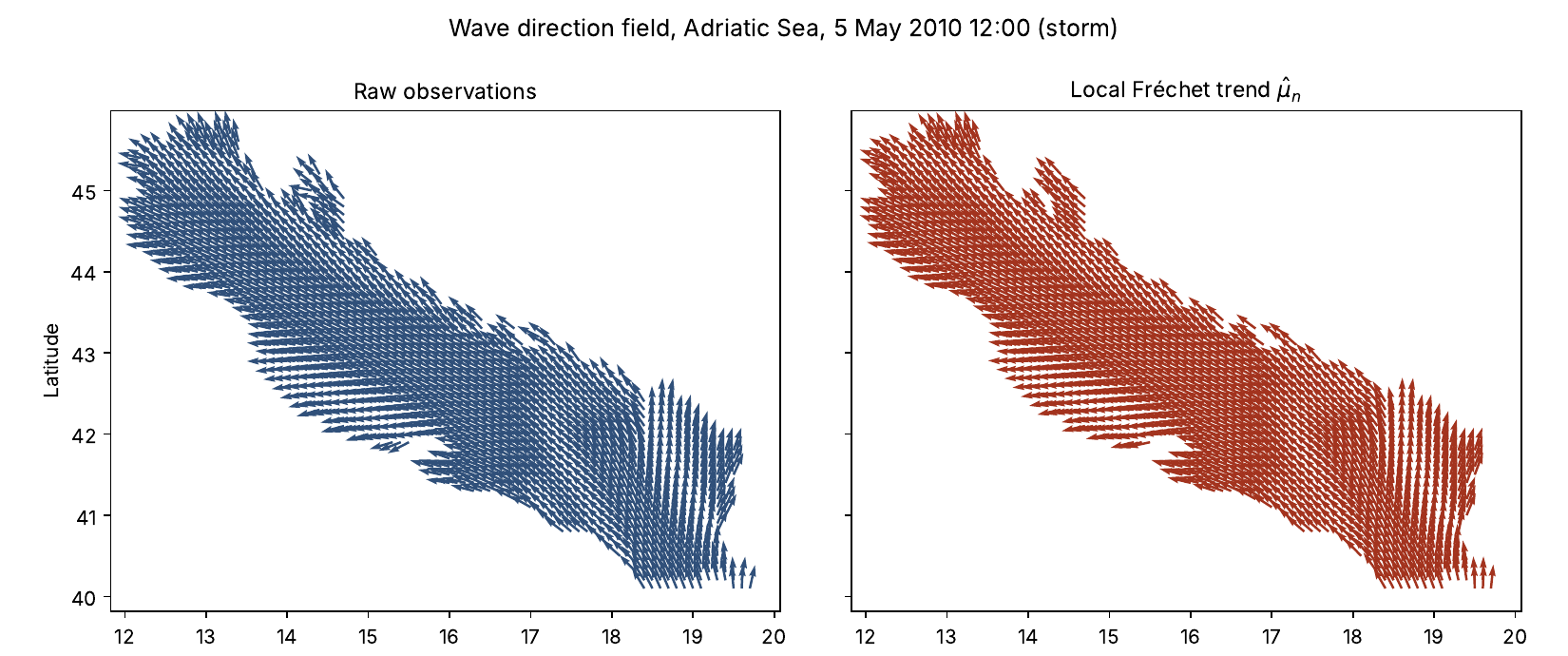}
\caption{Observed (left) and locally Fréchet-smoothed (right) wave direction field, Adriatic Sea, 5 May 2010, 12:00 (storm snapshot, mean $H_{m0}=1.96$\,m). Arrows point in the direction $D_m$; bandwidth $h=0.25^\circ$.}
\label{fig:storm}
\end{figure}

Figure~\ref{fig:storm} shows the storm snapshot: the raw field is already largely coherent, a single along-basin direction pattern consistent with a storm-forcing wind acting over the whole Adriatic, and the local Fréchet trend reproduces this pattern while removing small-scale jitter, most visible near the basin's southern end.

\begin{figure}[h]
\centering
\includegraphics[width=0.95\textwidth]{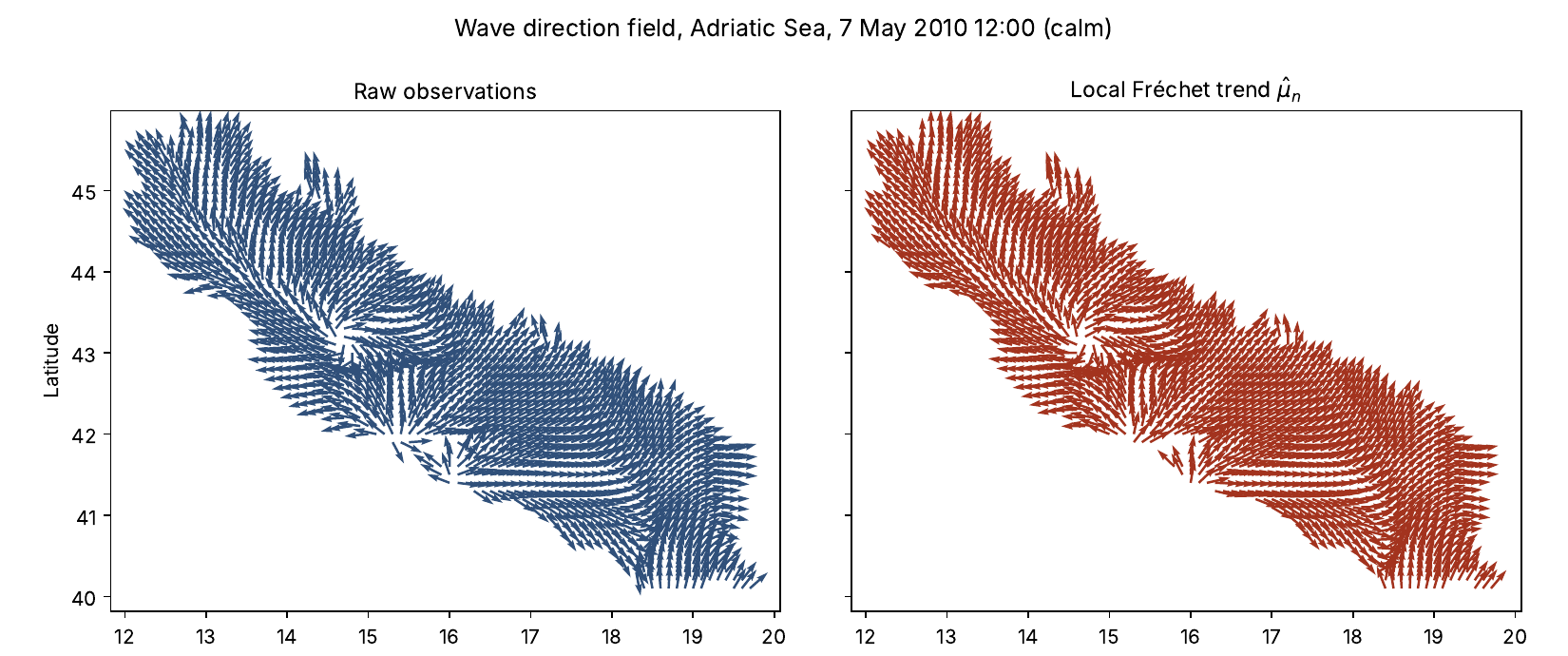}
\caption{Observed (left) and locally Fréchet-smoothed (right) wave direction field, Adriatic Sea, 7 May 2010, 12:00 (calm snapshot, mean $H_{m0}=0.41$\,m). Same bandwidth as Figure~\ref{fig:storm}.}
\label{fig:calm}
\end{figure}

Figure~\ref{fig:calm} shows the calm snapshot, two days later: with the storm forcing gone, directions are set by weaker, more locally variable residual swell, and the raw field is visibly noisier, in particular around a confluence near $(14.8^\circ\mathrm{E},43.0^\circ\mathrm{N})$ where waves arriving from different parts of the basin meet. The local Fréchet trend recovers this confluence as a coherent large-scale feature that is considerably harder to see in the raw arrows alone: exactly the setting, low signal-to-noise at the site level, in which the estimator is most useful.

\begin{figure}[h]
\centering
\includegraphics[width=0.5\textwidth]{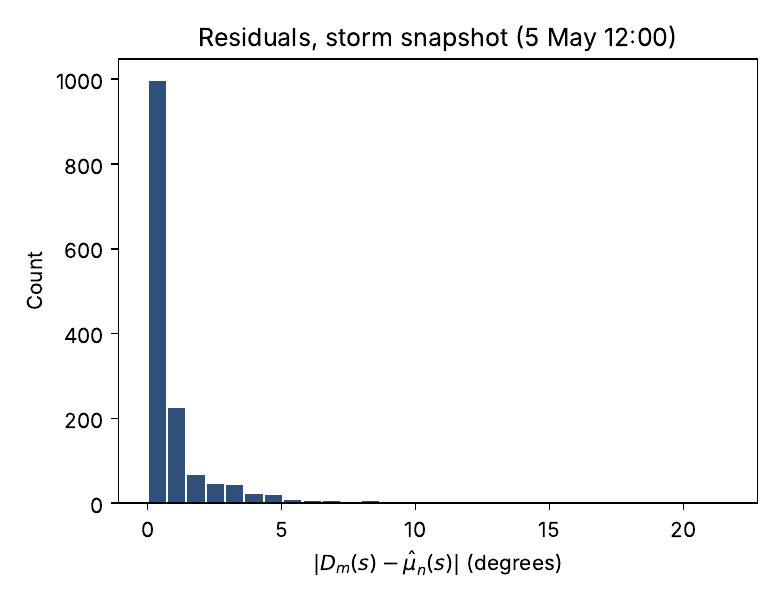}
\caption{Distribution of the geodesic residual $d_M(D_m(s),\hat\mu_n(s))$, storm snapshot, $h=0.25^\circ$.}
\label{fig:resid}
\end{figure}

Figure~\ref{fig:resid} quantifies this for the storm snapshot: the median residual is $0.42^\circ$ and the mean is $1.07^\circ$, with $90\%$ of sites within $2.94^\circ$ of the local trend; a small number of sites, under $1\%$, exceed $10^\circ$, consistent with isolated local features (small islands, coastline irregularities) rather than a systematic lack of fit.

\subsection{Pointwise confidence intervals}

Table~\ref{tab:realdata} applies, for illustration only, the plug-in Wald-type interval suggested by Theorem~\ref{thm2} to the storm snapshot (its asymptotic validity is not established here; see \S\ref{sec:thm2-sim}), at four representative sites spanning the basin. We estimate the Hessian $\hat H$ by central finite differences of the local objective and $\hat\Sigma$ by the same truncated spatial HAC-type estimator used in \S\ref{sec:thm2-sim} (cutoff $3$ grid cells $\approx0.3^\circ$), and report $\hat\mu_n(s_0)\pm1.96\sqrt{4\hat\Sigma/(\hat H^2\hat L_n)}$.

\begin{table}[h]
\centering
\caption{Illustrative pointwise plug-in $95\%$ intervals for the wave direction trend $\mu(s_0)$, storm snapshot, $h=0.25^\circ$; with $\hat L_n\approx7.6$ they should be read as exploratory (see \S\ref{sec:realscope}). $\hat L_n$ is the effective local sample size (identical at these four interior sites, which have the same local site density).}
\label{tab:realdata}
\begin{tabular}{@{}lrrrr@{}}
\toprule
Site & $\hat\mu_n(s_0)$ & s.e. & $95\%$ CI & $\hat L_n$ \\
\midrule
North Adriatic ($13.0^\circ$E, $45.3^\circ$N) & $319.95^\circ$ & $1.85^\circ$ & $[316.33^\circ,323.58^\circ]$ & $7.59$ \\
Central ($15.3^\circ$E, $43.0^\circ$N)        & $295.92^\circ$ & $0.65^\circ$ & $[294.64^\circ,297.19^\circ]$ & $7.59$ \\
Mid-South ($16.8^\circ$E, $41.6^\circ$N)      & $298.42^\circ$ & $0.63^\circ$ & $[297.19^\circ,299.65^\circ]$ & $7.59$ \\
South tip ($18.5^\circ$E, $40.4^\circ$N)      & $331.34^\circ$ & $1.56^\circ$ & $[328.27^\circ,334.40^\circ]$ & $7.59$ \\
\bottomrule
\end{tabular}
\end{table}

The intervals are narrow, under $2^\circ$ of half-width at every site, reflecting a strongly spatially coherent storm field: $\hat\Sigma$ is small relative to $\hat H^2$ because neighboring sites within the kernel window point in nearly the same direction. The two northernmost and southernmost sites, closer to the basin's ends where the coastline constrains the wave field and the along-basin forcing is less uniform, have visibly wider intervals than the two central sites, a pattern consistent with the qualitative impression of Figure~\ref{fig:storm}.

\subsection{Scope of the illustration}\label{sec:realscope}

\begin{figure}[h]
\centering
\includegraphics[width=0.85\textwidth]{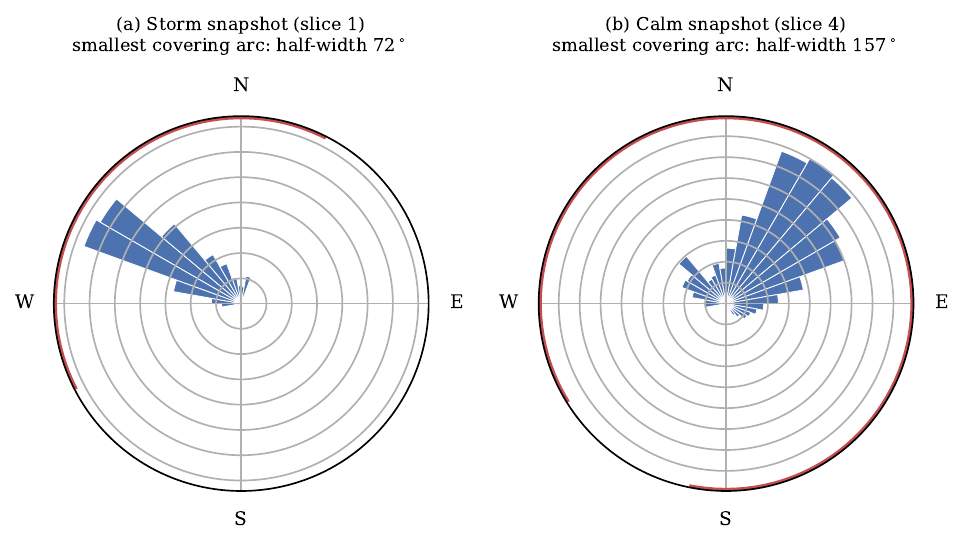}
\caption{Circular histograms (10$^\circ$ bins) of the wave directions over the $1494$ sites for (a) the storm snapshot and (b) the calm snapshot. The red arc on the outer circle is the smallest arc containing all directions; Assumption~\ref{A1} requires its half-width to be below $90^\circ$.}
\label{fig:circhist}
\end{figure}

\paragraph{Checking the convexity condition.} Assumption~\ref{A1} requires the support of $\alpha_s(t)$ to lie in a ball of radius $r_0<\pi/2$ on $S^1$, which is flat with injectivity radius $\pi$, that is, in an arc of total width below $\pi$. With a single realization of the field the law of $\alpha_s(t)$ cannot be inspected, so we use the directions over the $1494$ sites as an empirical diagnostic (Figure~\ref{fig:circhist}). In the storm snapshot all directions lie in an arc of half-width $72^\circ$, consistent with Assumption~\ref{A1} (any $r_0\in[72^\circ,90^\circ)$ will do). In the calm snapshot the directions spread over an arc of half-width $157^\circ$, a bulk toward the north-east and a minority from the north-west, so that Assumption~\ref{A1} fails for the field as a whole. Locally, however, within kernel windows of radius $0.25^\circ$ the smallest covering arc has median half-width $17^\circ$ and half-width below $90^\circ$ in $96.5\%$ of the windows. Since Theorem~\ref{thm2} imposes the condition globally, it formally covers the storm snapshot, to which the intervals of Table~\ref{tab:realdata} are applied, and not the calm one; a local version of the condition, discussed in Section~\ref{sec:registration}, would extend it.

Several caveats limit what this illustration shows. The effective local sample size is small, $\hat L_n\approx7.6$, far from the asymptotic regime of Theorem~\ref{thm2}; the bandwidth was chosen for domain coverage, not by undersmoothing, so Assumption~\ref{A5} is not checked and the bias of the intervals is not controlled; and the mixing condition and Assumption~\ref{Acov} cannot be verified on a single realization. The intervals of Table~\ref{tab:realdata} are therefore exploratory summaries of local variability, not calibrated confidence intervals. Two further caveats concern the data themselves. First, $D_m$ is itself the output of a deterministic numerical wave model, not a direct physical measurement: the ``noise'' removed by $\hat\mu_n$ reflects small-scale model variability (local bathymetry, coastline effects, nonlinear wave interactions) rather than measurement error, though the two are statistically indistinguishable from the estimator's point of view. Second, with only four time snapshots and no independent replication of the spatial field, we cannot assess the empirical coverage of the intervals in Table~\ref{tab:realdata} as we did in \S\ref{sec:thm2-sim}; that validation is the role of the simulations, not of this section. What the real-data application shows is narrower but still useful: that the estimator, the bandwidth-selection diagnostic, and the plug-in confidence interval of Theorem~\ref{thm2} all run unmodified on a genuine manifold-valued spatial field and produce a trend and an uncertainty quantification that are both numerically stable and qualitatively consistent with the known physics of storm-driven wave fields.

\section{Discussion and an open problem: spatial registration}\label{sec:registration}

We have given a pointwise asymptotic theory, uniform consistency and a central limit theorem, for the local Fr\'echet estimator of a spatially varying, manifold-valued trend under $\beta$-mixing. Two limitations deserve to be stated plainly. First, Assumption~\ref{A1} is strong: on the sphere it confines the support to a ball of radius below $\pi/4$, that is, to a set of diameter below $\pi/2$. It is stated through a ball because the proofs use a metric-entropy bound and the Hessian bound of Proposition~\ref{prop:hess} on a ball. A formulation through the diameter of a geodesically convex support set might cover more cases (see the paragraph below), and the Hessian bound of Proposition~\ref{prop:hess} should extend to it with the diameter in place of $r_0+r$; we have not verified this. A local version of the condition, imposed only on the sites entering a kernel window, would be natural for fields whose range varies strongly over the domain, as in the calm snapshot of \S\ref{sec:realdata}. Second, Section~\ref{sec:thetaTr} shows that the obstruction beyond the convex-ball regime is genuine, in the sense that a natural transport-based alternative does not remove it.

\paragraph{Which data types satisfy Assumption~\ref{A1}?} (i)~\emph{Circular data} ($S^1$, $\kappa=0$): A1 asks for $r<\pi/2$, that is, the support lies in a closed arc of half-width $r_0<\pi/2$, equivalently in an open half-circle, equivalently $0\notin\mathrm{conv}\{e^{i\theta}\}$ over the support (the check of \S\ref{sec:realdata}). It is sufficient, not necessary, for non-degeneracy: for a density $f$ on the circle, $\mathrm{Hess}F(\mu)=2\big(1-2\pi f(\mu+\pi)\big)$, which is positive iff $f(\mu+\pi)<1/(2\pi)$. (ii)~\emph{Compositions with the square-root (Hellinger) embedding}, sphere $S^{k-1}$, $\kappa=1$: A1 holds iff the support lies in an open ball of radius $\pi/4$, that is, iff there is a unit vector $c$ with $\langle\sqrt p,c\rangle>1/\sqrt2$ on the support. For the uniform centre this reads $\sum_j\sqrt{p_j}>\sqrt{k/2}$. For $k=2$ it holds iff the support does not contain both vertices. For $k\ge3$ and the uniform centre, it excludes compositions concentrated on fewer than half of the categories, so that ``bounded away from the boundary of the simplex'' is not sufficient; in particular a support containing two vertices (distance $\pi/2$) never satisfies it. (iii)~\emph{Compositions with the Aitchison geometry} (clr/ilr): the simplex is isometric to $\R^{k-1}$, hence flat, $\kappa\le0$, $i_0=\infty$, and A1 reduces to a bounded support, that is, components bounded away from zero, with $c_*=1$ and no restriction on $k$; the estimand is then the closed geometric mean. A natural extension, which we state without proof, replaces the ball by compact geodesically convex sets $\mathcal K_0\subset\mathrm{int}\,\mathcal K_1$ with $\alpha_s(t)\in\mathcal K_0$ almost surely and $\Delta_1:=\mathrm{diam}\,\mathcal K_1<\min\{i_0,\pi/(2\sqrt{\kappa_{\max}^+})\}$ (Assumption A1$'$). The Hessian bound of Proposition~\ref{prop:hess} then holds with $c_*=x\cot x$, $x=\sqrt{\kappa_{\max}^+}\,\Delta_1$, because $d_M(\xi,p)\le\Delta_1$ for $\xi\in\mathcal K_0$ and $p\in\mathcal K_1$; on the sphere A1$'$ asks for a diameter below $\pi/2$ instead of a circumradius below $\pi/4$, and the two are not equivalent (three points with pairwise distances close to $\pi/2$ have circumradius close to $\arccos(1/\sqrt3)>\pi/4$). Global minimality of the restricted mean would then rest on \citet[Thm.~2.1]{afsari2011} and require $\mathcal K_0$ to lie in a closed ball of radius $<r_{cx}=\tfrac12\min\{i_0,\pi/\sqrt{\kappa_{\max}^+}\}$, which holds when $\Delta_1<r_{cx}$ (centre the ball at any point of $\mathcal K_0$), in particular on the sphere, where $r_{cx}=\pi/2$. We have not rechecked the entropy bound, the chaining lemmas, Lemma~\ref{lemD} and the proof of Theorem~\ref{thm2} with $\mathcal K_1$ in place of the ball, so A1$'$ is not part of the results.

\paragraph{Open problem: spatial registration.} The results of Sections~\ref{sec:thm1}--\ref{sec:thm2} concern the estimation of a spatial-temporal trend from curves observed directly. In applications, observed curves typically carry an unobserved temporal warping specific to each site: $\alpha_s(t)=\beta_s(\gamma_s(t))$, $\gamma_s\in\Gamma$, where $\Gamma$ denotes the group of increasing diffeomorphisms of $[0,1]$ (the warping functions) and $\beta_s$ the unwarped curve. For curves valued in a general Riemannian manifold, elastic registration is available through the TSRVF representation of \citet{su2014}, developed for independent samples. For real-valued curves on a spatial domain, \citet{guo2022} decompose the trace-variogram into amplitude and phase components under genuine spatial mixing, and \citet{choi2025} extend spatially indexed trace-variogram methodology to planar-curve shape data. None of these three contributions combines registration of curves valued in a general Riemannian manifold, genuine spatial mixing on a lattice, and an estimation asymptotic theory in the sense of Sections~\ref{sec:thm1}--\ref{sec:thm2}. We state this as a precise open problem: establishing joint consistency of site-wise warping estimators under spatial dependence, prior to any central limit theorem for the resulting registered-trend estimator, appears to be the first and most consequential step, and we leave it for future work.

\clearpage
\setcounter{section}{0}\setcounter{equation}{0}
\renewcommand{\thesection}{S\arabic{section}}
\renewcommand{\theequation}{S.\arabic{equation}}
\begin{center}
{\large\bfseries SUPPLEMENTARY MATERIAL}
\end{center}
\noindent This supplement contains the proofs of all results stated in the main paper. Section~\ref{S1sec} proves the geometric results of Section~2. Section~\ref{app:proofs} recalls the classical tools used, proves the entropy, concentration and chaining lemmas, Theorem~3.1 and Corollary~3.2, and then the equicontinuity lemma and Theorem~4.1. Sections, results and equations without the prefix S refer to the main paper; the assumptions are those of its Section~2.
\section{Proofs of the results of Section~2}\label{S1sec}
\subsection{Proof of Lemma~2.4}\label{pr:geom}
\begin{proof}
\emph{Part (a)}. Since $r<\tfrac12\min\{i_0,\pi/(2\sqrt{\kappa^+_{\max}})\}\le r_{\mathrm{cx}}=\tfrac12\min\{i_0,\pi/\sqrt{\kappa^+_{\max}}\}$, this is the classical strong convexity of closed balls of radius $<r_{\mathrm{cx}}$ \citep[\S2.1]{afsari2013}; the same holds for the smaller radius $r_0$.

\emph{Part (b)}. For $\xi,p\in\bar B(\mu_0,r)$, $d_M(\xi,p)\le2r<i_0$, so $p$ is not in the cut locus of $\xi$; $\exp_\xi$ is a diffeomorphism from the ball of radius $i_0$ in $T_\xi M$ onto its image, $\log_\xi=\exp_\xi^{-1}$ there, and $d_M(\xi,p)^2=\|\log_\xi p\|^2$; joint smoothness in $(\xi,p)$ follows from the smoothness of $(\xi,v)\mapsto\exp_\xi v$ and the inverse function theorem, the gradient formula is the Gauss lemma, and boundedness of the derivatives from compactness of $\mathcal D$.

\emph{Part (c)}. For fixed $\xi$, the differential of $p'\mapsto\log_\xi p'$ at $p'=\exp_\xi v$ is $(d\exp_\xi)_v^{-1}$. By the Rauch comparison theorem for $\mathrm{sec}_M\le\kappa:=\kappa^+_{\max}$ and $\|v\|<\pi/\sqrt\kappa$, $(d\exp_\xi)_v$ is an isometry in the radial direction and expands orthogonal vectors by at least $\mathrm{sn}_\kappa(\|v\|)/\|v\|$ \citep[Ch.~10]{docarmo1992}; by the Gauss lemma it maps $\R v$ and $v^\perp$ to orthogonal subspaces, so \[\|(d\exp_\xi)_vw\|^2\ge\|w^\parallel\|^2+\big(\mathrm{sn}_\kappa(\|v\|)/\|v\|\big)^2\|w^\perp\|^2\ge\big(\mathrm{sn}_\kappa(\|v\|)/\|v\|\big)^2\|w\|^2;\] hence 
\[\|(d\exp_\xi)_v^{-1}\|\le\sqrt\kappa\|v\|/\sin(\sqrt\kappa\|v\|)\le x_*/\sin x_*\le\pi/2\] for $\|v\|=d_M(\xi,p')\le r_0+r$ (read $\le1$ if $\kappa=0$), since $x/\sin x\le\pi/2$ on $[0,\pi/2]$. Integrating along the minimizing geodesic from $p$ to $q$, which stays in $\bar B(\mu_0,r)$ by (a), so that every point of it is within $r_0+r$ of $\xi$, gives (c).

\emph{Part (d)}. The function $g(\xi):=d_M(\xi,p)^2-d_M(\xi,q)^2$ has gradient $-2\log_\xi p+2\log_\xi q$ by (b), of norm at most $\pi\,d_M(p,q)$ by (c); integrating along the minimizing geodesic from $\xi$ to $\xi'$, which stays in $\bar B(\mu_0,r_0)$ by (a), gives (d).

\emph{Part (e)}. By (b), each derivative of $d_M(\xi,\cdot)^2$ is continuous and bounded on $\mathcal D$; in normal coordinates, the mean value theorem and dominated convergence allow differentiation under the integral, to any order.
\end{proof}
\subsection{Proof of Proposition~2.5}\label{pr:global}
\begin{proof}
Set $r_{\mathrm{cx}}:=\tfrac12\min\{i_0,\pi/\sqrt{\kappa_{\max}^+}\}$ (equal to $\tfrac12 i_0$ if $\kappa_{\max}\le0$). Here $M$ is complete, with $\mathrm{sec}_M\le\kappa_{\max}$ and injectivity radius at least $i_0$ on all of $M$; this global control is what yields global uniqueness below. By Assumption~A1, $r_0<r<\tfrac12\min\{i_0,\pi/(2\sqrt{\kappa_{\max}^+})\}\le r_{\mathrm{cx}}$. Let $\nu$ be a probability measure on $M$ supported in $\bar B(\mu_0,r_0)$ and $F_\nu(p):=\int d_M(\xi,p)^2\,\nu(d\xi)$. \citet{afsari2011} calls any minimizer of $F_\nu$ over the \emph{whole} manifold $M$ a (global) $L^2$ centre of mass of $\nu$ (his Definition~1.1), writes $B(o,\rho)$ for the open ball, and proves (his Theorem~2.1, with $p=2$, for which his radius $\rho_{\Delta,2}$ equals $r_{\mathrm{cx}}$) that if the closed support of $\nu$ lies in $B(o,\rho)$ with $\rho<r_{\mathrm{cx}}$, then this global centre of mass is a unique point and lies inside $B(o,\rho)$; see also the restatement in \citet[Definition~2.5 and Theorem~2.6]{afsari2013}. Since the hypothesis concerns an open ball, fix $\rho'\in(r_0,r_{\mathrm{cx}})$: then $\bar B(\mu_0,r_0)\subset B(\mu_0,\rho')$, so the unique global minimizer lies in $B(\mu_0,\rho')$; it does not depend on $\rho'$, so it lies in $\bigcap_{\rho'>r_0}B(\mu_0,\rho')=\bar B(\mu_0,r_0)$. This applies (i) to the law of $\alpha_{s_0}(t)$, and (ii) for fixed $t$, on the almost sure event where every $\alpha_s(t)$ lies in $\bar B(\mu_0,r_0)$, to the weighted empirical measure $\sum_sK_h(s-s_0)\delta_{\alpha_s(t)}/\sum_sK_h(s-s_0)$, as soon as $\sum_sK_h(s-s_0)>0$ ($K\ge0$). By (i), $F_{s_0,t}$ has a unique global minimizer, which lies in $\bar B(\mu_0,r_0)\subset\bar B(\mu_0,r)$; it is therefore also the minimizer over $\bar B(\mu_0,r)$, namely $\mu(s_0,t)$, and it lies at distance at least $r-r_0>0$ from the boundary of $\bar B(\mu_0,r)$. By (ii), $\hat\mu_n(s_0,t)$ coincides almost surely with the unconstrained sample Fr\'echet mean and lies in $\bar B(\mu_0,r_0)$.
\end{proof}
\subsection{Proof of Proposition~2.9}\label{pr:hess}
\begin{proof}
Fix $\xi$ and $p$ as stated and let $b:=d_M(\xi,p)\le r_0+r<2r<\min\{i_0,\pi/(2\sqrt{\kappa_{\max}^+})\}$. If $b=0$, then $\mathrm{Hess}\,d_M(\xi,\cdot)^2=2g$ at $p$ and there is nothing to prove. If $b>0$, then $p$ is not in the cut locus of $\xi$, so $\rho:=d_M(\xi,\cdot)$ is smooth near $p$ and $\mathrm{Hess}(\rho^2)(X,X)=2\langle X,\nabla\rho\rangle^2+2\rho\,\mathrm{Hess}\rho(X,X)$. Write $X=X^\parallel+X^\perp$ with $X^\parallel:=\langle X,\nabla\rho\rangle\nabla\rho$; since $\|\nabla\rho\|=1$, the first term is $2\|X^\parallel\|^2$, and since $\mathrm{Hess}\rho(\nabla\rho,\cdot)=0$, only $X^\perp$ contributes to the second term. By the Hessian comparison theorem for the upper curvature bound $\mathrm{sec}_M\le\kappa_{\max}^+$, valid for $b<\min\{i_0,\pi/\sqrt{\kappa_{\max}^+}\}$, $\mathrm{Hess}\rho(X^\perp,X^\perp)\ge\sqrt{\kappa_{\max}^+}\cot\big(\sqrt{\kappa_{\max}^+}\,b\big)\|X^\perp\|^2$ (read as $\|X^\perp\|^2/b$ if $\kappa_{\max}\le0$). The map $x\mapsto x\cot x$ is decreasing on $[0,\pi/2)$, with value $1$ at $0$, so $b\sqrt{\kappa_{\max}^+}\cot(\sqrt{\kappa_{\max}^+}b)\ge c_*$. Hence $\mathrm{Hess}(\rho^2)(X,X)\ge2\big(\|X^\parallel\|^2+c_*\|X^\perp\|^2\big)\ge2c_*\|X\|^2$. The first claim follows, and the bound on $H(s_0,t)$ follows by taking expectations (differentiation under $\E$ is justified because $\xi$ ranges over a compact set and $d_M^2$ is smooth there), using $\mu(s_0,t)\in\bar B(\mu_0,r)$. The last claim is the same computation on a Hadamard manifold, where there are no cut points and $\mathrm{Hess}\rho\ge\rho^{-1}(g-d\rho\otimes d\rho)$ for every $b$.
\end{proof}
\subsection{Proof of Proposition~2.11}\label{pr:tangent}
\begin{proof}
\emph{Part (i)}. Under Assumption~A1, $d_M(\xi,\cdot)^2$ is smooth on the ball, with $\nabla d_M(\xi,\cdot)^2(q)=-2\log_q\xi$ and Hessian bounded on the compact support, so differentiation under the expectation is allowed and gives the identity. By Proposition~2.9, $F$ is strictly convex on the ball, hence $\nabla F(q)=0$ only at $q=\mu$.

\emph{Part (ii)}. Along $\upsilon$, $\frac{D}{du}\nabla F(\upsilon(u))=\mathrm{Hess}F(\upsilon(u))\,\upsilon'(u)$, and $\upsilon'(u)$ is the parallel transport of $\upsilon'(0)=\log_q\mu$. Integrating from $u=0$ to $u=1$ and using $\nabla F(\mu)=0$ yields $\nabla F(q)=-\bar H_q\log_q\mu$, hence the identity by (i). Since $F$ is $C^2$, $\bar H_q\to H$ as $q\to\mu$. The map $\exp_q$ is bi-Lipschitz on the ball (comparison for Jacobi fields under the curvature bound of Assumption~A1), so $d_M(T(q),\mu)$ is comparable to $\|(\tfrac12\bar H_q-I)\log_q\mu\|$.

\emph{Part (iii)}. For constant curvature, $\mathrm{Hess}\,d_M(\xi,\cdot)^2(\mu)$ has eigenvalue $2$ along $u$ and $2x\cot x<2$ on $u^\perp$ ($x>0$). Writing $\langle\mathrm{Hess}\,d_M(\xi,\cdot)^2(\mu)w,w\rangle=2\langle u,w\rangle^2+2x\cot x\,(\|w\|^2-\langle u,w\rangle^2)$ and taking expectations gives the displayed identity; the sign follows from $1-x\cot x>0$ for $x>0$.

\emph{Part (iv)}. Differentiating $T_\tau(q)=\exp_q(-\tfrac\tau2\nabla F(q))$ at $q=\mu$, where $\nabla F(\mu)=0$ and the Christoffel symbols vanish in normal coordinates at $\mu$, gives $I-\tfrac\tau2H$. By Proposition~2.9 and the upper Hessian comparison, $2c_*I\preceq H\preceq2\Lambda_0 I$, so the spectrum of $I-\tfrac1{2\Lambda_0}H$ lies in $[0,1-c_*/\Lambda_0]$.
\end{proof}
\subsection{Proof of Proposition~2.15}\label{pr:prop1}
\begin{proof}
Fix $s\in\Z^d$. The Kolmogorov--Chentsov continuity theorem \citep[Thm.\ I.2.1]{revuz1999}, stated there for $\R^k$-valued processes and transferred here via the Riemannian distance $d_M$ in place of the Euclidean norm, legitimate since the proof relies only on the metric structure and a chaining argument on $[0,1]$, states that if \[\E[d_M(\alpha_s(t),\alpha_s(t'))^{\varpi}]\le C_0|t-t'|^{1+\epsilon_0},\] 
then $\alpha_s$ admits a modification whose sample paths are Hölder continuous of every order $\gamma_H<\epsilon_0/\varpi$; moreover, the standard proof of the theorem, via a dyadic chaining sum or the Garsia--Rodemich--Rumsey inequality, establishes the finiteness of the moment of order $\varpi$ of the resulting Hölder seminorm $\bar L_s(\gamma_H):=\sup_{t\ne t'}d_M(\alpha_s(t),\alpha_s(t'))/|t-t'|^{\gamma_H}$:
\[
\E\big[\bar L_s(\gamma_H)^{\varpi}\big]\ \le\ C(\gamma_H,\epsilon_0,\varpi,C_0)\ <\ \infty.
\]
Crucially, since Assumption~A8 holds with the \emph{same} constants $(\varpi,\epsilon_0,C_0)$ for every $s\in\Z^d$ (Remark~2.2), the resulting Kolmogorov--Chentsov moment bound $C(\gamma_H,\epsilon_0,\varpi,C_0)$ is likewise the same for every $s$, applying the theorem at each site directly, not by transferring a bound from a single site via stationarity. By Markov's inequality and a union bound over the $N_n=|D_n|$ sites,
\[
\Prob\Big(\max_{s\in D_n}\bar L_s(\gamma_H)>\bar L_n\Big)\ \le\ N_n\,\frac{C(\gamma_H,\epsilon_0,\varpi,C_0)}{\bar L_n^{\,\varpi}}.
\]
Choosing $\bar L_n:=N_n^{(1+\varsigma)/\varpi}$ makes the right-hand side $O(N_n^{-\varsigma})=o(1)$.
\end{proof}

\section{Proofs of the results of Sections~3 and~4}\label{app:proofs}

Throughout, $C,C_1,C_2,\ldots$ denote finite positive constants that may depend on $\dim M$, $\kappa_{\min}$, $\kappa_{\max}$, $r$, $\|K\|_\infty$, and the constants in Assumptions~A1, A2, A5 and Proposition~2.9, but never on $n$.

\subsection{Classical tools used in the proofs}\label{app:classical}

Three classical probabilistic results are invoked, without re-proof, at specific points below (most prominently in the proof of Theorem~4.1). We state each precisely, with its original source, so that every citation in the proofs below refers to an explicit statement rather than a name alone.

\begin{theorem}[Lindeberg--Feller theorem]\label{thm:LF}
Let $\{X_{n,1},\ldots,X_{n,k_n}\}_{n\ge1}$ be a triangular array of row-wise independent, mean-zero real random variables with $\sigma_{n,i}^2:=\mathrm{Var}(X_{n,i})<\infty$, and let $s_n^2:=\sum_{i=1}^{k_n}\sigma_{n,i}^2$. If, for every $\varepsilon>0$,
\[
\frac{1}{s_n^2}\sum_{i=1}^{k_n}\E\big[X_{n,i}^2\,\mathbf 1(|X_{n,i}|>\varepsilon s_n)\big]\ \longrightarrow\ 0,
\]
then $s_n^{-1}\sum_{i=1}^{k_n}X_{n,i}\xrightarrow{\mathcal L}\mathcal N(0,1)$.
\end{theorem}
\noindent Due to \citet{lindeberg1922} (sufficiency) and \citet{feller1935} (necessity, under the additional condition $\max_i\sigma_{n,i}^2/s_n^2\to0$); stated in this form in \citet[Thm.\ 27.2]{billingsley1995}.

\begin{theorem}[Cramér--Wold device]\label{thm:CW}
Let $X_n,X$ be random vectors in $\R^m$. Then $X_n\xrightarrow{\mathcal L}X$ in $\R^m$ if and only if $\langle v,X_n\rangle\xrightarrow{\mathcal L}\langle v,X\rangle$ in $\R$ for every fixed $v\in\R^m$.
\end{theorem}
\noindent \citet{cramerwold1936}.

\begin{lemma}[Slutsky]\label{lem:slutsky}
Let $X_n\xrightarrow{\mathcal L}X$ in $\R^m$ and $Y_n\xrightarrow{P}c$ in $\R^k$, for a deterministic constant $c$. Then, for any continuous $g:\R^m\times\R^k\to\R^p$, $g(X_n,Y_n)\xrightarrow{\mathcal L}g(X,c)$. In particular, $X_n+Y_n\xrightarrow{\mathcal L}X+c$ when $m=k$.
\end{lemma}
\noindent \citet{slutsky1925}.

\subsection{Proof of Lemma~3.4}

Let $m=\dim M$, $S:=\bar B(q,\rho)\cap\bar B(\mu_0,r)$ and $\bar\rho=\min(\rho,r)$. If $\rho\ge r$, then $S\subset\bar B(\mu_0,r)$, and we may replace $(q,\rho)$ by $(\mu_0,r)$; so we assume $\rho=\bar\rho\le r$ and $S\subset\bar B(q,\bar\rho)$. The proof is a packing argument, combining two classical volume comparison theorems, one for each curvature bound.

\emph{Step 0 (a maximal separated set is a net).} Let $\{x_1,\ldots,x_N\}\subset S$ be $\epsilon$-separated, i.e.\ $d_M(x_i,x_j)>\epsilon$ for $i\ne j$. Steps 1--4 bound $N$ by $C_A(\bar\rho/\epsilon)^m$ for every such set, so a maximal one exists (add points one at a time). If some $y\in S$ satisfied $d_M(y,x_i)>\epsilon$ for every $i$, then $\{x_1,\ldots,x_N,y\}$ would still be $\epsilon$-separated, contradicting maximality; hence a maximal $\epsilon$-separated subset of $S$ is an $\epsilon$-net of $S$, and it suffices to bound $N$.

\emph{Step 1 (disjointness of half-radius balls).} If $z\in B(x_i,\epsilon/2)\cap B(x_j,\epsilon/2)$ with $i\ne j$, then $d_M(x_i,x_j)\le d_M(x_i,z)+d_M(z,x_j)<\epsilon$, contradicting separation. Hence the balls $B(x_i,\epsilon/2)$ are pairwise disjoint.

\emph{Step 2 (containment).} Each $x_i\in\bar B(q,\bar\rho)$ and $\epsilon/2\le\bar\rho/2$, so $B(x_i,\epsilon/2)\subset B(q,\tfrac32\bar\rho)$. Since $q\in\bar B(\mu_0,r)$ and $\tfrac32\bar\rho\le\tfrac32r$, this ball lies in $\bar B(\mu_0,3r)$, where $\mathrm{sec}_M\ge\kappa_{\min}$.

\emph{Step 3 (lower bound on each small ball: G\"unther).} For $\kappa\in\R$ let $V_\kappa(\varrho):=\omega_{m-1}\int_0^\varrho\mathrm{sn}_\kappa(u)^{m-1}du$ be the volume of a ball of radius $\varrho$ in the simply connected space form of curvature $\kappa$, where $\omega_{m-1}$ is the area of the unit sphere $S^{m-1}$ and $\mathrm{sn}_\kappa(u)=\sin(\sqrt\kappa u)/\sqrt\kappa$, $u$, or $\sinh(\sqrt{-\kappa}u)/\sqrt{-\kappa}$ according as $\kappa>0$, $=0$ or $<0$. G\"unther's volume comparison theorem \citep[see, e.g.,][Ch.~3]{chavel2006} states that if $\mathrm{sec}_M\le\kappa$ then $\mathrm{Vol}\,B(x,\varrho)\ge V_\kappa(\varrho)$ for $\varrho\le\min\{\mathrm{inj}(x),\pi/\sqrt{\kappa^+}\}$. With $\kappa=\kappa_{\max}^+$ and $\varrho=\epsilon/2\le r/2$, Assumption~A1 gives $\varrho<\min\{i_0,\pi/(2\sqrt{\kappa^+_{\max}})\}$, so $\sqrt{\kappa}\,u\le\pi/2$ on $[0,\varrho]$ and $\sin x\ge(2/\pi)x$ there yields $\mathrm{sn}_\kappa(u)\ge(2/\pi)u$. Hence
\[
\mathrm{Vol}\,B(x_i,\epsilon/2)\ \ge\ \frac{\omega_{m-1}}m\Big(\frac2\pi\Big)^{m-1}\Big(\frac\epsilon2\Big)^m,\qquad i=1,\ldots,N,
\]
for every $\epsilon\le r$, not only asymptotically.

\emph{Step 4 (upper bound on the large ball: Bishop--Gromov).} The Bishop--Gromov theorem \citep[Ch.~3]{chavel2006} states that if $\mathrm{Ric}\ge(m-1)\kappa$ on $B(q,\varrho)$, which follows from $\mathrm{sec}_M\ge\kappa$ there, then $\mathrm{Vol}\,B(q,\varrho)\le V_\kappa(\varrho)$. With $\kappa=\kappa_{\min}$, $\varrho=\tfrac32\bar\rho$ and Step 2, and since $\mathrm{sn}_{\kappa_{\min}}(u)\le u\,\sinh(y_A)/y_A$ for $u\le\tfrac32r$ (the map $y\mapsto\sinh y/y$ is increasing; for $\kappa_{\min}\ge0$, $\mathrm{sn}_{\kappa_{\min}}(u)\le u$),
\[
\mathrm{Vol}\,B(q,\tfrac32\bar\rho)\ \le\ \frac{\omega_{m-1}}m\Big(\frac{\sinh y_A}{y_A}\Big)^{m-1}\Big(\frac32\bar\rho\Big)^m .
\]
The two bounds act on opposite sides of the packing inequality: without the upper curvature bound the small balls could have arbitrarily small volume, and without the lower bound the large ball could have arbitrarily large volume.

\emph{Step 5 (assembly).} By Steps 1--2 the balls $B(x_i,\epsilon/2)$ are disjoint subsets of $B(q,\tfrac32\bar\rho)$, so, by Steps 3--4,
\begin{align*}
N\,\frac{\omega_{m-1}}m\Big(\frac2\pi\Big)^{m-1}\Big(\frac\epsilon2\Big)^m\ &\le\ \sum_{i=1}^N\mathrm{Vol}\,B(x_i,\epsilon/2)\ \le\ \mathrm{Vol}\,B(q,\tfrac32\bar\rho)\\
&\le\ \frac{\omega_{m-1}}m\Big(\frac{\sinh y_A}{y_A}\Big)^{m-1}\Big(\frac32\bar\rho\Big)^m,
\end{align*}
hence
\[
N\ \le\ \Big(\frac\pi2\Big)^{m-1}\Big(\frac{\sinh y_A}{y_A}\Big)^{m-1}\frac{(3\bar\rho/2)^m}{(\epsilon/2)^m}\ =\ C_A\Big(\frac{\bar\rho}\epsilon\Big)^m .
\]
For instance, in a flat manifold $C_A=3^m(\pi/2)^{m-1}$ (the factor $(\pi/2)^{m-1}$ is the price of the uniform G\"unther bound and could be removed when $\kappa_{\max}\le0$). By Step 0 this bounds the size of an $\epsilon$-net of $S$. \qed

\subsection{Proof of Lemma~3.5}

\emph{Step 0 (notation and scale).} Write \[Y_s:=K_h(s-s_0)\big(d_M(\alpha_s(t),p)^2-\E[d_M(\alpha_s(t),p)^2]\big),\] so $Z_n=L_n^{-1}\sum_sY_s$. Under Assumption~A1, $d_M(\alpha_s(t),p)^2\in[0,(2r)^2]$ a.s., and under the convention $K_h(u)=K(u/h_n)$ of Remark~2.3, $0\le K_h\le\|K\|_\infty$, so
\[
|Y_s|\ \le\ \|K\|_\infty(2r)^2\ =:\ B_0,
\]
a constant not depending on $h_n$ or $n$. Since $K$ is supported on the unit ball, $Y_s=0$ outside the window $W_n(s_0):=\{s\in D_n:\|s/\nu_n-s_0\|\le h_n\}$, which by the sampling scheme of \S2.1 contains $\Theta(L_n)$ sites and has lattice radius of order $L_n^{1/d}$; in particular, $\nu_n^{-d}\sum_sK\big((s/\nu_n-s_0)/h_n\big)$ is a Riemann sum, over cubes of side $\nu_n^{-1}$, of the function $g(u)=K((u-s_0)/h_n)$, whose integral is $h_n^d\int K=h_n^d$ and whose Lipschitz constant is $L_K/h_n$. If $\mathrm{dist}(s_0,\partial D)\ge h_n+\sqrt d\,\nu_n^{-1}$, all cubes meeting the support of $g$ lie in $D$; there are at most $C_d(\nu_nh_n)^d$ of them, each contributing an error at most $\nu_n^{-d}\cdot\sqrt d\,\nu_n^{-1}L_K/h_n$. Dividing by $h_n^d$,
\[
\Big|\frac{1}{\nu_n^dh_n^d}\sum_sK_h(s-s_0)-1\Big|\ \le\ C_d\sqrt d\,\frac{L_K}{\nu_nh_n},
\]
and, since $L_n=N_nh_n^d$, $w_n(s_0):=L_n^{-1}\sum_sK_h(s-s_0)$ satisfies
\[
\big|w_n(s_0)-1\big|\ \le\ \frac{\nu_n^d}{N_n}\,C_d\sqrt d\,\frac{L_K}{\nu_nh_n}+\Big|\frac{\nu_n^d}{N_n}-1\Big|\ \longrightarrow\ 0,
\]
uniformly over such $s_0$ (no rate is claimed for the second term, which only uses $|\partial D|=0$, and none is needed), in particular over $s_0$ in any compact subset of $\mathrm{int}(D)$ once $h_n$ is small; hence $1/2\le w_n(s_0)\le2$ uniformly for $n$ large. The same argument applied to $K^2$ gives $L_n^{-1}\sum_sK_h(s-s_0)^2\to R(K):=\int K^2$ uniformly. (Under the density-style convention $h_n^{-d}K(u/h_n)$ these sums would be $\Theta(N_n)$ and $\Theta(N_n/h_n^d)$; see Remark~2.3.) Since $Y_s$ is a measurable function of $\alpha_s$ alone, $\{Y_s\}$ inherits the $\beta$-mixing coefficients of $\{\alpha_s\}$.

\emph{Step 1 (variance of a sum over any set of sites).} The covariance inequality for bounded random variables \citep{ibragimov1971}, as isolated by \citet[Lemma 5.1(ii)]{hallin2004}, gives $|\mathrm{Cov}(Y_s,Y_{s'})|\le CB_0^2\,\beta(\|s-s'\|_\infty)$ for $s\ne s'$. For fixed $s$, the number of lattice sites at $\ell_\infty$ distance $k$ from $s$ is $O(k^{d-1})$, so
\[
\sum_{s'\in\Z^d}\big|\mathrm{Cov}(Y_s,Y_{s'})\big|\ \le\ B_0^2\Big(1+C\sum_{k\ge1}k^{d-1}\beta(k)\Big)\ =:\ C_V\ <\ \infty,
\]
finite because $\theta>d$, and not depending on $s$, $n$, $p$, $s_0$ or $t$. Consequently, for every finite $S\subset\Z^d$,
\[
\mathrm{Var}\Big(\sum_{s\in S}Y_s\Big)\ \le\ \sum_{s\in S}\sum_{s'\in S}\big|\mathrm{Cov}(Y_s,Y_{s'})\big|\ \le\ C_V\,|S| .
\]
This applies in particular to a cube of side $b_n$ and to its intersection with $W_n(s_0)$, including cubes cut by the boundary of the window. The diagonal and cross terms are of the same order: summable mixing still permits an $O(1)$ average correlation between a site and its neighbours, and what matters is only that the per-site sum $C_V$ does not grow with the block.

\emph{Step 2 (Berbee coupling of separated blocks).} Let $B_1,\ldots,B_m\subset\Z^d$ be finite sets with $d(B_j,B_{j'})\ge g$ for $j\ne j'$, and let $\mathbf A_j:=(\alpha_s)_{s\in B_j}$. Each $\alpha_s$ is a random element of $C([0,1];M)$ with the uniform topology, a Polish space since $M$ is a complete separable metric space, so $\mathbf A_j$ takes values in the Polish space $C([0,1];M)^{B_j}$. Berbee's coupling lemma \citep{berbee1979} states that if $X$ and $Y$ are random elements, $Y$ taking values in a Polish space, then on a probability space enlarged by a uniform variable $U$ independent of $(X,Y)$ there is $Y^*=f(X,Y,U)$, independent of $X$, with $Y^*\stackrel{d}{=}Y$ and $\Prob(Y\ne Y^*)=\beta(\sigma(X),\sigma(Y))$. We apply it forward: with $U_2,\ldots,U_m$ i.i.d.\ uniform and independent of the field, put $\mathbf A_1^*:=\mathbf A_1$ and, for $j=2,\ldots,m$, apply the lemma with $X=(\mathbf A_1,\ldots,\mathbf A_{j-1},U_2,\ldots,U_{j-1})$ and $Y=\mathbf A_j$, obtaining $\mathbf A_j^*$ independent of $X$, with $\mathbf A_j^*\stackrel{d}{=}\mathbf A_j$ and $\Prob(\mathbf A_j\ne\mathbf A_j^*)=\beta\big(\sigma(\mathbf A_1,\ldots,\mathbf A_{j-1}),\sigma(\mathbf A_j)\big)$ (the independent $U$'s do not change the coefficient). Since $\mathbf A_1^*,\ldots,\mathbf A_{j-1}^*$ are functions of $X$, $\mathbf A_j^*$ is independent of them, and by induction $\mathbf A_1^*,\ldots,\mathbf A_m^*$ are mutually independent. At step $j$ the two groups of sites are at distance at least $g$, because $d\big(\bigcup_{i<j}B_i,B_j\big)=\min_{i<j}d(B_i,B_j)\ge g$, so each step costs at most $\beta(g)$. Here the first group $\bigcup_{i<j}B_i$ may contain $O(N_n)$ sites: the bound uses the cardinality-uniform coefficient of Assumption~A2 at exactly this point (Remark~2.7), and Berbee's lemma itself holds for random elements of arbitrary Polish spaces, whatever the number of sites they collect. The same cost $(m-1)\beta(g)$ appears, at the level of expectations, in \citet[Lemma~2.6 and Corollary~2.7]{yu1994}: for every measurable $h$ of $(\mathbf A_1,\ldots,\mathbf A_m)$ with $0\le h\le1$ (in particular an indicator), $|\E h(\mathbf A_1,\ldots,\mathbf A_m)-\E h(\mathbf A_1^*,\ldots,\mathbf A_m^*)|\le(m-1)\max_{j}\beta\big(\sigma(\mathbf A_1,\ldots,\mathbf A_{j-1}),\sigma(\mathbf A_j)\big)$ (for a signed $h$ the factor is $2\|h\|_\infty$). Applied with $h$ the indicator of the event to be controlled (a single event, whatever the number of net points it involves), this inequality alone would suffice for every probability bound below; the exact coupling is used for convenience of exposition. This yields mutually independent $\mathbf A_1^*,\ldots,\mathbf A_m^*$ with $\mathbf A_j^*\stackrel{d}{=}\mathbf A_j$ and
\[
\Prob\big(\exists j:\ \mathbf A_j\ne\mathbf A_j^*\big)\ \le\ (m-1)\,\beta(g),
\]
one failure probability per recursive step, not per pair. For every $(p,s_0,t)$, the block sum $\Xi_j(p,s_0,t):=\sum_{s\in B_j}Y_s$ is a measurable function $\Phi_{p,s_0,t}(\mathbf A_j)$ (evaluation at $t$ is continuous on $C([0,1];M)$). Setting $\Xi_j^*(p,s_0,t):=\Phi_{p,s_0,t}(\mathbf A_j^*)$, we get, on the success event and simultaneously for \emph{all} $(p,s_0,t)$, $\Xi_j^*=\Xi_j$ for every $j$, while for each fixed $(p,s_0,t)$ the $\Xi_j^*$ are independent with $\Xi_j^*\stackrel{d}{=}\Xi_j$. The cost of the coupling is paid once, whatever the number of points $(p,s_0,t)$ subsequently controlled.

\emph{Step 3 (Bernstein's inequality for independent blocks).} If $\Xi_1^*,\ldots,\Xi_m^*$ are independent, centered, bounded by $M_{\max}$, with $\sum_j\mathrm{Var}(\Xi_j^*)\le\sigma^2$, then Bernstein's inequality (a consequence of Bennett's, \citealp{bennett1962}) gives, for $x>0$,
\[
\Prob\Big(\Big|\sum_j\Xi_j^*\Big|>x\Big)\ \le\ 2\exp\Big(-\frac{x^2/2}{\sigma^2+M_{\max}x/3}\Big).
\]

\emph{Step 4 (parity classes; proof of (b) and (a)).} Partition $\Z^d$ into the cubes $B_{\mathbf i}:=b_n\mathbf i+\{0,\ldots,b_n-1\}^d$, $\mathbf i\in\Z^d$, and give $B_{\mathbf i}$ the colour $\mathbf c=\mathbf i\bmod2\in\{0,1\}^d$. Two distinct cubes of the same colour have indices differing by at least $2$ in some coordinate, hence lie at $\ell_\infty$ lattice distance at least $b_n+1$. The sum decomposes exactly, with no separating bands,
\[
\sum_sY_s\ =\ \sum_{\mathbf c\in\{0,1\}^d}S_{\mathbf c},\qquad S_{\mathbf c}:=\sum_{\mathbf i\bmod2=\mathbf c}\Xi_{\mathbf i},\quad \Xi_{\mathbf i}:=\sum_{s\in B_{\mathbf i}}Y_s .
\]
\emph{Part (b).} For each colour $\mathbf c$, apply Step 2 to the sets $B_{\mathbf i}\cap D_n$ for the $M_{n,\mathbf c}$ cubes of colour $\mathbf c$ meeting $D_n$ (the field is only defined on $D_n$; restricting the blocks keeps their pairwise distances at least $b_n+1$ and does not increase the cost), with $g=b_n$, and let $\mathcal C_n$ be the intersection over the $2^d$ colours of the success events. Then 
\[\Prob(\mathcal C_n^c)\le\sum_{\mathbf c}(M_{n,\mathbf c}-1)\beta(b_n)\le M_n\beta(b_n),\] with $M_n\lesssim N_n/b_n^d$ the number of cubes meeting $D_n$ (here $|D_n|\sim N_n$ and $b_n\to\infty$ are used). This is where the field is coupled once, for all windows $s_0$, all $t$ and all $p$ at the same time. The coupled blocks are mutually independent \emph{within} each colour class; the families attached to different colours are not claimed to be independent of one another, and the argument below does not need it, since it only uses a union bound over the $2^d$ classes. (This is why the central limit theorem, which needs a single sum of independent terms, uses separating bands instead; see the proof of Theorem~4.1.) On $\mathcal C_n$, for each fixed $(p,s_0,t)$, $S_{\mathbf c}=S_{\mathbf c}^*:=\sum_{\mathbf i\bmod2=\mathbf c}\Xi_{\mathbf i}^*$, a sum of independent centered terms with $|\Xi_{\mathbf i}^*|\le B_0b_n^d$ and, by Step 1 applied to $B_{\mathbf i}\cap W_n(s_0)$, total variance at most $C_V|W_n(s_0)|=O(L_n)$. Since $\{|Z_n|>\lambda\}\subset\bigcup_{\mathbf c}\{|S_{\mathbf c}|>\lambda L_n/2^d\}$, Step 3 with $x=\lambda L_n/2^d$ gives
\[
\Prob\big(\{|Z_n(p,s_0,t)|>\lambda\}\cap\mathcal C_n\big)\ \le\ \sum_{\mathbf c}\Prob\big(|S^*_{\mathbf c}|>\lambda L_n/2^d\big)\ \le\ 2^{d+1}\exp\Big(-\frac{c_2'\lambda^2L_n}{1+c_3'\lambda b_n^d}\Big),
\]
after dividing numerator and denominator by $L_n$; $c_2',c_3'$ depend only on $d$, $B_0$ and $C_V$. A union bound over $\mathcal N$ gives (b).

\emph{Part (a).} Fix $(s_0,t)$ and keep only the $m_n\asymp L_n/b_n^d$ cubes meeting $W_n(s_0)$; their number is of this order because the window has lattice radius of order $L_n^{1/d}\gg b_n$. The same construction, with Step 2 applied within each colour class to these cubes only, gives a success event $\mathcal C_n^{(a)}$ with $\Prob(\mathcal C_n^{(a)c})\le m_n\beta(b_n)$, which serves every $p\in\mathcal P$; then \[\Prob(\max_{\mathcal P}|Z_n|>\lambda)\le\Prob(\{\max_{\mathcal P}|Z_n|>\lambda\}\cap\mathcal C_n^{(a)})+m_n\beta(b_n),\] and the first term is bounded as in part (b).

\emph{Step 5 (the coupling costs).} For (b), with $b_n\asymp(L_n/\log L_n)^{1/(2d)}$ and $N_n\le L_n^{1/c}$,
\[
M_n\beta(b_n)\ \lesssim\ N_nb_n^{-d-\theta}\ \lesssim\ L_n^{1/c-(d+\theta)/(2d)}(\log L_n)^{(d+\theta)/(2d)},
\]
which tends to zero if and only if $(d+\theta)/(2d)>1/c$, that is, $\theta>d(2/c-1)$, with strict inequality (at equality the logarithmic factor diverges). This is Assumption~A3. For (a), $m_n\beta(b_n)\lesssim L_nb_n^{-d-\theta}=L_n^{1/2-\theta/(2d)}(\log L_n)^{(d+\theta)/(2d)}\to0$ needs only $\theta>d$. \qed

\subsection{Proof of Lemma~3.6}

\emph{Why a product net.} $Z_n$ is an empirical process indexed jointly by $p\in\bar B(\mu_0,r)$ (a manifold, dimension $\dim M$), $s_0\in D$ (Euclidean, dimension $d$), and $t\in[0,1]$ (dimension $1$); a pointwise concentration inequality such as Lemma~3.5 cannot be applied directly to a supremum over this continuum. We discretize each of the three arguments separately, apply Lemma~3.5 at each point of the resulting product net, and control the oscillation of $Z_n$ between a net point and a nearby point deterministically.

\emph{Step 0 (the event $\mathcal E_n$).} Let $\bar L_n=N_n^{(1+\varsigma)/\varpi}$ and $\mathcal E_n=\{\max_{s\in D_n}\bar L_s(\gamma_H)\le\bar L_n\}$; $\Prob(\mathcal E_n^c)\to0$ by Proposition~2.15.

\emph{Step 1 (three nets, calibrated so that each oscillation is $O(a_n)$).} Two deterministic constants enter. First, $w_n(s_0):=L_n^{-1}\sum_sK_h(s-s_0)\to1$ uniformly over $s_0$ in compact subsets of $\mathrm{int}(D)$ (Lemma~3.5, Step~0), so $w_n(s_0)\le2$ for $n$ large; second, there is $C_W<\infty$ such that, for $n$ large and $|s_0-s_0'|\le h_n$, at most $C_WL_n$ sites have $K_h(s-s_0)+K_h(s-s_0')>0$. Take the meshes
\[
\epsilon:=a_n,\qquad\delta_{s_0}:=a_nh_n,\qquad\delta_t:=(a_n/\bar L_n)^{1/\gamma_H},
\]
an $\epsilon$-net of $\bar B(\mu_0,r)$ of size $N_\epsilon\le C_A(r/\epsilon)^{\dim M}$ (Lemma~3.4), a Euclidean net in $s_0$ of size $N_{s_0}=O(\delta_{s_0}^{-d})$, and a net in $t$ of size $N_t=O(\delta_t^{-1})$. We show that every point $x=(p,s_0,t)$ and its nearest net point $x'$ satisfy, on $\mathcal E_n$,
\[
|Z_n(x)-Z_n(x')|\ \le\ C_{\mathrm{osc}}\,a_n,\qquad C_{\mathrm{osc}}\ :=\ 16r\ +\ 4r^2C_WL_K\ +\ 8r\big(1+C_0^{1/\varpi}\big),
\]
the three terms coming from the three arguments, as follows (the change is made one argument at a time, and the three bounds add up by the triangle inequality).

For $p,p'$ with $d_M(p,p')\le\epsilon$, writing $a=d_M(\xi,p)$, $b=d_M(\xi,p')$, the identity $a^2-b^2=(a-b)(a+b)$ together with $|a-b|\le\epsilon$ (reverse triangle inequality) and $a+b\le4r$ (both distances bounded by the diameter of $\bar B(\mu_0,r)$) gives $|d_M(\xi,p)^2-d_M(\xi,p')^2|\le4r\epsilon$. Both the random sum and its centring change by at most $w_n\cdot4r\epsilon\le8ra_n$, so the $p$-oscillation of $Z_n$ is at most $16r\,a_n$.

For $s_0,s_0'$ with $|s_0-s_0'|\le\delta_{s_0}$, under the convention $K_h(u)=K(u/h_n)$ of Remark~2.3, the chain rule gives $|K_h(s-s_0)-K_h(s-s_0')|\le(L_K/h_n)|s_0-s_0'|$ (a single power of $h_n^{-1}$, from differentiating $K(\cdot/h_n)$ once, not $L_Kh_n^{-d-1}$, which would incorrectly carry the derivative of a density-style prefactor no longer present); since $O(L_n)$ sites contribute to the sum defining $Z_n$ (Lemma~3.5, Step 0), since the centred summands $d_M(\alpha_s(t),p)^2-\E d_M(\alpha_s(t),p)^2$ are bounded by $4r^2$ and at most $C_WL_n$ sites contribute, the $s_0$-oscillation of $Z_n$ is at most $L_n^{-1}\cdot C_WL_n\cdot(L_K/h_n)\delta_{s_0}\cdot4r^2=4r^2C_WL_K\,a_n$.

For $t,t'$ with $|t-t'|\le\delta_t$, on $\mathcal E_n$, the same $a^2-b^2$ identity applied to $d_M(\alpha_s(t),p)$ and $d_M(\alpha_s(t'),p)$, combined with $d_M(\alpha_s(t),\alpha_s(t'))\le\bar L_n|t-t'|^{\gamma_H}$ (definition of $\mathcal E_n$) and the diameter bound $4r$, gives $|d_M(\alpha_s(t),p)^2-d_M(\alpha_s(t'),p)^2|\le4r\bar L_n\delta_t^{\gamma_H}=4ra_n$, so the random part changes by at most $w_n\cdot4ra_n\le8ra_n$. The centring term $\E[d_M(\alpha_s(t),p)^2]$ is deterministic and is not restricted to $\mathcal E_n$; it is handled by Assumption~A8 and Jensen's inequality, $|\E d_M(\alpha_s(t),p)^2-\E d_M(\alpha_s(t'),p)^2|\le4r\,\E d_M(\alpha_s(t),\alpha_s(t'))\le4rC_0^{1/\varpi}\delta_t^{(1+\epsilon_0)/\varpi}$, uniformly in $s$, which is at most $4rC_0^{1/\varpi}\delta_t^{\gamma_H}=4rC_0^{1/\varpi}a_n/\bar L_n\le4rC_0^{1/\varpi}a_n$ because $\gamma_H<\epsilon_0/\varpi<(1+\epsilon_0)/\varpi$, $\delta_t<1$ and $\bar L_n\ge1$; after weighting, the centring changes by at most $8rC_0^{1/\varpi}a_n$. The $t$-oscillation of $Z_n$ is therefore at most $8r(1+C_0^{1/\varpi})a_n$.

\emph{Step 2 (union bound over the product net).} By Step 1, on $\mathcal E_n$, $\Delta_n\le\max_{x'\in\mathcal N}|Z_n(x')|+C_{\mathrm{osc}}a_n$, so $\{\Delta_n>(A+C_{\mathrm{osc}})a_n\}\cap\mathcal E_n\subset\{\max_{\mathcal N}|Z_n|>Aa_n\}$. Lemma~3.5(b), applied at level $\lambda=Aa_n$ to the finite product net $\mathcal N$ of $N_\epsilon N_{s_0}N_t$ points on the coupling event $\mathcal C_n$, then gives
\[
\Prob\big(\{\Delta_n>(A+C_{\mathrm{osc}})a_n\}\cap\mathcal E_n\cap\mathcal C_n\big)\ \le\ N_\epsilon N_{s_0}N_t\cdot2^{d+1}\exp\Big(-\frac{c_2'A^2L_na_n^2}{1+c_3'A\,a_nb_n^d}\Big),
\]
and $\Prob(\mathcal C_n^c)\le M_n\beta(b_n)$.

\emph{Step 3 (why this is $o(1)$: the identity $L_na_n^2=\log L_n$).} By definition, $a_n=\sqrt{\log L_n/L_n}$, so $L_na_n^2=\log L_n$ exactly, and $a_nb_n^d\asymp1$ by the choice of $b_n$. Hence, for $A\ge1$, $c_2'A^2\log L_n/(1+c_3'A\,a_nb_n^d)\ge c_2A\log L_n$ for a constant $c_2>0$, and the exponential term is at most
\[
2^{d+1}\exp(-c_2A\log L_n)\ =\ 2^{d+1}L_n^{-c_2A},
\]
a negative power of $L_n$ whose exponent $c_2A$ can be made arbitrarily large by choosing $A$ large, since only an $O_P(a_n)$ statement is sought. The net size satisfies
\begin{align*}
N_\epsilon N_{s_0}N_t\ &=\ O(a_n^{-\dim M})\cdot O\big((a_nh_n)^{-d}\big)\cdot O\big((\bar L_n/a_n)^{1/\gamma_H}\big)\\
&=\ O\big(a_n^{-\dim M-d-1/\gamma_H}h_n^{-d}\big)\cdot\bar L_n^{1/\gamma_H},
\end{align*}
polynomial in $1/a_n$ and $1/h_n$, hence polynomial in $L_n$, times the factor $\bar L_n^{1/\gamma_H}=N_n^{(1+\varsigma)/(\varpi\gamma_H)}$ from Proposition~2.15, which is also polynomial in $L_n$ because $\log N_n=O(\log L_n)$ by Assumption~A5. Choosing $A$ large enough that $c_2A$ exceeds the polynomial growth exponent of the net size, $L_n^{-c_2A}$ dominates this growth, and the product $N_\epsilon N_{s_0}N_t\cdot2^{d+1}L_n^{-c_2A}\to0$: this is exactly what Assumption~A5 ($L_n/\log L_n\to\infty$, hence $\log L_n\to\infty$) is used for. The coupling term is not multiplied by the net size: the field is coupled once (proof of Lemma~3.5, Step~4), and $\Prob(\mathcal C_n^c)\le M_n\beta(b_n)\to0$ by Assumption~A3. Hence
\[
\Prob\big(\{\Delta_n>(A+C_{\mathrm{osc}})a_n\}\cap\mathcal E_n\cap\mathcal C_n\big)\ =\ o(1).
\]

\emph{Step 4 (assembly).} $\Prob(\Delta_n>(A+C_{\mathrm{osc}})a_n)\le\Prob(\{\Delta_n>(A+C_{\mathrm{osc}})a_n\}\cap\mathcal E_n\cap\mathcal C_n)+\Prob(\mathcal E_n^c)+\Prob(\mathcal C_n^c)=o(1)+o(1)+o(1)=o(1)$ for $A$ fixed and large enough. Since $C_{\mathrm{osc}}$ does not depend on $n$ or $A$, this is exactly $\Delta_n=O_P(a_n)$. \qed

\subsection{Proof of Lemma~3.7}

\emph{Step 1 (a bound on a single shell, via Bernstein).} Fix $\delta\in(0,R_0]$ and write, for $p\in\bar B(\mu_0,r)$ with $d_M(p,\mu)\le\delta$, \[W_s(p):=K_h(s-s_0)\big[d_M(\alpha_s(t),p)^2-d_M(\alpha_s(t),\mu)^2\big],\] so that $Z_n(p,s_0,t)-Z_n(\mu,s_0,t)=L_n^{-1}\sum_sW_s(p)-\E[\cdot]$ (centering as in Lemma~3.5). By the identity $a^2-b^2=(a-b)(a+b)$ with $a=d_M(\alpha_s(t),p)$, $b=d_M(\alpha_s(t),\mu)$, $|a-b|\le d_M(p,\mu)\le\delta$ and $a+b\le4r$ (both $p$ and $\mu$ lie in $\bar B(\mu_0,r)$ and $\xi\in\bar B(\mu_0,r_0)$), so $|d_M(\alpha_s(t),p)^2-d_M(\alpha_s(t),\mu)^2|\le4r\delta$; hence $|W_s(p)|\le\|K\|_\infty\cdot4r\delta=O(\delta)$, a bound of order $\delta$, not the order-$1$ bound $B_0$ of Lemma~3.5. Repeating the parity-class construction and the variance bound of the proof of Lemma~3.5(a) verbatim, with $B_0$ replaced by $O(\delta)$ throughout, gives, for each colour class, $M_{\max}(\delta)=O(\delta b_n^d)$ and $\sigma_n^2(\delta)=O(\delta^2L_n)$. Bernstein's inequality (Step 3 of that proof), at $\lambda=A\delta a_n$ ($A>0$ a constant to be chosen) and on the coupling event $\mathcal C_n^{(a)}$, gives
\[
\Prob\big(\{|Z_n(p,s_0,t)-Z_n(\mu,s_0,t)|>A\delta a_n\}\cap\mathcal C_n^{(a)}\big)\le2^{d+1}e^{-\frac{x^2/2}{\sigma_n^2(\delta)+M_{\max}(\delta)\,x/3}},
\]
with $x:=A\delta a_nL_n/2^d$.
Dividing numerator and denominator by $\delta^2L_n$, and writing $e_n:=a_nb_n^d$, which satisfies $e_n\asymp1$ (since $a_n=\sqrt{\log L_n/L_n}$ and $b_n\asymp(L_n/\log L_n)^{1/(2d)}$), the factor $\delta^2$ cancels:
\[
\Prob\big(\{\cdots>A\delta a_n\}\cap\mathcal C_n^{(a)}\big)\ \le\ 2^{d+1}\exp\Big(-\frac{c_2'A^2a_n^2L_n}{1+c_3'Ae_n}\Big).
\]
For $A\ge1$, the denominator is at most $(1+c_3'\sup_ne_n)A$, so the exponent is at most $-c_2''A\,a_n^2L_n=-c_2''A\log L_n$ (using $L_na_n^2=\log L_n$): the bound is \emph{linear} in $A$, not quadratic, the sub-exponential (Bennett large-deviation) regime, not the sub-Gaussian one. This does not affect what follows, only the rate at which $A$ must be chosen large. Thus, on the coupling event $\mathcal C_n^{(a)}$ of Lemma~3.5(a) (a single event for the fixed window and all $p$),
\[
\Prob\big(\{|Z_n(p,s_0,t)-Z_n(\mu,s_0,t)|>A\delta a_n\}\cap\mathcal C_n^{(a)}\big)\ \le\ 2^{d+1}L_n^{-c_2''A}.
\]

\emph{Step 2 (chaining over $p$ within the shell, at fixed $\delta$).} An $\epsilon$-net of $\{p\in\bar B(\mu_0,r):d_M(p,\mu)\le\delta\}$ with $\epsilon\asymp\delta a_n$ has, by Lemma~3.4, size $N_\epsilon(\delta)=O((\min(\delta,r)/\epsilon)^{\dim M})=O(a_n^{-\dim M})$, not depending on $\delta\in(0,R_0]$. Take $\epsilon:=\delta a_n$. For $p$ in the shell and its nearest net point $p'$, $[Z_n(p)-Z_n(\mu)]-[Z_n(p')-Z_n(\mu)]=Z_n(p)-Z_n(p')$, and the $p$-oscillation bound of Lemma~3.6, Step 1, gives $|Z_n(p)-Z_n(p')|\le16r\,\epsilon=C'_{\mathrm{osc}}\delta a_n$ with $C'_{\mathrm{osc}}:=16r$, deterministically (no event is needed, since only $p$ varies). Hence $\Delta_n(\delta)\le\max_{p'}|Z_n(p')-Z_n(\mu)|+C'_{\mathrm{osc}}\delta a_n$, and the union bound over the net, at fixed $\delta$ and level $A\delta a_n$, gives
\[
\Prob\big(\Delta_n(\delta)>(A+C'_{\mathrm{osc}})\delta a_n\big)\ \le\ O(a_n^{-\dim M})\cdot2^{d+1}L_n^{-c_2''A}+\Prob\big(\mathcal C_n^{(a)c}\big)\ =\ o(1)
\]
for $A$ large enough, by the same argument as Lemma~3.6, Step 3 (the net size is polynomial in $L_n$, dominated by $L_n^{-c_2''A}$ for $A$ large).

\emph{Step 3 (dyadic peeling, to make this uniform in $\delta$).} The bound of Step 2 holds for each \emph{fixed} $\delta$; to obtain a bound holding simultaneously for all $\delta\in(0,R_0]$, set $\delta_j:=2^{-j}R_0$ for $j=0,1,\ldots,J_n$, with $J_n:=\lceil\log_2(R_0/a_n)\rceil=O(\log L_n)$, so that $\delta_{J_n}\le a_n<2\delta_{J_n}$ is the smallest shell; scales below $a_n$ are handled by monotonicity at the end of this step. All shells are controlled on the \emph{same} coupling event $\mathcal C_n^{(a)}$, which does not depend on $\delta$ or $p$ (it is built from the block variables only, proof of Lemma~3.5, Step~4). Intersecting with it before the union bound over the $J_n+1$ shells, the coupling failure is counted once:
\begin{align*}
\Prob\Big(\exists j\le J_n:\ \Delta_n(\delta_j)>A'\delta_ja_n\Big)\ &\le\ \sum_{j=0}^{J_n}\Prob\Big(\{\Delta_n(\delta_j)>A'\delta_ja_n\}\cap\mathcal C_n^{(a)}\Big)+\Prob\big(\mathcal C_n^{(a)c}\big)\\
&\le\ C(J_n+1)\,a_n^{-\dim M}L_n^{-c_2''A}+m_n\beta(b_n)\ =\ o(1),
\end{align*}
where $A':=A+C'_{\mathrm{osc}}$, the extra factor $J_n=O(\log L_n)$ being absorbed exactly as the net-size corrections in Lemma~3.6, by choosing $A$ large enough. Since $\Delta_n(\delta)$ is non-decreasing in $\delta$, for any $\delta\in(\delta_j,\delta_{j-1}]$, $\Delta_n(\delta)\le\Delta_n(\delta_{j-1})\le A'\delta_{j-1}a_n=2A'\delta_ja_n\le2A'\delta a_n$ on the event above: the bound extends from the dyadic grid to all of $[a_n,R_0]$ at the cost of a further factor $2$. For $\delta\in(0,a_n]$ we use the shell $\delta_{J_n-1}=2\delta_{J_n}$, which satisfies $a_n<\delta_{J_n-1}\le2a_n$ (the shell $\delta_{J_n}\le a_n$ would not do, since $\Delta_n(\delta)\ge\Delta_n(\delta_{J_n})$ when $\delta_{J_n}<\delta\le a_n$). By monotonicity, on the same event, $\Delta_n(\delta)\le\Delta_n(\delta_{J_n-1})\le A'\delta_{J_n-1}a_n\le2A'a_n^2$, and no finer shell is needed: dividing by $\delta$ would blow up as $\delta\downarrow0$, which is why the statement is normalized by $\max(\delta,a_n)$ rather than by $\delta$.

\emph{Conclusion.} With $A'=A+C'_{\mathrm{osc}}$ and $C'_{\mathrm{osc}}=16r$ independent of $n$ and $A$, $\Prob\big(\exists\delta\in(0,R_0]:\Delta_n(\delta)>2A'a_n\max(\delta,a_n)\big)=o(1)$, i.e., $\sup_{\delta\in(0,R_0]}\Delta_n(\delta)/\max(\delta,a_n)=O_P(a_n)$. \qed

\subsection{Proof of Lemma~3.8}

Throughout, $w_n\le2$ and $C_W$ are as in Lemma~3.6, Step~1, $\mathcal E_n$ is the event of Lemma~3.6, Step~0, and $\mathcal C_n$ the global coupling event of Lemma~3.5(b); $\Prob(\mathcal E_n^c)+\Prob(\mathcal C_n^c)\to0$ by Proposition~2.15 and Assumption~A3.

\emph{Step 1 (nets at a fixed scale $\delta\ge a_n/2$).} Take a net $\mathcal Q$ of $\bar B(\mu_0,r)$ of mesh $\delta a_n$; for each $q'\in\mathcal Q$, a net $\mathcal P(q')$ of $\bar B(q',2\delta)\cap\bar B(\mu_0,r)$ of mesh $\delta a_n$; the net of mesh $\delta_{s_0}=a_nh_n$ in $s_0$ and the net of mesh $\delta_t=(a_n/\bar L_n)^{1/\gamma_H}$ in $t$ of Lemma~3.6. By Lemma~3.4, $|\mathcal Q|\le C_A(r/(\delta a_n))^m\le C_A(2r/a_n^2)^m$ and $|\mathcal P(q')|\le C_A(2/a_n)^m$, so the product net $\mathcal N_\delta$ has a cardinality polynomial in $L_n$, uniformly in $\delta\ge a_n/2$. Given $(p,q,s_0,t)$ with $d_M(p,q)\le\delta$, choose $q'\in\mathcal Q$ with $d_M(q,q')\le\delta a_n$; then $d_M(p,q')\le\delta(1+a_n)\le2\delta$, and choose $p'\in\mathcal P(q')$ with $d_M(p,p')\le\delta a_n$; finally choose the nearest net points $s_0'$, $t'$. All points lie in $\bar B(\mu_0,r)$, and $d_M(p',q')\le2\delta$ since $p'\in\bar B(q',2\delta)$.

\emph{Step 2 (explicit oscillation).} Write $D_n(p,q;s_0,t):=Z_n(p,s_0,t)-Z_n(q,s_0,t)$. On $\mathcal E_n$:
\begin{itemize}[leftmargin=*]
\item changing $p\to p'$ and $q\to q'$ costs at most $16r\,\delta a_n$ each (the $p$-oscillation bound of Lemma~3.6, Step~1, with mesh $\delta a_n$), in total $32r\,\delta a_n$;
\item changing $s_0\to s_0'$, at the pair $(p',q')$, costs at most $L_n^{-1}\cdot C_WL_n\cdot(L_K/h_n)\delta_{s_0}\cdot2\cdot4r\cdot2\delta=16rC_WL_K\,\delta a_n$, since the centred summands $[d_M(\alpha_s(t),p')^2-d_M(\alpha_s(t),q')^2]-\E[\cdot]$ are bounded by $2\cdot4r\,d_M(p',q')\le16r\delta$;
\item changing $t\to t'$ costs, by Lemma~2.4(d) and the definition of $\mathcal E_n$, at most $w_n\cdot\pi\,d_M(p',q')\cdot\bar L_n\delta_t^{\gamma_H}$ for the random part and, by Assumption~A8 and Jensen's inequality as in Lemma~3.6, Step~1, at most $w_n\cdot\pi\,d_M(p',q')\cdot C_0^{1/\varpi}a_n$ for the centring; with $w_n\le2$, $\bar L_n\delta_t^{\gamma_H}=a_n$ and $d_M(p',q')\le2\delta$, this is at most $4\pi(1+C_0^{1/\varpi})\,\delta a_n$.
\end{itemize}
Hence, on $\mathcal E_n$, $\Delta^{\mathrm u}_n(\delta)\le\max_{\mathcal N_\delta}|D_n|+C^{\mathrm u}_{\mathrm{osc}}\,\delta a_n$.

\emph{Step 3 (Bernstein at a net point, on the global coupling event).} At a net point, $D_n=L_n^{-1}\sum_sY_s$ with centred summands $Y_s=K_h(s-s_0)\big([d_M(\alpha_s(t),p')^2-d_M(\alpha_s(t),q')^2]-\E[\cdot]\big)$ bounded by $B_\delta:=2\|K\|_\infty\cdot4r\cdot2\delta=O(\delta)$. Steps~1--4 of the proof of Lemma~3.5(b), with $B_0$ replaced by $B_\delta$ (so that $C_V$ becomes $O(\delta^2)$), give on $\mathcal C_n$ the bound $2^{d+1}\exp\big(-c_2'A^2a_n^2L_n/(1+c_3'Ae_n)\big)\le2^{d+1}L_n^{-c_2''A}$ at level $A\delta a_n$, the factor $\delta^2$ cancelling as in Lemma~3.7, Step~1. Since $\mathcal C_n$ is built from the block variables only, it serves all net points, all scales and all $(s_0,t)$ at once.

\emph{Step 4 (scales and conclusion).} With $\delta_j:=2^{-j}R_0$, $0\le j\le J_n:=\lceil\log_2(R_0/a_n)\rceil$, all $\delta_j\ge a_n/2$, and $A^{\mathrm u}:=A+C^{\mathrm u}_{\mathrm{osc}}$,
\[
\Prob\Big(\exists j\le J_n:\Delta_n^{\mathrm u}(\delta_j)>A^{\mathrm u}\delta_ja_n\Big)\ \le\ \sum_{j=0}^{J_n}|\mathcal N_{\delta_j}|\,2^{d+1}L_n^{-c_2''A}+\Prob(\mathcal E_n^c)+\Prob(\mathcal C_n^c),
\]
the coupling and path-regularity failures being counted once; the first term tends to $0$ for $A$ large, since $J_n=O(\log L_n)$ and $|\mathcal N_{\delta_j}|$ is polynomial in $L_n$. On the complementary event, monotonicity of $\Delta_n^{\mathrm u}$ in $\delta$ gives, exactly as in Lemma~3.7, Step~3, $\Delta_n^{\mathrm u}(\delta)\le2A^{\mathrm u}\delta a_n$ for $\delta\in[a_n,R_0]$ and, using the shell $\delta_{J_n-1}\in(a_n,2a_n]$, $\Delta_n^{\mathrm u}(\delta)\le2A^{\mathrm u}a_n^2$ for $\delta\in(0,a_n]$. \qed

\subsection{Proof of Theorem~3.1}\label{app:thm1}

\emph{Step 1 (existence and measurability).} $\hat\mu_n(s_0,t)$ is defined (Remark~2.1) as a minimizer over $\bar B(\mu_0,r)$, which is compact by the Hopf--Rinow theorem, since $M$ is complete \citep[Ch.~7]{docarmo1992}; $p\mapsto F_n(p):=L_n^{-1}\sum_sK_h(s-s_0)d_M(\alpha_s(t),p)^2$ is continuous on it, so a minimizer exists by the extreme value theorem. It is unique almost surely (Proposition~2.5), and, being the unique minimizer of a random continuous function on a compact metric space, it is a random variable by the measurable maximum theorem \citep[\S18.3]{aliprantis2006}. Likewise, the suprema over $p$, $q$, $s_0$ and $t$ appearing in Lemmas~3.6, 3.7 and 3.8 are suprema of processes jointly continuous in these arguments (the paths $\alpha_s$ are continuous, $K$ is Lipschitz and $d_M$ is continuous), hence equal to suprema over countable dense subsets, and are measurable.

\emph{Step 2 (population problem: uniqueness and quadratic growth).} Under Assumption~A1, for every $\xi\in\bar B(\mu_0,r_0)$ and $p\in\bar B(\mu_0,r)$, $\mathrm{Hess}_p\,d_M(\xi,\cdot)^2\succeq2c_0I$ with $c_0:=c_*\in(0,1]$ the constant of Proposition~2.9, not depending on $\xi$. By Lemma~2.4(e) we may differentiate twice under the expectation, so $\mathrm{Hess}\,F\succeq2c_0I$ on $\bar B(\mu_0,r)$, where $F:=F_{s_0,t}$; the same holds, with the same $c_0$, for any average $\sum_s\omega_sF_{s,t}$ with nonnegative weights summing to one. Hence $F$ has a unique minimizer $\mu:=\mu(s_0,t)$ on $\bar B(\mu_0,r)$, which lies in $\bar B(\mu_0,r_0)$ by Proposition~2.5, so that $\nabla F(\mu)=0$. For $p\in\bar B(\mu_0,r)$, let $\upsilon:[0,1]\to M$ be the minimizing geodesic from $\mu$ to $p$; it stays in $\bar B(\mu_0,r)$, which is geodesically convex by Lemma~2.4(a), and $f(\tau):=F(\upsilon(\tau))$ satisfies $f'(0)=0$ and $f''(\tau)\ge2c_0\,d_M(p,\mu)^2$. Integrating twice gives the quadratic growth inequality
\[
F(p)-F(\mu)\ \ge\ c_0\,d_M(p,\mu)^2,\qquad\forall\,p\in\bar B(\mu_0,r).
\]

\emph{Step 3 (self-normalization and the basic inequality).} Let $w_n:=L_n^{-1}\sum_sK_h(s-s_0)$. By Step~0 of the proof of Lemma~3.5, $w_n\to1$, uniformly over $s_0$ in compact subsets of the interior of $D$, so $w_n\ge1/2$ for $n$ large. The minimizer of $F_n$ is unchanged by a positive factor, so $\hat\mu_n$ also minimizes the self-normalized objective
\[
\tilde F_n(p)\ :=\ \frac{F_n(p)}{w_n}\ =\ \sum_s\omega_s\,d_M(\alpha_s(t),p)^2,\qquad \omega_s:=\frac{K_h(s-s_0)}{\sum_{s'}K_h(s'-s_0)},
\]
so that $\sum_s\omega_s=1$.
Its mean is $\E\tilde F_n=\bar F_n:=\sum_s\omega_sF_{s,t}$ and its centred part is $\tilde F_n-\E\tilde F_n=Z_n(\cdot,s_0,t)/w_n$, with $Z_n$ as in Lemma~3.5. Write $\mathrm{bias}(p):=\bar F_n(p)-F(p)$, so that $\tilde F_n-F=Z_n/w_n+\mathrm{bias}$. Since $\tilde F_n(\hat\mu_n)\le\tilde F_n(\mu)$,
\begin{align*}
F(\hat\mu_n)-F(\mu)\ &\le\ -\big[(\tilde F_n-F)(\hat\mu_n)-(\tilde F_n-F)(\mu)\big]\\
&\le\ 2\,\big|Z_n(\hat\mu_n,s_0,t)-Z_n(\mu,s_0,t)\big|+\big|\mathrm{bias}(\hat\mu_n)-\mathrm{bias}(\mu)\big| .
\end{align*}
With $\delta_n:=d_M(\hat\mu_n,\mu)$, the first term is at most $2\Delta_n(\delta_n)$, where $\Delta_n$ is the localized modulus of Lemma~3.7. Since $\hat\mu_n,\mu\in\bar B(\mu_0,r_0)$ (Proposition~2.5), $\delta_n\le2r_0<R_0=2r$, so $\delta_n$ lies in the range of Lemma~3.7. Since $\delta_n$ is random, it matters that Lemma~3.7 holds uniformly over all $\delta\in(0,R_0]$: for every $\varepsilon>0$ there is $A$ such that, for $n$ large, the event
\[
\mathcal G_n(A)\ :=\ \Big\{\Delta_n(\delta)\le Aa_n\max(\delta,a_n)\ \text{ for all }\delta\in(0,R_0]\Big\}
\]
has probability at least $1-\varepsilon$. On $\mathcal G_n(A)$ we may take $\delta=\delta_n$.

\emph{Step 4 (bias of the difference).} For every active site, $\|s/\nu_n-s_0\|\le h_n$, so for $n$ large $(s,t)$ lies in the neighbourhood of $\mcK$ where Assumption~A7 holds, and with $p=\hat\mu_n$, $p'=\mu$ it gives
\[
\big|[F_{s,t}(\hat\mu_n)-F_{s,t}(\mu)]-[F_{s_0,t}(\hat\mu_n)-F_{s_0,t}(\mu)]\big|\ \le\ C\,\|s/\nu_n-s_0\|^{\beta_H}\,\delta_n\ \le\ Ch_n^{\beta_H}\delta_n .
\]
Since the weights $\omega_s$ are nonnegative and sum to one, $\mathrm{bias}(\hat\mu_n)-\mathrm{bias}(\mu)=\sum_s\omega_s\big\{[F_{s,t}(\hat\mu_n)-F_{s,t}(\mu)]-[F_{s_0,t}(\hat\mu_n)-F_{s_0,t}(\mu)]\big\}$, hence
\[
\big|\mathrm{bias}(\hat\mu_n)-\mathrm{bias}(\mu)\big|\ \le\ Ch_n^{\beta_H}\delta_n .
\]
This bound is deterministic given $\hat\mu_n$, and the constant $C$ does not depend on $(s_0,t)$. Self-normalization matters here: with the unnormalized $F_n$ the difference would carry an extra term $(w_n-1)[F(\hat\mu_n)-F(\mu)]$, of order $|w_n-1|\,\delta_n$, and $|w_n-1|$, a Riemann-sum error, need not be $O(a_n+h_n^{\beta_H})$.

\emph{Step 5 (assembly).} On $\mathcal G_n(A)$, Steps 2--4 give
\[
c_0\delta_n^2\ \le\ F(\hat\mu_n)-F(\mu)\ \le\ 2Aa_n\max(\delta_n,a_n)+Ch_n^{\beta_H}\delta_n .
\]
If $\delta_n\le a_n$, the bound $\delta_n\le a_n$ already holds. Otherwise $\max(\delta_n,a_n)=\delta_n>0$, and dividing by $\delta_n$ gives $\delta_n\le(2Aa_n+Ch_n^{\beta_H})/c_0$. In both cases, on $\mathcal G_n(A)$,
\[
\delta_n\ \le\ \max\Big\{a_n,\ \frac{2Aa_n+Ch_n^{\beta_H}}{c_0}\Big\}\ \le\ C'(A)\big(a_n+h_n^{\beta_H}\big),
\]
and since $\Prob(\mathcal G_n(A))\ge1-\varepsilon$ for $n$ large, with $\varepsilon$ arbitrary, $\delta_n=O_P(a_n+h_n^{\beta_H})$, which is the claimed rate at a fixed $(s_0,t)$.

\emph{Step 6 (uniformity over $\mcK$).} Existence, uniqueness and interiority of $\hat\mu_n(s_0,t)$ hold simultaneously for all $(s_0,t)\in\mcK$ on the single almost sure event $\{\alpha_s(t)\in\bar B(\mu_0,r_0)\ \forall s\in D_n,\ \forall t\in[0,1]\}$, which, by continuity of the paths and closedness of the ball, coincides with the countable intersection over $t$ rational. The pointwise argument cannot simply be repeated over a net in $(s_0,t)$: Lemma~3.7 pays a coupling cost $m_n\beta(b_n)$ for each window, which a union bound would multiply by the size of the net. Instead we use Lemma~3.8, which works on the single global coupling event and replaces the centre $\mu(s_0,t)$ by an arbitrary $q\in\bar B(\mu_0,r)$; this avoids any regularity requirement on $(s_0,t)\mapsto\mu(s_0,t)$. Since $\Delta^{\mathrm u}_n(\delta)\ge\Delta_n(\delta)$ at every $(s_0,t)$, the event of Lemma~3.8 implies $\mathcal G_n(2A^{\mathrm u})$ simultaneously for all $(s_0,t)\in\mcK$. Steps~3--5 then apply verbatim at every $(s_0,t)$: the constant $c_0$ of Step~2, the constant of Step~4 and the bounds $1/2\le w_n\le2$ (Lemma~3.5, Step~0) are uniform in $(s_0,t)\in\mcK$, so that, on that event, $\sup_{\mcK}d_M\big(\hat\mu_n(s_0,t),\mu(s_0,t)\big)\le C'(A)(a_n+h_n^{\beta_H})$. \qed

\subsection{Proof of Corollary~3.2}\label{pr:cor}
\begin{proof}
We check that Steps~1--5 of the proof of Theorem~3.1, at the fixed point $(s_0,t)$, use only the stated assumptions. Step~1 (existence) uses compactness and continuity. Step~2 (quadratic growth) uses Assumption~A1 through Propositions~2.5 and 2.9. Step~3 uses the self-normalization, $w_n\to1$ (Step~0 of the proof of Lemma~3.5, which needs only Assumption~A5), and Lemma~3.7 at the fixed $(s_0,t)$. Step~4 uses Assumption~A7. Step~5 is algebra. It remains to see what Lemma~3.7 uses at a fixed $(s_0,t)$. Its proof works on the \emph{local} coupling event $\mathcal C_n^{(a)}$ of Lemma~3.5(a), built from the $m_n\asymp L_n/b_n^d$ cubes meeting the window of $s_0$, whose failure probability $m_n\beta(b_n)$ tends to zero under Assumption~A2 ($\theta>d$); it applies Bernstein's inequality to block sums of summands bounded by $4r\|K\|_\infty\delta$ (Assumption~A1); and it takes nets in the variable $p$ only (Lemma~3.4), the oscillation between net points being controlled by the identity $a^2-b^2=(a-b)(a+b)$, which is deterministic. No net in $s_0$ or in $t$ is involved, hence neither the event $\mathcal E_n$ of Lemma~3.6 nor Proposition~2.15 (and so neither Assumption~A8), nor the global coupling of Lemma~3.5(b) and Assumption~A3, nor Assumption~A6. The net size is $O(a_n^{-\dim M})$ per scale and the number of dyadic scales is $O(\log L_n)$, both polynomial in $L_n$, which is all that the union bound requires.
\end{proof}

\subsection{Proof of Lemma~4.4}

Fix an orthonormal basis $(e_1,\ldots,e_m)$ of $T_\mu M$ and write $\varphi_k:=\langle\varphi,e_k\rangle$. All constants below come from the common compact region $\mathcal K_\varphi$ described at the beginning of the proof of Theorem~4.1, and are therefore uniform over sites, times, $n$ and $|v|\le\rho_0$.

\emph{Step 1 (uniform summand bounds).} For $|v|\le r_n$ and each $k$, the summand of $\langle\hat G_n(v)-\hat G_n(0),e_k\rangle$ at site $s$ is $Y_{s,k}(v):=K_h(s-s_0)\big([\varphi_k(\alpha_s(t),v)-\varphi_k(\alpha_s(t),0)]-\E[\cdot]\big)$, and $|Y_{s,k}(v)|\le2\|K\|_\infty C_\varphi|v|\le B_r:=2\|K\|_\infty C_\varphi r_n$, uniformly in $s$, $k$ and $|v|\le r_n$.

\emph{Step 2 (uniform variance bound).} Step~1 of the proof of Lemma~3.5, with $B_0$ replaced by $B_r$, gives $\mathrm{Var}\big(\sum_{s\in S}Y_{s,k}(v)\big)\le C_V(r_n)|S|$ for every finite $S$, with \[C_V(r_n):=B_r^2\big(1+C\sum_{k\ge1}k^{d-1}\beta(k)\big)=O(r_n^2),\] uniformly in $v$ and $k$.

\emph{Step 3 (one coupling for all $v$ and $k$).} Let $\mathcal C_n^{(a)}$ be the local coupling event of Lemma~3.5(a), built from the curve-valued variables $(\alpha_s)_{s\in B_{\mathbf i}}$ of the $m_n\asymp L_n/b_n^d$ parity cubes meeting $W_n(s_0)$. Each block sum $\sum_{s\in B_{\mathbf i}}Y_{s,k}(v)$ is a measurable function of these variables, so the single event $\mathcal C_n^{(a)}$, with $\Prob(\mathcal C_n^{(a)c})\le m_n\beta(b_n)\to0$ under $\theta>d$, serves all $v$ and all $k$ simultaneously.

\emph{Step 4 (Bernstein at a fixed $v$).} On $\mathcal C_n^{(a)}$, Steps~3--4 of the proof of Lemma~3.5, with maximal block size $B_rb_n^d$ and total variance $O(r_n^2L_n)$ per colour class, give at level $Ar_na_n$
\begin{align*}
\Prob\Big(\Big\{\big|\langle\hat G_n(v)-\hat G_n(0),e_k\rangle\big|>Ar_na_n\Big\}\cap\mathcal C_n^{(a)}\Big)\ &\le\ 2^{d+1}\exp\Big(-\frac{c_2'A^2a_n^2L_n}{1+c_3'Ae_n}\Big)\\
&\le\ 2^{d+1}L_n^{-c_2''A},
\end{align*}
the factor $r_n^2$ cancelling exactly as $\delta^2$ in Lemma~3.7, Step~1.

\emph{Step 5 (net and oscillation).} Let $\mathcal V$ be a Euclidean net of $\{|v|\le r_n\}\subset T_\mu M$ of mesh $r_na_n$, with $|\mathcal V|\le(3/a_n)^m$. For $|v|\le r_n$ and $v'\in\mathcal V$ with $|v-v'|\le r_na_n$, $|\tilde G_n(v)-\tilde G_n(v')|\le w_nC_\varphi|v-v'|\le2C_\varphi r_na_n$ and the same holds for $\E\tilde G_n$, so $|\hat G_n(v)-\hat G_n(v')|\le4C_\varphi r_na_n$, deterministically. Hence each coordinate satisfies $\sup_{|v|\le r_n}|\langle\hat G_n(v)-\hat G_n(0),e_k\rangle|\le\max_{v'\in\mathcal V}|\langle\hat G_n(v')-\hat G_n(0),e_k\rangle|+4C_\varphi r_na_n$.

\emph{Step 6 (conclusion).} By Steps~4--5 and a union bound over $\mathcal V$ and the $m$ coordinates,
\begin{multline*}
\Prob\Big(\sup_{|v|\le r_n}\max_k\big|\langle\hat G_n(v)-\hat G_n(0),e_k\rangle\big|>(A+4C_\varphi)r_na_n\Big)\\ \le\ m\Big(\frac3{a_n}\Big)^m2^{d+1}L_n^{-c_2''A}+m_n\beta(b_n),
\end{multline*}
which tends to zero for $A$ large, since $(3/a_n)^m$ is polynomial in $L_n$; the Euclidean norm is at most $\sqrt m$ times the maximal coordinate. \qed

\subsection{Proof of Theorem~4.1}\label{app:thm2}

Throughout, $F_n(p):=L_n^{-1}\sum_sK_h(s-s_0)\,d_M(\alpha_s(t),p)^2$ and
\[
G_n(p)\ :=\ L_n^{-1}\sum_sK_h(s-s_0)\,\log_p\alpha_s(t)\ \in\ T_pM,
\]
so that $\nabla F_n=-2G_n$ on $\bar B(\mu_0,r)$ (off the cut locus, by Assumption~A1).

\emph{Set-up, and the transported score field.} Identify $T_\mu M$ with $\R^m$, $m=\dim M$, by an orthonormal frame, and let $\rho_0:=r-r_0>0$, so that $\exp_\mu(v)\in\bar B(\mu_0,r)$ for $|v|\le\rho_0$ (because $\mu\in\bar B(\mu_0,r_0)$ by Proposition~2.5). For such $v$ let $P_v:T_{\exp_\mu v}M\to T_\mu M$ be parallel transport along the geodesic $\tau\mapsto\exp_\mu(\tau v)$, $\tau\in[0,1]$; it is a linear isometry, and $v\mapsto P_v$ is smooth. The vectors $\log_p(\xi)$ at different base points $p$ lie in different tangent spaces and cannot be compared directly; we therefore work with the transported field
\[
\tilde G_n(v)\ :=\ P_v\,G_n\big(\exp_\mu v\big)\ =\ L_n^{-1}\sum_sK_h(s-s_0)\,\varphi\big(\alpha_s(t),v\big),
\]
where $\varphi(\xi,v):=P_v\log_{\exp_\mu v}(\xi)\in T_\mu M$,
with mean $\bar G_n(v):=\E\tilde G_n(v)$ and centered part $\hat G_n(v):=\tilde G_n(v)-\bar G_n(v)$. Note $\tilde G_n(0)=G_n(\mu)$. \emph{A common compact region.} All the geometric objects of this proof are evaluated on the single compact set
\[
\mathcal K_\varphi\ :=\ \big\{(\xi,v):\ \xi\in\bar B(\mu_0,r_0),\ v\in T_\mu M,\ |v|\le\rho_0\big\},
\]
which does not depend on $n$, on the site $s$, or on the random data. For $(\xi,v)\in\mathcal K_\varphi$, both $\xi$ and $\exp_\mu v$ lie in $\bar B(\mu_0,r)$ (as $d_M(\mu_0,\exp_\mu v)\le r_0+\rho_0=r$), so $(\xi,\exp_\mu v)$ belongs to the set $\mathcal D=\bar B(\mu_0,r)^2$ of Lemma~2.4(b), on which $d_M\le2r<i_0$ and no pair is in the cut locus of the other. Since $v\mapsto\exp_\mu v$ and $v\mapsto P_v$ are smooth on $\{|v|\le\rho_0\}$ (radial geodesics of length $<i_0$), $\varphi$ is $C^\infty$ on $\mathcal K_\varphi$, and every one of its derivatives, as well as every derivative of order at most $3$ of $(\xi,p)\mapsto d_M(\xi,p)^2$ on $\mathcal D$, is bounded by a constant depending only on $\mathcal K_\varphi$ and $\mathcal D$. These bounds are finite by smoothness and compactness; we do not claim that they are controlled by the sectional curvature bounds alone, since third derivatives also involve the covariant derivative of the curvature tensor on $\mathcal D$. Because $\alpha_s(t)\in\bar B(\mu_0,r_0)$ for every $s$ and $t$, and every $v$ used below satisfies $|v|\le\rho_0$, the same constants serve for all sites, all times, all $n$ and all $v$. In particular $\varphi(\xi,\cdot)$ is Lipschitz on $\{|v|\le\rho_0\}$ with a constant $C_\varphi:=\sup_{\mathcal K_\varphi}\|\partial_v\varphi\|$ not depending on $\xi$, and, by Lemma~2.4(e), the kernel-weighted averages $\bar F_n$ below have covariant derivatives of order at most $3$ bounded on $\bar B(\mu_0,r)$ by $C_3:=\sup_{\mathcal D}\max_{k\le3}\|\nabla^k_pd_M^2\|$, uniformly in $n$.

\emph{First-order condition.} By Proposition~2.5, $\hat\mu_n$ is almost surely an interior minimizer of the smooth function $F_n$, and $\nabla_pd_M(\xi,p)^2=-2\log_p(\xi)$ off the cut locus, so $\nabla F_n=-2G_n$ and $G_n(\hat\mu_n)=0$. With $\hat v_n:=\log_\mu\hat\mu_n$ and $|\hat v_n|\le\rho_0$ with probability tending to one (Corollary~3.2), this reads $\tilde G_n(\hat v_n)=0$ (parallel transport is an isometry).

\emph{Deterministic linearization of the mean field.} Let $w_n:=L_n^{-1}\sum_sK_h(s-s_0)\to1$ and let $\bar F_n:=w_n^{-1}L_n^{-1}\sum_sK_h(s-s_0)F_{s,t}$ be the kernel-weighted average of the population objectives, so that $\E G_n(p)=-\tfrac12w_n\nabla\bar F_n(p)$ and $\bar G_n(v)=-\tfrac12w_n\Psi_n(v)$, with $\Psi_n(v):=P_v\nabla\bar F_n(\exp_\mu v)$. We work in normal coordinates $x$ at $\mu$ on the Euclidean ball $\{|x|\le\rho_0\}$ (legitimate since $\rho_0<i_0$); on this fixed compact set the metric coefficients $g_{ij}$ and the Christoffel symbols $\Gamma^k_{ij}$, together with all their derivatives, are bounded, $g_{ij}(0)=\delta_{ij}$ and $\Gamma^k_{ij}(0)=0$. As noted above, all derivatives of order at most $3$ of $p\mapsto d_M(\xi,p)^2$ are bounded on the common region $\mathcal D$, uniformly in $\xi\in\bar B(\mu_0,r_0)$, so that, by differentiation under the expectation (Lemma~2.4(e)), $F_{s,t}$ and every kernel-weighted average $\bar F_n$ have coordinate derivatives of order at most $3$ bounded by a constant $C_3$ independent of $n$, $s$ and $t$.

\emph{(i) The derivative of $\Psi_n$ at $0$.} Parallel transport along the radial geodesic $\tau\mapsto\tau v$ solves $\dot V^k=-\Gamma^k_{ij}(\tau v)v^iV^j$; since $\Gamma(x)=O(|x|)$, this gives $P_v=I+O(|v|^2)$ in coordinates, and likewise $g^{ij}(x)=\delta^{ij}+O(|x|^2)$ in normal coordinates. Hence $\Psi_n(v)=\partial\bar F_n(v)+O(|v|^2)$, where $\partial\bar F_n$ is the coordinate gradient, whence $D\Psi_n(0)=\partial^2\bar F_n(0)=\mathrm{Hess}\,\bar F_n(\mu)$ (the Christoffel symbols vanish at the origin, so the covariant and coordinate Hessians coincide at $\mu$). Since $v\mapsto P_v$ and $g^{ij}$ are smooth with bounded derivatives and the third derivatives of $\bar F_n$ are bounded by $C_3$, $\Psi_n$ is $C^2$ with $\|D^2\Psi_n\|\le C$, so $\|D\Psi_n(v)-D\Psi_n(0)\|\le C|v|$ uniformly in $n$.

\emph{(ii) Comparing Hessians.} Fix an active site $s$ and put $u:=F_{s,t}-F_{s_0,t}$. Taking $p'\to p$ in Assumption~A7 gives $|du(p)|_g\le C\|s/\nu_n-s_0\|^{\beta_H}\le Ch_n^{\beta_H}=:\varepsilon_n$ for all $p$ in the ball, hence $|\partial u(x)|\le C\varepsilon_n$ in coordinates (the metric is equivalent to the Euclidean one on the ball), while $|\partial^3u|\le 2C_3$. Fix a unit vector $e$ and $0<\tau\le\rho_0$. Taylor's formula for $\partial_eu$ along the segment $[0,\tau e]$ gives $\partial_eu(\tau e)=\partial_eu(0)+\tau\,\partial^2_{ee}u(0)+\mathcal R$, with $|\mathcal R|\le\tfrac12\tau^2\cdot2C_3$, so
\[
\tau\,\big|\partial^2_{ee}u(0)\big|\ \le\ 2C\varepsilon_n+C_3\tau^2,\qquad\text{i.e.}\qquad \big|\partial^2_{ee}u(0)\big|\ \le\ \frac{2C\varepsilon_n}{\tau}+C_3\tau .
\]
Choosing $\tau=\min\{\varepsilon_n^{1/2},\rho_0\}$ (so $\tau=\varepsilon_n^{1/2}$ for $n$ large, since $\varepsilon_n\to0$) yields $|\partial^2_{ee}u(0)|\le C\varepsilon_n^{1/2}$. As $\partial^2u(0)$ is a symmetric matrix, its operator norm is $\sup_{|e|=1}|\partial^2_{ee}u(0)|$, hence $\|\mathrm{Hess}\,F_{s,t}(\mu)-H\|=\|\partial^2u(0)\|\le Ch_n^{\beta_H/2}$. This is the interpolation inequality $\|D^2u(0)\|\lesssim\|Du\|_\infty^{1/2}\|D^3u\|_\infty^{1/2}$ in the form needed (only the value at the center $\mu$ is used, so there is no boundary effect). The bound is linear in the weights, so it holds for the kernel-weighted average $\bar F_n$ with the same constant. Since $w_n\to1$ as well, we get
\begin{gather*}
\bar G_n(v)\ =\ \bar G_n(0)\ -\ \tfrac12Hv\ +\ \varrho_n(v),\qquad|v|\le\rho_0,\\
|\varrho_n(v)|\ \le\ C\big(h_n^{\beta_H/2}+|w_n-1|\big)|v|+C|v|^2,
\end{gather*}
where, by the score bias step below, $\bar G_n(0)=\E G_n(\mu)=O(h_n^{\beta_H})$. No law of large numbers for an empirical Hessian is required: the random part of the field is handled by the equicontinuity step below.

\emph{Score bias.} Because $\{\alpha_s\}$ is not stationary, $\E[\log_\mu(\alpha_s(t))]=0$ holds only at $s=s_0$ (by definition of $\mu=\mu(s_0,t)$), not at other active sites. Taking $p'\to p=\mu$ in Assumption~A7 gives the gradient form $\|\nabla F_{s,t}(\mu)-\nabla F_{s_0,t}(\mu)\|\le C\|s/\nu_n-s_0\|^{\beta_H}$; since $\nabla_pd_M(\xi,p)^2=-2\log_p(\xi)$ and $\nabla F_{s_0,t}(\mu)=0$,
\[
\big\|\E[\log_\mu(\alpha_s(t))]\big\|\ \le\ \tfrac12 C\|s/\nu_n-s_0\|^{\beta_H}\ \le\ \tfrac12Ch_n^{\beta_H}
\]
for $s$ within the kernel's support. Averaging with $L_n^{-1}\sum_sK_h(s-s_0)\to1$ (as in the proof of Theorem~3.1),
\[
\big\|\E[G_n(\mu)]\big\|\ =\ O(h_n^{\beta_H}),
\]
so that, under Assumption~A9, $\sqrt{L_n}\,\E[G_n(\mu)]\to0$.

\emph{Score CLT.} Write $\eta_s:=K_h(s-s_0)\big[\log_\mu(\alpha_s(t))-\E[\log_\mu(\alpha_s(t))]\big]\in T_\mu M$, so that $G_n(\mu)-\E[G_n(\mu)]=L_n^{-1}\sum_s\eta_s$. By Assumption~A1 and boundedness of $K_h$ (Remark~2.3), $|\eta_s|\le4r\|K\|_\infty=:B_1$, a constant, and $\E[\eta_s]=0$ exactly for each $s$ individually; being a measurable function of $\alpha_s$ alone, $\eta_s$ inherits the $\beta$-mixing coefficients of $\{\alpha_s\}$.

\emph{Blocks with separating bands, and coupling.} The parity classes of Lemma~3.5 give $2^d$ sums that are each independent after coupling but not independent of one another, whereas the Lindeberg--Feller theorem needs a single sum of independent terms. We therefore use, for this fixed window only, blocks separated by bands. Tile $\Z^d$ by the translates of a cell of side $b_n+l_n$, with $b_n\asymp(L_n/\log L_n)^{1/(2d)}$ and $l_n\asymp L_n^{\vartheta/\theta}$ for some $\vartheta\in(1/2,\theta/(2d))$, an interval that is non-empty because $\theta>d$; let $B_j$ be the sub-cube of side $b_n$ of each cell meeting $W_n(s_0)$, and $\mathcal S_n$ the set of sites of $W_n(s_0)$ not in any $B_j$ (the bands). Then $l_n=o(b_n)$, $l_n\to\infty$, and the blocks are pairwise at lattice distance at least $l_n$. \emph{Counting, including the cells cut by the boundary of the window.} $W_n(s_0)$ is contained in the lattice cube of side $2\lceil\nu_nh_n\rceil+1$ centred at the site nearest $\nu_ns_0$, because $K$ is supported in the unit ball; no regularity of the window beyond this is needed. A cube of side $\ell$ meets at most $(\ell/(b_n+l_n)+2)^d$ cells, so the number of cells meeting $W_n(s_0)$, hence the number of blocks, is at most $\tilde m_n\le(2\nu_nh_n/(b_n+l_n)+4)^d\lesssim L_n/b_n^d$, since $\nu_nh_n\asymp L_n^{1/d}\gg b_n$; and $\tilde m_n\gtrsim L_n/b_n^d$ as well, since $W_n(s_0)$ contains a lattice cube of side of order $\nu_nh_n$. Every site of $W_n(s_0)$ lies in one of these cells, either in its sub-cube $B_j$ or in its band part, which has $(b_n+l_n)^d-b_n^d\le d\,l_n(b_n+l_n)^{d-1}$ sites. Hence, whether or not a cell is cut by the boundary of the window,
\[
|\mathcal S_n|\ \le\ \tilde m_n\cdot d\,l_n(b_n+l_n)^{d-1}\ \lesssim\ \frac{L_n}{b_n^d}\,l_n\,b_n^{d-1}\ =\ L_n\,\frac{l_n}{b_n}\ =\ o(L_n).
\]
Cut cells contribute through $B_j\cap W_n(s_0)$ to the block sums below, since $\eta_s=0$ outside the window, and the bounds used for the blocks, $|\Xi_j|\le B_1b_n^d$ and Step~1 of the proof of Lemma~3.5 (which holds for any set of sites), apply to such partial blocks unchanged. Set $\Xi_j:=\sum_{s\in B_j}\eta_s\in T_\mu M$ and $Q_n:=\sum_{s\in\mathcal S_n}\eta_s$, so that
\[
\sum_s\eta_s\ =\ \sum_j\Xi_j+Q_n .
\]
Step~2 of the proof of Lemma~3.5, with $g=l_n$, applied to the curve-valued block variables $(\alpha_s)_{s\in B_j}$, gives independent $\Xi_1^*,\ldots,\Xi_{\tilde m_n}^*$ with $\Xi_j^*\stackrel{d}{=}\Xi_j$ and
\[
\Prob\Big(\sum_j\Xi_j\ne\sum_j\Xi_j^*\Big)\ \le\ (\tilde m_n-1)\beta(l_n)\ \lesssim\ \frac{L_n}{b_n^d}\,l_n^{-\theta}\ \asymp\ (L_n\log L_n)^{1/2}L_n^{-\vartheta}\ \to\ 0,
\]
since $\vartheta>1/2$.

\emph{Reduction to a scalar sum, for arbitrary fixed $v$.} Fix $v\in T_\mu M$, $|v|=1$, and set $\zeta_j:=\langle v,\Xi_j^*\rangle$, real-valued, independent across $j$, centered, and bounded by $|\zeta_j|\le B_1b_n^d=O(b_n^d)$.

\emph{The bands and the cross-block covariances are negligible.} Applied coordinatewise to $\eta_s$, Step~1 of the proof of Lemma~3.5 gives $\sum_{s'}\|\mathrm{Cov}(\eta_s,\eta_{s'})\|\le C_V'$ uniformly in $s$, hence $\E|Q_n|^2\le C_V'|\mathcal S_n|=o(L_n)$, so $Q_n/\sqrt{L_n}\to0$ in $L^2$. Moreover, since distinct blocks are at distance at least $l_n$,
\begin{align*}
\Big|\mathrm{Var}\Big(\Big\langle v,\sum_j\Xi_j\Big\rangle\Big)-\sum_j\mathrm{Var}(\langle v,\Xi_j\rangle)\Big|\ &\le\ \sum_{s\in W_n(s_0)}\ \sum_{s':\|s-s'\|_\infty\ge l_n}\big\|\mathrm{Cov}(\eta_s,\eta_{s'})\big\|\\
&\le\ CL_n\sum_{k\ge l_n}k^{d-1}\beta(k)\ =\ o(L_n).
\end{align*}
As $\mathrm{Var}(\sum_j\zeta_j)=\sum_j\mathrm{Var}(\langle v,\Xi_j\rangle)$, these two bounds and the Cauchy--Schwarz inequality give
\[
\mathrm{Var}\Big(\sum_j\zeta_j\Big)\ =\ \mathrm{Var}\Big(\Big\langle v,\sum_s\eta_s\Big\rangle\Big)+o(L_n).
\]

\emph{Variance limit, including the kernel roughness constant.} It remains to compute $\mathrm{Var}(\sum_s\eta_s)$. Expanding,
\begin{align*}
\mathrm{Var}\Big(\sum_s\eta_s\Big)\ &=\ \sum_sK_h(s-s_0)^2\mathrm{Var}(\log_\mu(\alpha_s(t))) \\
&\quad+\ \sum_{s\ne s'}K_h(s-s_0)K_h(s'-s_0)\mathrm{Cov}(\log_\mu(\alpha_s(t)),\log_\mu(\alpha_{s'}(t))).
\end{align*}
By the same Riemann-sum argument that gives $L_n^{-1}\sum_sK_h(s-s_0)\to1$ (Lemma~3.5, Step 0, using $\int K=1$), the sharper estimate $\sum_sK_h(s-s_0)^2=L_n\int K(w)^2\,dw\,(1+o(1))=L_nR(K)(1+o(1))$ holds, where $R(K):=\int K^2$ is the kernel roughness constant familiar from the variance of kernel estimators. Write $\Sigma_n:=L_n^{-1}\mathrm{Var}(\sum_s\eta_s)=L_n^{-1}\sum_{k\in\Z^d}\sum_sK_h(s-s_0)K_h(s+k-s_0)\gamma_s(k)$, with the lag-$0$ term included. Fix $\varepsilon>0$ and choose $k_0$ with $C_r'\sum_{\|k\|_\infty>k_0}\|k\|_\infty^{-\theta}<\varepsilon$. Since $0\le K_h\le\|K\|_\infty$ and the number of active sites is $O(L_n)$, the lags $\|k\|_\infty>k_0$ contribute at most $C\varepsilon$ to $\|\Sigma_n\|$, uniformly in $n$. For each fixed $\|k\|_\infty\le k_0$, the same Riemann-sum argument gives $L_n^{-1}\sum_sK_h(s-s_0)K_h(s+k-s_0)\to R(K)$ (the fixed shift becomes negligible relative to the growing window), and Assumption~A4 gives $\gamma_s(k)\to\gamma(k)$ uniformly over the active sites, so the term for lag $k$ converges to $R(K)\gamma(k)$. The same truncation applies to $R(K)\sum_k\gamma(k)$. Letting $n\to\infty$ and then $\varepsilon\downarrow0$,
\[
\Sigma_n\ \longrightarrow\ R(K)\sum_{k\in\Z^d}\gamma(k)\ =\ \Sigma,
\]
and, in particular, $\mathrm{Var}(\sum_j\zeta_j)/L_n\to v^\top\Sigma v$.

\emph{Lindeberg's condition (Theorem~\ref{thm:LF}), verified by boundedness.} If $v^\top\Sigma v>0$, then $s_n^2:=\mathrm{Var}(\sum_j\zeta_j)=\Theta(L_n)$, so $s_n=\Theta(\sqrt{L_n})$, and $|\zeta_j|=O(b_n^d)=O(\sqrt{L_n/\log L_n})=o(\sqrt{L_n})=o(s_n)$: for every fixed $\varepsilon>0$, once $n$ is large enough that $B_1b_n^d<\varepsilon s_n$, the event $\{|\zeta_j|>\varepsilon s_n\}$ is impossible for every $j$ simultaneously, so the Lindeberg sum is identically zero. If $v^\top\Sigma v=0$, no Lindeberg argument is needed: $\mathrm{Var}(\langle v,\sqrt{L_n}(G_n(\mu)-\E G_n(\mu))\rangle)=v^\top\Sigma_nv\to0$, so this variable converges to $0$ in $L^2$, hence in probability, which is the degenerate limit $\mathcal N(0,0)$.

\emph{Applying Theorem~\ref{thm:LF} and Theorem~\ref{thm:CW}.} Theorem~\ref{thm:LF} (or the $L^2$ argument when $v^\top\Sigma v=0$) gives $L_n^{-1/2}\sum_j\zeta_j\xrightarrow{\mathcal L}\mathcal N(0,v^\top\Sigma v)$. Since $\langle v,\sqrt{L_n}(G_n(\mu)-\E G_n(\mu))\rangle=L_n^{-1/2}\sum_j\zeta_j+L_n^{-1/2}\langle v,\sum_j(\Xi_j-\Xi_j^*)\rangle+L_n^{-1/2}\langle v,Q_n\rangle$, where the second term vanishes outside an event of probability $o(1)$ and the third tends to $0$ in $L^2$, Slutsky's lemma gives $\langle v,\sqrt{L_n}(G_n(\mu)-\E G_n(\mu))\rangle\xrightarrow{\mathcal L}\mathcal N(0,v^\top\Sigma v)$ for this fixed $v$; since $v$ was arbitrary, this holds for every $v\in T_\mu M$, and the Cramér--Wold device (Theorem~\ref{thm:CW}) upgrades the family of scalar limits to the joint vector limit
\[
\sqrt{L_n}\big(G_n(\mu)-\E[G_n(\mu)]\big)\xrightarrow{\mathcal L}\mathcal N(0,\Sigma).
\]

\emph{Combining with the score bias step, via Slutsky.} Set $X_n:=\sqrt{L_n}(G_n(\mu)-\E G_n(\mu))$ and $Y_n:=\sqrt{L_n}\E[G_n(\mu)]$; $Y_n$ is deterministic and $Y_n\to0$ under Assumption~A9 (score bias step above). Lemma~\ref{lem:slutsky}, with $g(x,y)=x+y$, gives
\[
\sqrt{L_n}\,G_n(\mu)\ =\ X_n+Y_n\ \xrightarrow{\mathcal L}\ \mathcal N(0,\Sigma)+0\ =\ \mathcal N(0,\Sigma).
\]
\emph{Stochastic equicontinuity of the transported field.} Let $\Lambda_n\to\infty$ slowly enough that $\Lambda_n\big(\log L_n/\sqrt{L_n}+\sqrt{L_n}\,h_n^{\beta_H}a_n\big)\to0$ (possible since the bracket tends to $0$, by Assumption~A9 and $a_n\to0$), and set $r_n:=\Lambda_n(a_n+h_n^{\beta_H})$. Since $\sqrt{L_n}\,a_n=(\log L_n)^{1/2}$,
\[
\Lambda_na_n\ \le\ \Lambda_n\,\frac{\log L_n}{\sqrt{L_n}}\ \to\ 0,\qquad \Lambda_nh_n^{\beta_H}\ =\ \frac{\Lambda_n\,\sqrt{L_n}\,h_n^{\beta_H}a_n}{(\log L_n)^{1/2}}\ \to\ 0,
\]
we have $r_n\to0$, so $\{|v|\le r_n\}\subset\{|v|\le\rho_0\}$ for $n$ large; and Corollary~3.2 gives $\Prob(|\hat v_n|\le r_n)\to1$. Since $a_n\le r_n\le\rho_0$ for $n$ large ($\Lambda_n\ge1$), Lemma~4.4 applies and gives
\[
\sup_{|v|\le r_n}\big|\hat G_n(v)-\hat G_n(0)\big|\ =\ O_P(r_na_n),
\]
and
\[
\sqrt{L_n}\,r_na_n\ =\ \Lambda_n\big(\sqrt{L_n}\,a_n^2+\sqrt{L_n}\,h_n^{\beta_H}a_n\big)\ =\ \Lambda_n\Big(\tfrac{\log L_n}{\sqrt{L_n}}+\sqrt{L_n}\,h_n^{\beta_H}a_n\Big)\ \to\ 0 .
\]
Hence $\sqrt{L_n}\,\big|\hat G_n(\hat v_n)-\hat G_n(0)\big|=o_P(1)$.

\emph{Assembly.} Since $\tilde G_n=\hat G_n+\bar G_n$ and $\tilde G_n(\hat v_n)=0$, the linearization of the mean field gives
\[
\tfrac12H\hat v_n\ =\ \tilde G_n(0)\ +\ R_n,\qquad R_n:=\big[\hat G_n(\hat v_n)-\hat G_n(0)\big]+\varrho_n(\hat v_n),
\]
where we used $\tilde G_n(0)=\hat G_n(0)+\bar G_n(0)$. By Proposition~2.9, $\langle\tfrac12Hv,v\rangle\ge c_*|v|^2$, so $|\tfrac12H\hat v_n|\ge c_*|\hat v_n|$. Write $E_n:=\sqrt{L_n}\,|\hat G_n(\hat v_n)-\hat G_n(0)|$, which is $o_P(1)$ by the equicontinuity step, and $\chi_n:=C\big(h_n^{\beta_H/2}+|w_n-1|+r_n\big)$, a deterministic sequence tending to $0$, with $C$ the constant in the bound on $\varrho_n$. Consider the event
\[
\mathcal A_n\ :=\ \big\{|\hat v_n|\le r_n\big\},\qquad \Prob(\mathcal A_n)\to1 .
\]
On $\mathcal A_n$, the bound on $\varrho_n$ gives $|\varrho_n(\hat v_n)|\le C(h_n^{\beta_H/2}+|w_n-1|+|\hat v_n|)|\hat v_n|\le\chi_n|\hat v_n|$; the factor $|\hat v_n|$ is kept, which is why no condition such as $\sqrt{L_n}h_n^{\beta_H/2}\to0$ is needed. Hence, on $\mathcal A_n$,
\[
c_*|\hat v_n|\ \le\ |G_n(\mu)|+L_n^{-1/2}E_n+\chi_n|\hat v_n| .
\]
For $n\ge n_1$ we have $\chi_n\le c_*/2$, and then, on $\mathcal A_n$, absorbing the last term into the left side,
\[
\sqrt{L_n}\,|\hat v_n|\ \le\ \frac2{c_*}\Big(\sqrt{L_n}\,|G_n(\mu)|+E_n\Big).
\]
The right side is $O_P(1)$, since $\sqrt{L_n}G_n(\mu)=O_P(1)$ (score bias step and score CLT above) and $E_n=o_P(1)$. As $\Prob(\mathcal A_n^c)\to0$, this gives $\sqrt{L_n}\,|\hat v_n|=O_P(1)$. Consequently, again on $\mathcal A_n$, $\sqrt{L_n}\,|\varrho_n(\hat v_n)|\le\chi_n\sqrt{L_n}\,|\hat v_n|=o(1)\cdot O_P(1)=o_P(1)$, so $\sqrt{L_n}R_n=E_n'+o_P(1)=o_P(1)$, where $|E_n'|\le E_n$, and
\[
\sqrt{L_n}\,\hat v_n\ =\ 2H^{-1}\sqrt{L_n}\,G_n(\mu)+o_P(1).
\]

\emph{Conclusion.} By the score CLT and the Slutsky step, $\sqrt{L_n}G_n(\mu)\xrightarrow{\mathcal L}\mathcal N(0,\Sigma)$, hence $\sqrt{L_n}\hat v_n\xrightarrow{\mathcal L}\mathcal N(0,4H^{-1}\Sigma H^{-1})$, using $\mathrm{Cov}(2H^{-1}Z)=4H^{-1}\mathrm{Cov}(Z)H^{-1}$ for $Z\sim\mathcal N(0,\Sigma)$. \qed


\begin{thebibliography}{99}
\bibitem[Afsari(2011)]{afsari2011} Afsari, B. (2011). Riemannian $L^p$ center of mass: existence, uniqueness, and convexity. \emph{Proc. Amer. Math. Soc.} 139, 655--673.

\bibitem[Afsari, Tron and Vidal(2013)]{afsari2013} Afsari, B., Tron, R. and Vidal, R. (2013). On the convergence of gradient descent for finding the Riemannian center of mass. \emph{SIAM J. Control Optim.} 51, 2230--2260.

\bibitem[Aliprantis and Border(2006)]{aliprantis2006} Aliprantis, C. D. and Border, K. C. (2006). \emph{Infinite Dimensional Analysis: A Hitchhiker's Guide}, 3rd ed. Springer, Berlin.

\bibitem[Bennett(1962)]{bennett1962} Bennett, G. (1962). Probability inequalities for the sum of independent random variables. \emph{J. Amer. Statist. Assoc.} 57(297), 33--45.

\bibitem[Berbee(1979)]{berbee1979} Berbee, H. C. P. (1979). \emph{Random Walks with Stationary Increments and Renewal Theory}. Mathematical Centre Tracts 112, Amsterdam.

\bibitem[Bhattacharya and Patrangenaru(2003)]{bhattacharya2003} Bhattacharya, R. and Patrangenaru, V. (2003). Large sample theory of intrinsic and extrinsic sample means on manifolds, I. \emph{Ann. Statist.} 31(1), 1--29.

\bibitem[Bhattacharya and Patrangenaru(2005)]{bhattacharya2005} Bhattacharya, R. and Patrangenaru, V. (2005). Large sample theory of intrinsic and extrinsic sample means on manifolds, II. \emph{Ann. Statist.} 33(3), 1225--1259.

\bibitem[Billingsley(1995)]{billingsley1995} Billingsley, P. (1995). \emph{Probability and Measure}, 3rd ed. Wiley.

\bibitem[Bradley(1989)]{bradley1989} Bradley, R. C. (1989). A caution on mixing conditions for random fields. \emph{Statist. Probab. Lett.} 8, 489--491.

\bibitem[Chavel(2006)]{chavel2006} Chavel, I. (2006). \emph{Riemannian Geometry: A Modern Introduction}, 2nd ed. Cambridge University Press, Cambridge.

\bibitem[Chen and M\"uller(2022)]{chen2022} Chen, Y. and M\"uller, H.-G. (2022). Uniform convergence of local Fr\'echet regression with applications to locating extrema and time warping for metric-space valued trajectories. \emph{Ann. Statist.} 50(3), 1573--1592.

\bibitem[Choi(2025)]{choi2025} Choi, Y. (2025). \emph{Analysis of Spatial Functional Data with Phase Variations and Planar Curves}. PhD dissertation, The Ohio State University.

\bibitem[Cramér and Wold(1936)]{cramerwold1936} Cramér, H. and Wold, H. (1936). Some theorems on distribution functions. \emph{J. London Math. Soc.} 11(4), 290--294.

\bibitem[Cressie(1991)]{cressie1991} Cressie, N. A. C. (1991). \emph{Statistics for Spatial Data}. Wiley, New York.

\bibitem[do Carmo(1992)]{docarmo1992} do Carmo, M. P. (1992). \emph{Riemannian Geometry}. Birkh\"auser.

\bibitem[Doukhan(1994)]{doukhan1994} Doukhan, P. (1994). \emph{Mixing: Properties and Examples}. Lecture Notes in Statistics 85, Springer, New York.

\bibitem[Eltzner(2022)]{eltzner2022} Eltzner, B. (2022). Geometrical smeariness, a new phenomenon of Fr\'echet means. \emph{Bernoulli} 28(2), 1131--1155.

\bibitem[Eltzner and Huckemann(2019)]{eltzner2019} Eltzner, B. and Huckemann, S. (2019). A smeary central limit theorem for manifolds with application to high-dimensional spheres. \emph{Ann. Statist.} 47(6), 3360--3381.

\bibitem[Feller(1935)]{feller1935} Feller, W. (1935). \"Uber den zentralen Grenzwertsatz der Wahrscheinlichkeitsrechnung. \emph{Math. Z.} 40, 521--559.

\bibitem[Guo et al.(2022)]{guo2022} Guo, X., Kurtek, S., and Bharath, K. (2022). Variograms for kriging and clustering of spatial functional data with phase variation. \emph{Spatial Statistics}, 100687.

\bibitem[Guyon(1995)]{guyon1995} Guyon, X. (1995). \emph{Random Fields on a Network}. Springer, New York.

\bibitem[Hallin et al.(2004)]{hallin2004} Hallin, M., Lu, Z., and Tran, L. T. (2004). Local linear spatial regression. \emph{Ann. Statist.} 32(6), 2469--2500.

\bibitem[Hallin et al.(2024)]{hallin2024} Hallin, M., Liu, H., and Verdebout, T. (2024). Nonparametric measure-transportation-based methods for directional data. \emph{J. R. Stat. Soc. Ser. B Stat. Methodol.} 86, 1172--1196, doi:10.1093/jrsssb/qkae026.

\bibitem[Hotelling(1931)]{hotelling1931} Hotelling, H. (1931). The generalization of Student's ratio. \emph{Ann. Math. Statist.} 2(3), 360--378.

\bibitem[Hotz and Huckemann(2015)]{hotz2015} Hotz, T. and Huckemann, S. (2015). Intrinsic means on the circle: uniqueness, locus and asymptotics. \emph{Ann. Inst. Statist. Math.} 67(1), 177--193.

\bibitem[Ibragimov and Linnik(1971)]{ibragimov1971} Ibragimov, I. A. and Linnik, Yu. V. (1971). \emph{Independent and Stationary Sequences of Random Variables}. Wolters-Noordhoff.

\bibitem[Inghilesi et al.(2016)]{inghilesi2016} Inghilesi, R., Orasi, A., and Catini, F. (2016). The ISPRA Mediterranean Coastal Wave Forecasting system: evaluation and perspectives. \emph{J. Operational Oceanography} 9(sup1), s89--s98.

\bibitem[Jenish and Prucha(2009)]{jenish2009} Jenish, N. and Prucha, I. R. (2009). Central limit theorems and uniform laws of large numbers for arrays of random fields. \emph{J. Econometrics} 150, 86--98.

\bibitem[Jona Lasinio et al.(2020)]{jonalasinio2020} Jona Lasinio, G., Santoro, M., and Mastrantonio, G. (2020). CircSpaceTime: an R package for spatial and spatio-temporal modeling of circular data. \emph{J. Statist. Comput. Simul.} 90(7), 1315--1345.

\bibitem[Kendall(1990)]{kendall1990} Kendall, W. S. (1990). Probability, convexity, and harmonic maps with small image I: uniqueness and fine existence. \emph{Proc. London Math. Soc.} 61(2), 371--406.

\bibitem[Le(2001)]{le2001} Le, H. (2001). Locating Fr\'echet means with application to shape spaces. \emph{Adv. Appl. Probab.} 33(2), 324--338.

\bibitem[Lindeberg(1922)]{lindeberg1922} Lindeberg, J. W. (1922). Eine neue Herleitung des Exponentialgesetzes in der Wahrscheinlichkeitsrechnung. \emph{Math. Z.} 15, 211--225.

\bibitem[McCann(1995)]{mccann1995} McCann, R. J. (1995). Existence and uniqueness of monotone measure-preserving maps. \emph{Duke Math. J.} 80(2), 309--323.

\bibitem[McCann(2001)]{mccann2001} McCann, R. J. (2001). Polar factorization of maps on Riemannian manifolds. \emph{Geom. Funct. Anal.} 11, 589--608.

\bibitem[Menafoglio and Petris(2016)]{menafoglio2016} Menafoglio, A. and Petris, G. (2016). Kriging for Hilbert-space valued random fields: the operatorial point of view. \emph{J. Multivariate Anal.} 146, 84--94.

\bibitem[Menafoglio et al.(2021)]{menafoglio2021} Menafoglio, A., Pigoli, D., and Secchi, P. (2021). Kriging Riemannian data via random domain decompositions. \emph{J. Comput. Graph. Statist.} 30(3), 709--727.

\bibitem[Petersen and M\"uller(2019)]{petersen2019} Petersen, A. and M\"uller, H.-G. (2019). Fr\'echet regression for random objects with Euclidean predictors. \emph{Ann. Statist.} 47(2), 691--719.

\bibitem[Pigoli et al.(2016)]{pigoli2016} Pigoli, D., Menafoglio, A., and Secchi, P. (2016). Kriging prediction for manifold-valued random fields. \emph{J. Multivariate Anal.} 145, 117--131.

\bibitem[Revuz and Yor(1999)]{revuz1999} Revuz, D. and Yor, M. (1999). \emph{Continuous Martingales and Brownian Motion}, 3rd ed. Springer.

\bibitem[Slutsky(1925)]{slutsky1925} Slutsky, E. E. (1925). \"Uber stochastische Asymptoten und Grenzwerte. \emph{Metron} 5, 3--89.

\bibitem[Su et al.(2014)]{su2014} Su, J., Kurtek, S., Klassen, E., and Srivastava, A. (2014). Statistical analysis of trajectories on Riemannian manifolds: bird migration, hurricane tracking and video surveillance. \emph{Ann. Appl. Statist.} 8(1), 530--552.

\bibitem[Tran(1990)]{tran1990} Tran, L. T. (1990). Kernel density estimation on random fields. \emph{J. Multivariate Anal.} 34(1), 37--53.

\bibitem[van der Vaart and Wellner(1996)]{vandervaartwellner1996} van der Vaart, A. W. and Wellner, J. A. (1996). \emph{Weak Convergence and Empirical Processes}. Springer, New York.

\bibitem[Yu(1994)]{yu1994} Yu, B. (1994). Rates of convergence for empirical processes of stationary mixing sequences. \emph{Ann. Probab.} 22(1), 94--116.

\end{thebibliography}
\end{document}